\documentclass[11pt,letterpaper]{amsart}
\usepackage{mathtools}
\usepackage{amssymb}
\usepackage{mathrsfs}
\usepackage[pagebackref,colorlinks=true,linkcolor=blue,citecolor=blue]{hyperref}
\usepackage{tikz-cd}
\usepackage{tikz}
\tikzset{
  symbol/.style={
    draw=none,
    every to/.append style={
      edge node={node [sloped, allow upside down, auto=false]{$#1$}}}
  }
}

\newcommand{\Z}{\mathbb{Z}}

\newcommand{\R}{\mathbb{R}}
\newcommand{\BC}{\mathbb{C}}

\newcommand{\WDF}{\mathit{WD}_F}
\newcommand{\Cent}{\mathrm{Cent}}
\newcommand{\Imm}{\mathrm{Im}}

\newcommand{\SL}{\mathrm{SL}}
\newcommand{\GL}{\mathrm{GL}}
\newcommand{\SO}{\mathrm{SO}}
\newcommand{\Sp}{\mathrm{Sp}}
\newcommand{\St}{\mathrm{St}}
\newcommand{\GSpin}{\mathrm{GSpin}}
\newcommand{\GPin}{\mathrm{GPin}}

\newcommand{\Orthog}{\mathrm{O}}
\newcommand{\GSp}{\mathrm{GSp}}
\newcommand{\GSO}{\mathrm{GSO}}
\newcommand{\GO}{\mathrm{GO}}
\newcommand{\Spin}{\mathrm{Spin}}

\newcommand{\RG}{\mathrm{G}}
\newcommand{\sign}{\operatorname{sign}}

\newcommand{\comment}[1]{}

\newtheorem{thm}{Theorem}[section]
\newtheorem{cor}[thm]{Corollary}
\newtheorem{lemma}[thm]{Lemma}
\newtheorem{prop}[thm]{Proposition}
\newtheorem {conj}[thm]{Conjecture}

\newtheorem {ques/conj}[thm]{Question/Conjecture}

\newtheorem{defn}[thm]{Definition}
\newtheorem{remark}[thm]{Remark}

\newtheorem{exmp}[thm]{Example}

\newtheorem{desideratum}{Desideratum}
\DeclareMathOperator{\Irr}{Irr}

\DeclareMathOperator{\Ad}{Ad}

\DeclareMathOperator{\Hom}{Hom}

\DeclareMathOperator{\End}{End}

\numberwithin{equation}{section}
\DeclareMathOperator{\Ind}{Ind}
\let\oldbullet\bullet
\renewcommand{\bullet}{{\vcenter{\hbox{\tiny$\oldbullet$}}}}

\begin{document}

\title[local Langlands correspondence for $\GSpin$ and $\GPin$]{Explicit Properties of the Local Langlands Correspondence for General Spin and Pin Groups}

\author[M.~Emory]{Melissa Emory}
\address{Department of Mathematics, Oklahoma State University; Stillwater, OK USA}
\email{melissa.emory@okstate.edu}
 \author[A. Hazeltine]{Alexander Hazeltine}
 \address{Department of Mathematics, Columbia University; New York, NY USA}
 \email{alh2252@columbia.edu}


\date{\today}


\thanks{A. Hazeltine is partially supported by an AMS-Simons Travel Grant.}

\begin{abstract}
Over $p$-adic fields, we show that the expected weak local Langlands correspondence for quasi-split general Spin groups implies the correspondence for the associated disconnected general Pin groups. We give explicit Langlands classifications for both families and prove that compatibility with the classification for one family is equivalent to compatibility for the other.  We verify this compatibility for the low rank correspondences established by Asgari and Choiy and describe the general Pin packets.
\end{abstract}

\maketitle


\section{Introduction}
Let $G$ be a reductive group over a $p$-adic field $F$. This article studies properties of the expected local Langlands correspondence when $G$ is a quasi-split general Spin group $\GSpin(V)$ or general Pin group $\GPin(V)$, where $V$ denotes the underlying quadratic space (see \S\ref{sec notation}). When $\GSpin(V)$ is split and $\dim V\leq 6$, a local Langlands correspondence is defined by Gan and Takeda (\cite{GT11}) and Asgari and Choiy (\cite{AC17}). We show that their local Langlands correspondence satisfies many of the expected properties.

Our motivation arises from two points of view. First, Arthur established the local Langlands correspondence for quasi-split classical groups in \cite{Art13} using twisted endoscopy (see also \cite{AGIKMS24, Hal26, KMSW14, MR18, Mok15}). It is expected that Arthur's approach will generalize to give a local Langlands correspondence for general Spin groups (e.g., see \cite{Moe11a}). However, there is a well-known issue in Arthur's approach that occurs for quasi-split even orthogonal groups $\SO(V)$ with $\dim V$ even. Specifically, Arthur establishes a weak local Langlands correspondence, i.e., for representations of $\SO(V)$ up to outer conjugation. This is equivalent to giving a local Langlands correspondence for the disconnected reductive group $\Orthog(V)$ (see \cite{AG17}). Analogously, it is expected that generalizing Arthur's approach to $\GSpin(V)$ will also give a weak local Langlands correspondence when $\dim V$ is even (Desideratum \ref{des:GSpin}). We show in our main theorem that the expected weak local Langlands correspondence determines the local Langlands correspondence for $\GPin(V)$.

\begin{thm}[Theorem \ref{thm:LLCGPin}, Proposition \ref{prop:odd-GPin-packets}, Corollary \ref{cor:odd-GPin-properties}, and Lemma \ref{lemma equiv LLC and classification for GSpin and GPin}]\label{thm intro main LLC 2}
    The weak local Langlands correspondence for $\GSpin(V)$ (Desiderata \ref{des:GSpin} or \ref{des:GSpin-odd}) implies the local Langlands correspondence for $\GPin(V)$.
\end{thm}

We note that the above theorem also includes the case that $\dim V$ is odd in which case the expected local Langlands correspondence for $\GSpin(V)$ and its properties are stated in Desideratum \ref{des:GSpin-odd}, while the results for the local Langlands correspondence of $\GPin(V)$ are stated in Proposition \ref{prop:odd-GPin-packets}, Corollary \ref{cor:odd-GPin-properties}, and Lemma \ref{lemma equiv LLC and classification for GSpin and GPin}. Furthermore, in this case, we work with the full local Langlands correspondence for $\GSpin(V)$ (meaning that it is not weak) as Arthur's approach is expected to give the full Langlands correspondence since there is no outer action.

Our second motivation for Theorem \ref{thm intro main LLC 2} arises from a generalization of the local Langlands correspondence. Typically, the correspondence is stated for connected reductive groups (e.g., \cite{Bor79}). Recently, there have been several works which consider a local Langlands correspondence for disconnected reductive groups (\cite{CHLLRXS26, Fuj26, Kal26}). These works all use the definition of a quasi-split reductive group given in \cite[\S3.1]{Kal26}. The disconnected group $\Orthog(V)$ is always quasi-split in the sense of \cite[\S3.1]{Kal26}   when $\SO(V)$ is quasi-split (Remark \ref{rmk qs gpin vs orthog}); however, this is not always the case for $\GPin(V)$ (Lemma \ref{lemma qs comparison}). Consequently, our work provides evidence that the local Langlands correspondence predicted by \cite{Kal26} (see also \cite{CHLLRXS26} for further properties) may be generalized further to a situation which includes $\GPin(V)$.

We remark briefly on the proof of Theorem \ref{thm intro main LLC 2}. It is largely analogous to that of the orthogonal case (\cite{AG17}) in that it relies on arguments from Clifford/Mackey theory (see Lemmas \ref{lem:clifford} and \ref{lem:dualdichotomy}). However, there are key structural differences between $\SO(V)$ and $\GSpin(V)$ that we resolve along the way. For example, letting $Z(G)$ denote the center of $G$, we have $Z(\Orthog(V))=Z(\SO(V))$ when $\dim V\geq 4$ is even, but it is not always the case that $Z(\GPin(V))=Z(\GSpin(V))$ (see \cite[Proposition 2.6]{ET23}). We also need to carefully track the similitude character in our arguments, unlike the orthogonal case.

Next we mention that the local Langlands correspondences of $\GSpin(V)$ and $\GPin(V)$ are expected to be compatible with the Langlands classification. For classical groups, the Langlands classification is well-understood in the sense that it is given explicitly. Every standard Levi subgroup is a product of general linear groups and a classical group of the same type and the Langlands classification can be given in terms of essentially discrete representations on general linear groups and a tempered representation on the classical group. The last condition follows from the fact that any essentially tempered representation of a classical group must be tempered (except for $\SO(V)$ with $\dim V=2$). This turns out to be false for general Spin and general Pin groups. Nevertheless, we show that the Langlands classification for $\GPin(V)$ can be stated uniformly.

\begin{thm}[Theorems \ref{thm Langlands Classification for GPin(2n+1)} and \ref{thm Langlands Classification for GPin(2n)}]\label{thm Langlands classification GPin(V) intro 2}
    Any $\pi\in\Irr(\GPin(V))$ is equivalent to a unique irreducible subrepresentation of a normalized parabolic induction of the form
\[\Delta_{\rho_1}[x_1,y_1]\times\cdots\times\Delta_{\rho_r}[x_r,y_r]\rtimes|N|^x\pi_{temp},\]
where 
\begin{itemize}
    \item the product denotes a normalized parabolic induction from the standard parabolic subgroup $P$, with Levi subgroup isomorphic to $\GL_{k_1}(F)\times\cdots\times\GL_{k_r}(F)\times\GPin(V')$ with $\dim V' \equiv \dim V \mod 2$, to $\GPin(V)$,
    \item $N$ denotes the Clifford norm map (see \S\ref{sec notation}),
    \item $\Delta_{\rho_i}[x_i,y_i]$ denotes a segment representation (see \S\ref{sec Langlands classification}),
    \item $x_i,y_i,x\in\mathbb{R}$ satisfying $x_1+y_1\leq\cdots \leq  x_{r}+y_{r}<2x$,
    \item and $\pi_{temp}$ is an irreducible tempered representation of $\GPin(V')$ with \[|N|^x\pi_{temp}(g):=|N(g)|^x\pi_{temp}(g),\] for $g\in \GPin(V')$, where $|\cdot|$ denotes the absolute value on $F$.
\end{itemize}   
\end{thm}

The proof of Theorem \ref{thm Langlands classification GPin(V) intro 2} can largely be divided into two steps. First, we explicate the Langlands classification of $\GSpin(V)$ in terms of essentially discrete representations on general linear groups and an essentially tempered representation on  $\GSpin(V')$ (Theorems \ref{thm Langlands Classification for GSpin(2n+1)} and \ref{thm Langlands Classification for GSpin(2n)}). This is largely similar to the argument for classical groups, except for the fact that the Clifford norm map introduces further constraints on the negative Weyl chamber (arising from Lemmas \ref{lemma description of N for GSpin odd} and \ref{lemma description of N for GSpin even}). Second, when $\dim V$ is even, we need to understand the effect of the outer conjugation on the Langlands classification of $\GSpin(V)$. The presence of the Clifford norm makes this more complicated than the even orthogonal case (see Lemma \ref{lemma theta action on Langlands classification}). With these obstacles overcome, the proof of Theorem \ref{thm Langlands classification GPin(V) intro 2} follows from Clifford/Mackey theory.

As mentioned above, the local Langlands correspondences of $\GSpin(V)$ and $\GPin(V)$ are expected to be compatible with the Langlands classification (Conjectures \ref{conj compatibility of LLC and Langlands classification} and \ref{conj compatibility of LLC and Langlands classification for GPin}). We show that these expectations are equivalent in Lemma \ref{lemma equiv LLC and classification for GSpin and GPin}.

Next, we note that the local Langlands correspondence for split $\GSpin(V)$ when $\dim V\leq 6$ has been defined. When $\dim V=0,1,2,3$, the split group $\GSpin(V)$ is a product of general linear groups and so the local Langlands correspondence (and expected properties) follow from the local Langlands correspondence for general linear groups (\cite{HT01, Hen00, Sch13}). For $\dim V=5$, we have that $\GSpin(V)=\GSp_4(F)$ and so the local Langlands correspondence is given by Gan and Takeda in \cite{GT11}. When $\dim V=4,6$, the local Langlands correspondence is given by Asgari and Choiy in \cite{AC17} using exceptional isomorphisms (see Theorems \ref{thm LLC GSpin(4)} and \ref{thm LLC GSpin(6)}). In the cases that $\dim V=4,6$, we verify that these local Langlands correspondences satisfy many of the required properties (Proposition \ref{prop:low- rank LLC GSpin}) and that they are compatible with the Langlands classification.

\begin{thm}[Theorems \ref{thm LLC and Langlands classification GSpin(4)} and \ref{thm LLC and Langlands classification GSpin(6)}]\label{thm low rank LLC properties intro}
    Suppose $\dim V\leq 6$ and that $\GSpin(V)$ is split. Then its local Langlands correspondence is compatible with the Langlands classification (Conjecture \ref{conj compatibility of LLC and Langlands classification}).
\end{thm}

We note that Theorem \ref{thm low rank LLC properties intro} is already contained in \cite{GT11} when $\dim V=5$ and for $\dim V\leq 3$, it follows from local Langlands correspondence for general linear groups (\cite{HT01, Hen00, Sch13}).  The difficulty in the proof of Theorem \ref{thm low rank LLC properties intro} thus comes from the cases where $\dim V=4,6$. In these cases, the local Langlands correspondence defined by Asgari and Choiy is obtained by restriction from the appropriate product of general linear groups. Unlike Arthur's approach, this definition does not automatically imply compatibility with the Langlands classification.
The proof for these cases is essentially done in two steps. First, the exceptional isomorphisms realize $\GSpin(V)$ as a subgroup of a product of general linear groups and we show that parabolic induction and restriction commute in this situation (Lemma \ref{lemma res and ind commute}). The second step is to use the explicit Langlands classification given in Theorem \ref{thm Langlands Classification for GSpin(2n)} to construct a representation of the product of general linear groups for which we can exploit Lemma \ref{lemma res and ind commute}.

Finally, in Section \ref{sec low rank cases}, we use the constructions of Sections \ref{sec:LLCGPin} and \ref{sec:LLCGPin-odd} to explicate the local Langlands correspondence of  split $\GPin(V)$ for $\dim V\in\{4,5,6\}$ (and give examples). The main issue is that we must pinpoint the conditions that determine whether the outer conjugation fixes representations. These conditions are given in Lemmas \ref{lemma different theta GL} and \ref{lemma R theta are equal}.

\subsection{Relations to other works}

Next we discuss some relation to other works. We begin by mentioning that we have already discussed relations to twisted endoscopy and the local Langlands correspondence for disconnected reductive groups that we will not recall here. However, we mention that our predicted local Langlands correspondence for $\GPin(V)$ is consistent with that of \cite{CHLLRXS26, Kal26} when they overlap and that the properties that we give are not a strict subset of those of \cite{CHLLRXS26, Kal26} (nor vice versa).

We note that the Langlands classification for quasi-split disconnected reductive groups has been proved by Ban and Jantzen (\cite{BJ01}). The explicit version that we give for $\GPin(V)$ in Theorem \ref{thm Langlands classification GPin(V) intro 2} has two advantages. First, it does not stop at tempered representations as the base, but uses discrete representations on general linear groups and tempered representations on general Pin groups as the base. This reflects how the Langlands classification is typically stated for classical groups. Our second advantage is that the Langlands classification of Ban and Jantzen may involve choices and we make these choices explicit. In fact, we do so in a manner that again reflects the usual Langlands classification of classical groups. See Remark \ref{rmk compare Langlands classification BJ01}.

Next we remark on some work related to $\GSpin(V)$.
Several aspects of the local Langlands correspondence for general
Spin groups have been studied. For split $\GSpin(V)$,
Heiermann and Kim attached $L$-parameters to generic irreducible
representations and showed that the Langlands--Shahidi $L$-functions
agree with the corresponding Artin $L$-functions
(\cite{HeiermannKim17}). Kim subsequently studied the structure of
$L$-packets containing a generic member and applied these results
to the generic Arthur packet conjecture (\cite{Kim21GSpin}).
More generally, Aubert, Moussaoui, and Solleveld
used affine Hecke algebras to construct a local Langlands
correspondence for classical $p$-adic groups, including general
Spin groups and even general Pin groups  (\cite{AMS22}). Their construction
relies on the endoscopic classification of supercuspidal
representations, some details of which remain to be established
in general (\cite[Theorem~2.1 and the discussion following it]{AMS22}).
They also established compatibility of their parametrization
with the Langlands classification (\cite[Theorem~4.12]{AMS22}).
Recall that, in low rank, the exceptional isomorphisms yield local
Langlands correspondences. Gan and Takeda established the local
Langlands correspondence for $\GSp_4(F)\cong\GSpin(V)$ when $\dim V=5$
\cite{GT11}. Chan and Gan proved that this correspondence
satisfies Arthur's (twisted) endoscopic character relations
(\cite{CG15}), and Gee and Ta\"ibi used it in proving Arthur's
multiplicity formula for $\GSp_4$ (\cite{GT19}).
Asgari and Choiy established the local Langlands correspondence
for $\GSpin(V)$ with $\dim V=4,6$, and their inner forms (\cite{AC17}).
They subsequently proved the conjecture of Gross and Prasad
that, for split $\GSpin_4$ and $\GSpin_6$, an $L$-packet contains
a generic member if and only if the adjoint $L$-function is
regular at $s=1$ (\cite{AC24}).

The organization of this article is as follows. In Section \ref{sec notation}, we recall the structure theory for the groups $\GSpin(V)$ and $\GPin(V)$ and establish some preliminary results. In Section \ref{sec:weak-even}, we state the weak local Langlands correspondence for quasi-split even general Spin groups (Desideratum \ref{des:GSpin}). Next, in Section \ref{sec:LLCGPin}, we prove the main theorem which states the weak local Langlands correspondence for quasi-split even general Spin groups implies the local Langlands correspondence for quasi-split even general Pin groups (Theorem \ref{thm:LLCGPin}). In Section \ref{sec:LLCGPin-odd}, we discuss the equivalence between the local Langlands correspondences for quasi-split odd general Spin and Pin groups (Desideratum \ref{des:GSpin-odd}, Proposition \ref{prop:odd-GPin-packets}, and Corollary \ref{cor:odd-GPin-properties}). We turn towards relating the local Langlands correspondence with the Langlands classification next. In Section \ref{sec Langlands classification}, we state explicit Langlands classification for general Spin and Pin groups (Theorems \ref{thm Langlands Classification for GSpin(2n+1)}, \ref{thm Langlands Classification for GPin(2n+1)}, \ref{thm Langlands Classification for GSpin(2n)}, and \ref{thm Langlands Classification for GPin(2n)}). We state the conjectural compatibility between the (weak) local Langlands correspondence for general Spin and Pin groups and the Langlands classification (Conjectures \ref{conj compatibility of LLC and Langlands classification} and \ref{conj compatibility of LLC and Langlands classification for GPin}) in Section \ref{sec compatibility of LLC and Langlands classification}. In particular, we show the equivalence of the conjectures for the connected and disconnected settings in Lemma \ref{lemma equiv LLC and classification for GSpin and GPin} and show that the local Langlands correspondence defined by Asgari and Choiy for split $\GSpin(V)$ where $\dim V\in\{4,6\}$ (\cite{AC17}) satisfies the compatibility with the Langlands classification (Theorems \ref{thm LLC and Langlands classification GSpin(4)} and \ref{thm LLC and Langlands classification GSpin(6)}). Finally, in Section \ref{sec low rank cases}, we explicate some of the $L$-packets obtained from lifting the local Langlands correspondence of Gan and Takeda or Asgari and Choiy to a local Langlands correspondence for $\GPin(V)$.

\subsection{Acknowledgments}
The authors thank the TORA conference, where this collaboration began. We also thank Clifton Cunningham and Chi-Heng Lo for helpful conversations.

\subsection{Statement on AI usage} 

This work was supported in part by a grant of access to OpenAI models through the ChatGPT for Academic Researchers program. We used ChatGPT and Claude to assist with drafting and checking arguments in Section~\ref{sec low rank cases} and reviewing proofs elsewhere in the article. The authors verified the arguments and references and take responsibility for the final text.

\section{General Spin and Pin groups}\label{sec notation}
\begingroup
\setlength{\emergencystretch}{3em}

In this section, we recall the definitions of the general Spin and general Pin groups
and fix the notation used in the packet constructions. We first
describe the Clifford groups and their characters. We then introduce
the parameter and Whittaker conventions.

\subsection{Fields, quadratic spaces, and representations}
\label{ss:field-quadratic}

Let $F$ be a nonarchimedean local field of characteristic zero, and
let $(V,q)$ be a nondegenerate quadratic space over $F$ of positive
dimension. We write
\[
m=\dim_F V,\qquad n=\lfloor m/2\rfloor,
\]
so that $m=2n$ or $2n+1$. 

We let $\GSpin(V)$ and $\GPin(V)$ denote the groups of $F$-points (see Definition \ref{def GSpin and GPin}),
and use the same notation for the algebraic groups when the meaning
is clear in context. The analogous convention applies to $\SO(V)$ and
$\Orthog(V)$. A general Pin group is called quasi-split when its
identity component is quasi-split. When the groups are split, we use the notation $\GSpin_m(F)$ or $\GPin_m(F)$.

When $m$ is even, we specify the quadratic spaces following
\cite[\S2.1]{AG17}. Let $d\in F^\times/F^{\times2}$ be the signed
discriminant, let $E$ be the associated quadratic \'etale algebra,
and write $\chi_V=(\,\cdot\,,d)$ for the discriminant character.
If $V$ is associated to $(d,c)$, where $c\in F^\times$, then
\begin{equation}\label{eq:quadratic-model}
V\simeq\mathbb H^{n-1}\perp(E,q_c),
\qquad q_c(x)=cN_{E/F}(x).
\end{equation}
Here $\mathbb H$ is a hyperbolic plane, and $E=F\times F$ in the
split case. In odd dimension, the quasi-split space $V_{2n+1}$
has Witt index $n$. For an anisotropic vector $v$, let $r_v$ be
the reflection which sends $v$ to $-v$ and fixes $v^\perp$.

The representations in this article are all assumed to be smooth and complex. For a group $G$ of
$F$-points, we let $\Irr(G)$ denote the set of isomorphism
classes of irreducible representations of $G$. When $G$ is connected, these representations are
admissible. When $G=\GPin(V)$, the representations are also admissible. Indeed, this follows by restriction
to $\GSpin(V)$, a connected subgroup of index two. We write $V_\pi$, or simply $\pi$, for the
space of a representation $\pi$, $\pi^\vee$ for its contragredient, and $\omega_\pi$
for its central character. We also use $\Irr_{\mathrm{temp}}$ to denote the set of isomorphism classes of
tempered irreducible representations and $\Irr_{\mathrm{disc}}$ for those that are
square-integrable modulo center in the unitary sense.

We also write $|\cdot|$ for the normalized absolute value of $F$ and
also for $|\det(\cdot)|$ on a general linear group. That is, for $s\in\mathbb{C}$, we let
$\rho|\cdot|^s$ denote a twist of a representation $\rho$ of a general linear group by $|\det(\cdot)|^s$.
For an irreducible unitary representation $\rho$ of $W_F$, we
also write $\rho$ for the corresponding unitary supercuspidal
representation of a general linear group under the local Langlands
correspondence \cite{HT01,Hen00,Sch13} (see \S\ref{subsec LLC for GL}). Let $S_a$ denote the
irreducible algebraic representation of $\SL_2(\BC)$ of dimension
$a$.

\subsection{Clifford algebras and general (S)Pin groups}
\label{ss:clifford-groups}

We recall the Clifford-algebra construction. The algebra
$C(V)$ is generated by $V$ with relations $v^2=q(v)$; equivalently,
\[
C(V)=T(V)/\langle v\otimes v-q(v)\cdot1:v\in V\rangle,
\qquad T(V)=\bigoplus_{\ell\geq0}V^{\otimes\ell}.
\]
We identify $V$ with its image in $C(V)$. Products of an even
number of vectors span the even subalgebra $C^+(V)$, and products
of an odd number span $C^-(V)$. These give the grading
\[
C(V)=C^+(V)\oplus C^-(V).
\]
The Clifford relations imply that orthogonal vectors anticommute.
In particular, for an orthogonal basis $v_1,\ldots,v_m$, the
products $v_{i_1}\cdots v_{i_r}$ with $i_1<\cdots<i_r$, together
with $1$, form a basis of $C(V)$. Thus $\dim_F C(V)=2^m$.
We refer to \cite[Theorem 2.10, p.~332]{Sch85} and \cite[\S2]{Shimura} for
the basic properties of Clifford algebras.

We use three maps on $C(V)$. The canonical anti-involution is
\begin{equation}\label{eq:canonical_involution}
(v_1\cdots v_\ell)^*=v_\ell\cdots v_1,
\end{equation}
and the grading automorphism is
\begin{equation}\label{eq:alpha_involution}
\alpha(x_++x_-)=x_+-x_-,\qquad x_\pm\in C^\pm(V).
\end{equation}
These maps commute, and their composition is the Clifford anti-involution
\begin{equation}\label{eq:Clifford_involution}
\overline{x}=\alpha(x)^*=\alpha(x^*).
\end{equation}

\begin{defn}\label{def GSpin and GPin}
The general Pin and general Spin groups are
\[
\begin{aligned}
\GPin(V)&=\{g\in C(V)^\times:\alpha(g)Vg^{-1}=V\},\\
\GSpin(V)&=\{g\in C^+(V)^\times:gVg^{-1}=V\}.
\end{aligned}
\]
These descriptions give their $F$-points, and the same construction
applies after extension of scalars.
\end{defn}

The canonical projection is
\begin{equation}\label{eq:canonical_projection}
P:\GPin(V)\longrightarrow\Orthog(V),
\qquad P(g)v=\alpha(g)vg^{-1}.
\end{equation}
For an anisotropic $v\in V$, one has $v\in\GPin(V)$ and
$P(v)=r_v$. The kernel of $P$ is the scalar subgroup $F^\times$,
and $P$ is surjective. Its restriction to $\GSpin(V)$ has image
$\SO(V)$, giving exact rows in the diagram
\[
\begin{tikzcd}
1\arrow[r]&F^\times\arrow[r]\arrow[d,equal]
 &\GSpin(V)\arrow[r,"P"]\arrow[d,hook]
 &\SO(V)\arrow[r]\arrow[d,hook]&1\\
1\arrow[r]&F^\times\arrow[r]
 &\GPin(V)\arrow[r,"P"]&\Orthog(V)\arrow[r]&1.
\end{tikzcd}
\]
These sequences arise from exact sequences of algebraic groups.
The group $\GSpin(V)$ is the identity component of $\GPin(V)$
and has index two on $F$-points. See
\cite[Theorems 3.6--3.7]{Shimura}.

The following consequence will be useful.
\begin{lemma}\label{lemma:homogeneous}
Every element of $\GPin(V)$ is a product of anisotropic vectors.
Moreover,
\[
\begin{aligned}
\GSpin(V)&=\GPin(V)\cap C^+(V),\\
\GPin(V)\smallsetminus\GSpin(V)&=\GPin(V)\cap C^-(V).
\end{aligned}
\]
\end{lemma}
\begin{proof}
See \cite[Lemma~2.4]{ET23}.
\end{proof}

Let $Z^\circ$ denote the scalar central torus. Thus
$Z^\circ(F)=\ker P=F^\times$. For $m\geq3$, it is the identity
component of the center of $\GSpin(V)$. In dimension $2$,
$\GSpin(V)$ is itself a two-dimensional torus.
The Clifford norm restricts to a character
\begin{equation}\label{eq:Clifford_norm}
N:\GPin(V)\longrightarrow F^\times,
\qquad N(g)=g\overline g.
\end{equation}
Indeed, if $g=v_1\cdots v_\ell$, then
$N(g)=(-1)^\ell\prod_i q(v_i)$, and the anti-involution gives
$N(gg')=N(g)N(g')$. In particular,
\begin{equation}\label{eq:Norm_on_Z}
N(z)=z^2\qquad(z\in Z^\circ(F)).
\end{equation}
We also use $N$ for its restriction to $\GSpin(V)$, the spinor
similitude character.

\subsubsection*{The sign character and outer action}
\label{ss:outer-action}
Define
\begin{equation}\label{eq:sign_character}
\sign=\det\circ P:\GPin(V)\longrightarrow\{\pm1\}.
\end{equation}
Its kernel is $\GSpin(V)$. By Lemma~\ref{lemma:homogeneous}, we have
\[
\alpha(g)=\sign(g)g,\qquad
\overline g=\sign(g)g^*,\qquad N(g)=\sign(g)gg^*.
\]
Choose an anisotropic vector $\epsilon\in V$ and put
$\theta=\operatorname{Int}(\epsilon)|_{\GSpin(V)}$.
Since $\epsilon^2=q(\epsilon)\in F^\times$, we have $\theta^2=1$. For a representation $\sigma$ of $\GSpin(V)$, we let
\[
\sigma^\theta(g)=\sigma(\epsilon^{-1}g\epsilon).
\]
The action on isomorphism classes is independent of $\epsilon$,
since any two representatives of the nonidentity component differ
by an element of $\GSpin(V)$.
In odd dimension this action is inner, as explained in
\S\ref{sec:LLCGPin-odd}.
Later, the representatives are chosen to preserve
a Whittaker datum in \S\ref{ss:GPinconventions}.
For representations $\sigma$ and $\pi$ of $\GSpin(V)$,
we write $\sigma\sim_\theta\pi$ if $\sigma\cong\pi$ or $\sigma\cong\pi^\theta.$
\begin{remark}\label{rem:theta-pinning}
Suppose that $V=V_{2n}$ is quasi-split, with $n\geq 2$.
When a pinning is needed, we take $\epsilon$ to be a nonzero
trace-zero element of $E$ in \eqref{eq:quadratic-model}.
The reflection $P(\epsilon)$ preserves the standard Borel pair
$(B_0,T)$ and the generic character $\mu_c$ of
\cite[\S2.2]{AG17}. Once a nontrivial additive character of $F$
is fixed, these data determine an $F$-pinning of $\SO(V)$
(cf.~\cite[\S3.4]{Kal26}). Since $P$ identifies the corresponding
root subgroups, $\theta$ preserves the lifted $F$-pinning of
$\GSpin(V)$.
\end{remark}

We note that while we consider the group $\GPin(V)$ to be quasi-split, this is merely our convention. Indeed, it is possible that we are outside the notions of quasi-split reductive groups as considered in \cite[\S3.1]{Kal26} (which is also used in \cite[Definition 3.1]{CHLLRXS26}). We will remark on this in Lemma \ref{lemma qs comparison}.

\subsection{Clifford theory for the index-two extension}\label{ss:clifford-theory}
In this section, we prove the following lemma which relates the representation theory of general Spin and general Pin groups.

\begin{lemma}\label{lem:clifford}
Let $\pi\in\Irr(\GPin(V))$. Then exactly one of the following holds:
\begin{enumerate}
\item[(A)] The restriction $\pi|_{\GSpin(V)}=\sigma$ is irreducible.
Then $\sigma^\theta\cong\sigma$ and $\pi\not\cong\pi\otimes\sign$.
The representation $\sigma$ has exactly two extensions to $\GPin(V)$,
namely $\pi$ and $\pi\otimes\sign$.
\item[(B)] The restriction is $\pi|_{\GSpin(V)}=\sigma\oplus\sigma^\theta$,
where $\sigma^\theta\not\cong\sigma$. Then $\sigma$ has no extension to
$\GPin(V)$, and $\pi\cong\Ind_{\GSpin(V)}^{\GPin(V)}\sigma$ is the unique
irreducible representation whose restriction is
$\sigma\oplus\sigma^\theta$. Moreover, $\pi\cong\pi\otimes\sign$.
\end{enumerate}
The following assertions also hold.
\begin{enumerate}
\item[(C)] In case \textup{(A)}, the two extensions are obtained explicitly as
follows. Choose an intertwiner $A\colon\sigma\xrightarrow{\ \sim\ }\sigma^\theta$.  Then $A^2$ is a scalar, which after rescaling we may and do normalize to
$A^2=\sigma(\epsilon^2)=\omega_\sigma(q(\epsilon))$, and the two extensions are
given by $\pi(g)=\sigma(g)$ for $g\in\GSpin(V)$ together with $\pi(\epsilon)=\pm A$.
Furthermore $\Ind_{\GSpin(V)}^{\GPin(V)}\sigma\cong\pi\oplus(\pi\otimes\sign)$.
\item[(D)] Restriction and induction induce mutually inverse canonical bijections
\[
\Irr(\GPin(V))/\!\sim_{\sign}\ \longleftrightarrow\ \Irr(\GSpin(V))/\!\sim_{\theta},
\]
where $\pi\sim_{\sign}\pi\otimes\sign$ and $\sigma\sim_{\theta}\sigma^\theta$.
\item[(E)] $\pi$ is tempered (resp.\ unitary) if and only if the irreducible
constituents of $\pi|_{\GSpin(V)}$ are. If $\dim V\geq3$, the same equivalence holds for
square-integrability modulo the respective centers. In every positive even
dimension,
$\omega_\pi|_{Z^\circ(F)}=\omega_\sigma|_{Z^\circ(F)}$
for every irreducible constituent $\sigma$ of $\pi|_{\GSpin(V)}$.
\end{enumerate}
\end{lemma}

\begin{proof} The proof is primarily an exercise in Clifford-Mackey theory. We provide the details for convenience.
By Clifford theory for the open normal subgroup $\GSpin(V)$ of index two,
it suffices to consider the orbit of an irreducible representation
$\sigma$ under $\theta$. Let us treat the two possibilities.

Suppose first that $\sigma^\theta\cong\sigma$. Choose a nonzero intertwiner
$A$ with
\[
A\sigma(h)A^{-1}=\sigma(\epsilon h\epsilon^{-1})\qquad(h\in \GSpin(V)).
\]
Since $\epsilon^2\in Z^\circ(F)$, by Schur's lemma,  $A^2$ is a scalar.
Rescaling $A$, we may assume that
$A^2=\sigma(\epsilon^2)=\omega_\sigma(q(\epsilon))$.
The relations in $\GPin(V)=\GSpin(V)\sqcup\epsilon \GSpin(V)$ now give two extensions $\pi_+$ and
$\pi_-$ with $\pi_\pm(\epsilon)=\pm A$. They are irreducible because their
restriction to $\GSpin(V)$ is irreducible. They are inequivalent since an equivalence
would restrict to a scalar automorphism of $\sigma$ and could not conjugate
$A$ to $-A$.

If $\pi_1$ and $\pi_2$ are any two extensions of $\sigma$, identify their restrictions
with $\sigma$ on one space and put $A_i=\pi_i(\epsilon)$. Then
$A_2^{-1}A_1\in\End_{\GSpin(V)}(\sigma)=\mathbb C$, so $A_1=tA_2$.
The equality $A_1^2=A_2^2=\sigma(\epsilon^2)$ gives $t^2=1$.
Thus these are the only two extensions. Frobenius reciprocity gives
maps from $\Ind_{\GSpin(V)}^{\GPin(V)}\sigma$ onto both extensions.  Together they give
\[
\Ind_{\GSpin(V)}^{\GPin(V)}\sigma\cong\pi_+\oplus\pi_-.
\]
Indeed, after restriction to $\GSpin(V)$, both sides have length two and the two
inequivalent quotient maps are independent. Every irreducible representation of $\GPin(V)$
whose restriction to $\GSpin(V)$ contains $\sigma$ must be a quotient of this induced
representation by Frobenius reciprocity. This proves (A) and (C).

Suppose next that $\sigma^\theta\not\cong\sigma$. Mackey's formula gives
$(\Ind_{\GSpin(V)}^{\GPin(V)}\sigma)|_{\GSpin(V)}\cong\sigma\oplus\sigma^\theta$.
Any subrepresentation $\pi$ of $\Ind_{\GSpin(V)}^{\GPin(V)}\sigma$ has that \[\pi|_{\GSpin(V)}\leq (\Ind_{\GSpin(V)}^{\GPin(V)}\sigma)|_{\GSpin(V)}\cong\sigma\oplus\sigma^\theta.\] Consequently, at least one of $\sigma$ or $\sigma^\theta$ must be a subrepresentation of $\pi|_{\GSpin(V)}.$ Since $\pi$ is a representation of $\GPin(V)$, it is stable under conjugation by $\epsilon$. However, this sends $\sigma$ to $\sigma^\theta$ and so $\sigma^\theta$ must also be a subrepresentation of $\pi|_{\GSpin(V)}.$
That is, an extension of $\sigma$ alone would make $\sigma$ $\theta$-invariant, so
none exists (as it would contradict our assumption). Frobenius reciprocity shows that every irreducible representation above this orbit is $\Ind_{\GSpin(V)}^{\GPin(V)}\sigma$, and
\[
(\Ind_{\GSpin(V)}^{\GPin(V)}\sigma)\otimes\sign
 \cong\Ind_{\GSpin(V)}^{\GPin(V)}(\sigma\otimes\sign|_{\GSpin(V)})
 =\Ind_{\GSpin(V)}^{\GPin(V)}\sigma.
\]
This proves (B). 

Next we note that every irreducible representation of $\GPin(V)$ arises from
one of these two types of $\GSpin(V)$-orbits by Mackey theory. Hence (D) follows as well.

For (E), unitarity is preserved by restriction. Conversely, assume that $\sigma$ is a unitary constituent of $\pi|_{\GSpin(V)}$. Then $\sigma^\theta$ is unitary also.  By (A) or (B), $\pi|_{\GSpin(V)}$ admits a $\GSpin(V)$-invariant positive definite Hermitian form $B$. For $v,w\in V_\pi$, set
\[
B'(v,w)=B(v,w)+B(\pi(\epsilon)v,\pi(\epsilon)w)).
\]
Since $\GSpin(V)$ is a normal subgroup of $\GPin(V)$, $B'$ is $\GPin(V)$-invariant. Furthermore, since $\epsilon^2\in\GSpin(V)$, we have that $\pi(\epsilon)$ interchanges the summands. Consequently, $B'$ is a $\GPin(V)$-invariant positive definite Hermitian form and so $\pi$ is unitary.

Temperedness is also preserved and detected by restriction to finite-index
open subgroups, or equivalently by the finite-index restriction and induction
properties of the left regular representation.

If $\dim V\geq3$, the quotients
$Z(\GPin(V))/Z^\circ$ and $Z(\GSpin(V))/Z^\circ$ are both finite. The $L^2$-norms of matrix coefficients modulo $Z^\circ(F)$ then differ only by a
finite sum over cosets, so square-integrability modulo the respective
centers is equivalent. See also \cite[\S\S2,4]{GK82} and
\cite[Lemma 1.1]{Tad92}. The scalar central characters agree because
$Z^\circ$ is contained in $\GSpin(V)$. We note that when $\dim V=2$, the full center of $\GSpin(V)$ is larger, which is why the square-integrability assertion is stated
only for $\dim V\geq4$.
\end{proof}

\subsection{Dual groups and parameter notation}
\label{ss:parameter-notation}

Put $\WDF=W_F\times\SL_2(\BC)$. An $L$-parameter is a continuous admissible homomorphism $\phi:WD_F\rightarrow{}^LG$, algebraic on $\SL_2(\BC)$ and semisimple on Weil elements in the usual sense.  We note that we only consider quasi-split groups and so the usual relevance condition is automatic.

For the split odd-dimensional group, with $n\geq1$, we have
\[
\widehat{\GSpin(V_{2n+1})}=\GSp_{2n}(\BC),\qquad
{}^L\GSpin(V_{2n+1})=\GSp_{2n}(\BC)\times W_F.
\]
Its $L$-parameters may therefore be viewed as admissible homomorphisms
$\WDF\to\GSp_{2n}(\BC)$, up to $\GSp_{2n}(\BC)$-conjugacy. We let $\Phi(\GSpin(V))$ denote the set of $L$-parameters up to $\GSp_{2n}(\BC)$-conjugacy. When it is clear in context, given $\phi\in\Phi(\GSpin(V))$, we let $\phi:WD_F\rightarrow \GSp_{2n}(\BC)$ also denote a choice of representative for the $\GSp_{2n}(\BC)$-conjugacy.

Let us next consider $V=V_{2n}$, with $n\geq2$. Then
\[
\widehat{\GSpin(V)}=\GSO_{2n}(\BC),\qquad
{}^L\GSpin(V)=\GSO_{2n}(\BC)\rtimes W_F.
\]
Fix a pinning of $\GSO_{2n}(\BC)$ and choose
$h\in\Orthog_{2n}(\BC)\smallsetminus\SO_{2n}(\BC)$
with $h^2=1$ such that $\Ad(h)$ preserves the chosen
pinning, fixes the scalar center pointwise, and induces
the automorphism of the Dynkin diagram of type $D_n$
which interchanges $\alpha_{n-1}$ and $\alpha_n$
and fixes all other simple roots. Write $\chi_V(w)=(-1)^{e(w)}$ and set
$t(w)=h^{e(w)}$. The Weil action is conjugation by $t(w)$,
and the standard map is
\[
\GSO_{2n}(\BC)\rtimes W_F\longrightarrow\GO_{2n}(\BC),
\qquad (g,w)\longmapsto gt(w).
\]
This gives the following realization of the $L$-parameters for $\GSpin(V)$:
\[
\begin{aligned}
\Phi(\GSpin(V))
&=\bigl\{\phi:\WDF\to\GO_{2n}(\BC)\text{ admissible}:\nobreak\ 
             \det\phi=\nu_\phi^{\,n}\chi_V\bigr\}\\
&\hspace{2em}/\,\GSO_{2n}(\BC)\text{-conjugacy},
\end{aligned}
\]
where $\nu$ is the similitude character and $\nu_\phi=\nu\circ\phi$.

\begin{remark}
    Consider $\GSpin(V)$ where $\dim V$ is even. Recall from Remark \ref{rem:theta-pinning} that the outer automorphism $\theta$ may be chosen so as to preserve an $F$-pinning. The $F$-pinning induces a dual pinning of $\GSO_{2n}(\BC)$ and hence a dual automorphism $\hat{\theta}$. In this case, we have $\hat{\theta}=\Ad(h),$ where $h$ is chosen as above such that $\Ad(h)$ preserves the dual pinning.
\end{remark}

The standard representation, denoted $\mathrm{std}$, is the one arising from the inclusions \[\GO_{2n}(\BC)\rightarrow\GL_{2n}(\BC), \qquad \GSp_{2n}(\BC)\rightarrow\GL_{2n}(\BC).\]
Given $\phi\in\Phi(\GSpin(V))$, we write $\phi^{\GL}$ for the composition of $\phi$ with the standard representation, and let $\omega_\phi$ be the
character of $F^\times$ corresponding to $\nu_\phi$ by local
class field theory. We note that the map $\phi\mapsto\phi^\GL$ is generally not one-to-one for two reasons. First, we need to track the similitude character, i.e., we consider the map $\phi\mapsto(\phi^\GL,\nu_\phi)$ which is induced from the maps
\[\GO_{2n}(\BC)\rightarrow\GL_{2n}(\BC)\times\GL_1(\BC), \qquad \GSp_{2n}(\BC)\rightarrow\GL_{2n}(\BC)\times\GL_1(\BC).\]
The $\GL_1(\BC)$-factors are obtained by taking the similitude. In doing so, the map $\phi\mapsto(\phi^\GL,\nu_\phi)$ becomes one-to-one on $\Phi(\GSpin(V))$ when $\dim V$ is odd.
The second issue is that when $\dim V=2n$ is even, the outer action on $\GSO_{2n}(\BC)$ becomes inner in $\GL_{2n}(\BC)$. For this reason, we define $L$-parameters of $\GPin(V)$ to be those of $\GSpin(V)$, but taken  up to
$\GO_{2n}(\BC)$-conjugacy, with the same discriminant condition. That is, 
\[
\begin{aligned}
\Phi(\GPin(V))
&=\bigl\{\phi:\WDF\to\GO_{2n}(\BC)\text{ admissible}:\nobreak\ 
             \det\phi=\nu_\phi^{\,n}\chi_{V}\bigr\}\\
&\hspace{2em}/\,\GO_{2n}(\BC)\text{-conjugacy}.
\end{aligned}
\]
Given $\phi_1,\phi_2\in\Phi(\GSpin(V_{2n}))$, we write $\phi_1\sim\phi_2$ if they are $\GO_{2n}(\BC)$-conjugate (see Definition~\ref{def:PhiGPin}).
Thus the map $\phi\mapsto(\phi^\GL,\nu_\phi)$ may be two-to-one on $\Phi(\GSpin(V))$, but becomes one-to-one when passing to $\Phi(\GPin(V)).$

The contragredient of the standard representation $\mathrm{std}$ is $\mathrm{std}^\vee\cong\mathrm{std}\otimes\lambda^{-1}$ where $\lambda$ denotes the similitude of the complex dual group. Thus we obtain the below equation.
\[
(\phi^{\GL})^\vee\otimes\nu_\phi\cong\phi^{\GL}.
\]
An irreducible constituent is called $\nu_\phi$-orthogonal or
$\nu_\phi$-symplectic according to whether its twisted self-duality is
realized by a symmetric or alternating pairing, respectively. Let $\breve\Phi(\GSpin(V))$ be the subset of $L$-parameters
 which contain an odd-dimensional irreducible constituent of
$\nu_\phi$-orthogonal type. 

Next, we discuss the component groups of these $L$-parameters along with the connections between the connected and disconnected cases. We note that these component groups are crucial in stating the local Langlands correspondences later (Desiderata \ref{des:GSpin} and \ref{des:GSpin-odd} and Theorem \ref{thm:LLCGPin}).

In general, for $\phi\in \Phi(\GSpin(V))$, we let $Z=Z(\widehat{\GSpin(V)})^{W_F}$ and consider the component group
\[
 S_\phi
 =\pi_0\bigl(\Cent(\Imm\phi,\widehat{\GSpin(V)})/Z\bigr).
\]
In the case that $\dim V$ is odd, this centralizer is well-understood. 

The even dimensional case requires a bit of finesse. We change our notation to mirror the even orthogonal case in \cite[\S3]{AG17}.
For $\phi\in \Phi(\GSpin(V_{2n}))$, put $Z=\BC^\times\cdot1_{2n}{=Z(\GO_{2n}(\BC))^{W_F}=Z(\GSO_{2n}(\BC))^{W_F}}$ and
define
\[
\begin{aligned}
\mathcal A_\phi
 &=\pi_0\bigl(\Cent(\Imm\phi,\GO_{2n}(\BC))/Z\bigr),\\
\mathcal A_\phi^+
 &=\pi_0\bigl(\Cent(\Imm\phi,\GSO_{2n}(\BC))/Z\bigr).
\end{aligned}
\]
To compare with the isometry centralizer, set
\[
C_1=\Cent(\Imm\phi,\GO_{2n}(\BC))\cap\Orthog_{2n}(\BC),
\qquad A_\phi^+=\pi_0(C_1\cap\SO_{2n}(\BC)).
\]
If $z_\phi$ is the class of $-1_{2n}$ in $A_\phi^+$, then
\[
\mathcal A_\phi^+\cong A_\phi^+/\langle z_\phi\rangle.
\]
Thus $A_\phi^+$ is formed before quotienting by scalar
similitudes. The centralizer calculation and this identification
are proved in Lemma~\ref{lem:dualdichotomy} below. We note that the following lemma is the dual counterpart of Lemma~\ref{lem:clifford}.

\begin{lemma}\label{lem:dualdichotomy}
Let $\phi\in\Phi(\GSpin(V_{2n}))$. The following assertions hold.
\begin{enumerate}
\item $\mathcal A_\phi^{+}\subseteq\mathcal A_\phi$ with index $1$ or $2$.
The character
\[
\det\,\nu^{-n}:\Cent(\Imm\phi,\GO_{2n}(\BC))\longrightarrow\{\pm1\}
\]
is trivial on $Z$ and is constant on
connected components. Hence it
induces a character
\[
\zeta\colon\mathcal A_\phi\longrightarrow\{\pm1\},
\]
whose kernel is $\mathcal A_\phi^{+}$.
\item The following are equivalent:
\begin{itemize}
\item[(i)] $\phi\in\breve\Phi(\GSpin(V_{2n}))$;
\item[(ii)] $\mathcal A_\phi^{+}\subsetneq\mathcal A_\phi$, equivalently
$\zeta\neq1$, equivalently $[\mathcal A_\phi:\mathcal A_\phi^{+}]=2$;
\item[(iii)] the conjugacy class of $\phi$ under $\GO_{2n}(\BC)$ is a
single conjugacy class under $\GSO_{2n}(\BC)$.
\end{itemize}
If these fail, then $\mathcal A_\phi=\mathcal A_\phi^{+}$ and the
$\GO_{2n}(\BC)$-class of $\phi$ is the disjoint union of exactly two
$\GSO_{2n}(\BC)$-classes, namely those of $\phi$ and of
$\phi^{\widehat\theta}:=\mathrm{Int}(h)\circ\phi$ for any
$h\in\GO_{2n}(\BC)\smallsetminus\GSO_{2n}(\BC)$.
\item The component group $\mathcal A_\phi$ is an elementary abelian $2$-group. More precisely,
writing $\phi=\bigoplus_i m_i\phi_i$ with the $\phi_i$ irreducible and pairwise
inequivalent, we have
\[
\begin{gathered}
\Cent(\Imm\phi,\GO_{2n}(\BC))\\
=Z\cdot\Bigl(
\prod_{i\ \nu_\phi\text{-orth.}}\Orthog(m_i,\BC)\times
\prod_{i\ \nu_\phi\text{-symp.}}\Sp(m_i,\BC)\times
\prod_{\{i,i^\vee\}}\GL(m_i,\BC)\Bigr),
\end{gathered}
\]
and $\mathcal A_\phi\cong\bigl(\prod_{i\ \nu_\phi\text{-orth.}}\Z/2\Z\bigr)/
\langle z_\phi\rangle$, where $z_\phi$ is the class of $-1_{2n}$. The character
$\zeta$ sends the generator $a_i$ attached to a $\nu_\phi$-orthogonal $\phi_i$
to $(-1)^{\dim\phi_i}$. Each $a_i$ may be represented by an element of $C_1$
squaring to $1$, whose $(-1)$-eigenspace on the space of $\phi$ is a copy of $\phi_i$
inside the $\phi_i$-isotypic summand (and hence has dimension $\dim\phi_i$).
\end{enumerate}
\end{lemma}

\begin{proof}
Write $C=\Cent(\Imm\phi,\GO_{2n}(\BC))$, $C^{+}=C\cap\GSO_{2n}(\BC)$ and
\[
C_1=C\cap\ker\nu=C\cap\Orthog_{2n}(\BC),
\]
the subgroup of isometries in $C$.

First, every connected component of $C$ meets $C_1$. Indeed, if $g\in C$ has
$\nu(g)=\lambda$, choose $z\in\BC^\times$ with $z^2=\lambda^{-1}$. Since
$Z\subseteq C$ and $Z$ is connected, $zg$ lies in $C_1$ and in the same
component as $g$. Hence $C=Z\cdot C_1$. For $h\in C_1$ and
$z\in\BC^\times$, the condition $zh\in\GSO_{2n}(\BC)$ is equivalent to
$z^{2n}\det h=z^{2n}$, and hence to $\det h=1$. Therefore
\begin{equation}\label{eq:zeta}
C/C^{+}\ \xrightarrow{\ \sim\ }\ \det(C_1)\subseteq\{\pm1\}.
\end{equation}
The character $\det\,\nu^{-n}$ has kernel $C^+$ and is locally constant,
so $C^+$ is a union of connected components of $C$. In particular,
\[
C^\circ\subseteq C^+,
\qquad (C^+)^\circ=C^\circ.
\]
Since $Z$ is connected, $Z\subseteq C^\circ$, and therefore
\[
\mathcal A_\phi^+
\cong C^+/C^\circ
\lhook\joinrel\longrightarrow C/C^\circ
\cong\mathcal A_\phi.
\]
Moreover, $\det\,\nu^{-n}$ is trivial on $Z$, since
$\det(z\cdot1_{2n})=z^{2n}=\nu(z\cdot1_{2n})^n$.
It thus induces $\zeta$ on $\mathcal A_\phi$, and the image of the
inclusion just displayed is exactly its kernel. Equation \eqref{eq:zeta}
shows that this kernel has index $1$ or $2$, proving (1).
Note also that $\det(-1_{2n})\nu(-1_{2n})^{-n}=1$, so the character
is compatible with the quotient by $z_\phi$.

Next, consider the action on the multiplicity spaces of $\phi$.
The usual centralizer computation gives the product decomposition in
(3); see \cite[Equation (1.4.8)]{Art13} or \cite[\S4]{GGP12} when $\nu_\phi=1$. The same argument applies
with $\nu_\phi$-twisted self-duality. Namely, a $\nu_\phi$-orthogonal
constituent $\phi_i$ contributes
$\Orthog(m_i,\BC)$ acting on its multiplicity space, a $\nu_\phi$-symplectic
$\phi_i$ contributes $\Sp(m_i,\BC)$, and a pair
$\{\phi_i,\phi_i^\vee\otimes\nu_\phi\}$ of constituents which are not
$\nu_\phi$-self-dual contributes a diagonally embedded $\GL(m_i,\BC)$.
Consequently $\pi_0(C_1)=\prod_{i\ \nu_\phi\text{-orth.}}\Z/2\Z$, generated by
elements $a_i$ acting on the $\phi_i$-isotypic part through an element of
$\Orthog(m_i,\BC)$ of determinant $-1$ and trivially elsewhere.  Taking that
element to be the reflection in a nondegenerate line of the multiplicity space,
we may assume $a_i^{2}=1$, in which case the $(-1)$-eigenspace of $a_i$ on the
space of $\phi$ is a copy of $\phi_i$. Such an $a_i$
has $\det(a_i)=(-1)^{\dim\phi_i}$ as an element of $\GL_{2n}(\BC)$, whence
$\zeta(a_i)=(-1)^{\dim\phi_i}$. Since $Z$ is connected and
$Z\cap C_1=\{\pm 1_{2n}\}$, we get $\mathcal A_\phi=\pi_0(C/Z)\cong
\pi_0(C_1)/\langle z_\phi\rangle$, as asserted in (3). This is compatible with
the identification $\mathcal A_\phi^{+}\cong A^{+}_\phi/\langle z_\phi\rangle$
of \S\ref{ss:parameter-notation} (with $A_\phi^+$ defined there using the
twisted symmetric pairing).

It follows that $\det(C_1)=\{\pm1\}$ if and only if some
$\nu_\phi$-orthogonal constituent $\phi_i$ has odd dimension.
By \eqref{eq:zeta}, this proves the equivalence of (i) and (ii).

To prove the equivalence of (ii) and (iii), fix
$h\in\GO_{2n}(\BC)\smallsetminus\GSO_{2n}(\BC)$. The $\GO_{2n}(\BC)$-class of
$\phi$ is the union of the $\GSO_{2n}(\BC)$-classes of $\phi$ and of
$\mathrm{Int}(h)\circ\phi$, and these two coincide if and only if there is
$g\in\GSO_{2n}(\BC)$ with $\mathrm{Int}(gh)\circ\phi=\phi$.
This is equivalent to $C\not\subseteq\GSO_{2n}(\BC)$, which is (ii).
This completes the proof.
\end{proof}

\begin{remark}\label{rem:breveFix}
Lemma~\ref{lem:dualdichotomy} shows that $\phi\in\breve\Phi(\GSpin(V_{2n}))$ if
and only if $\mathcal A_\phi\neq\mathcal A_\phi^{+}$ (in which case the index is
$2$), while $\phi\notin\breve\Phi(\GSpin(V_{2n}))$ if and only if
$\mathcal A_\phi=\mathcal A_\phi^{+}$. This matches the orthogonal case: in the
notation of \cite{AG17} one has $\phi\in\Phi^{\varepsilon}(\SO(V_{2n}))$ if and
only if $A_\phi\neq A_\phi^{+}$, as is used for instance in the proof of
\cite[Theorem 3.17]{AG17}.
\end{remark}

In general (meaning in both even and odd dimensions), an $L$-parameter is called tempered if its restriction to $W_F$ is bounded. We write $\Phi_{\mathrm{temp}}$ for the set of tempered $L$-parameters and let $\Phi_{\mathrm{disc}}\subseteq\Phi_{\mathrm{temp}}$ denote those
whose centralizer modulo the dual center is
finite. Among tempered even-dimensional $L$-parameters, this means that the standard
representation is multiplicity free and every irreducible constituent
is $\nu_\phi$-orthogonal.

\endgroup

\section{\texorpdfstring{The weak correspondence for $\GSpin(V_{2n})$}{}}\label{sec:weak-even}
\begingroup
\setlength{\emergencystretch}{3em}

In this section we formulate the weak local Langlands correspondence
for even general Spin groups. We first discuss the Whittaker datum, then state the correspondence (Desideratum \ref{des:GSpin}) and lastly
discuss an assertion concerning the outer involution.

Throughout this section, we let
$V=V_{2n}$ be the quasi-split space associated to $(d,c)$, with $n\geq2$.
We also use the Clifford groups, scalar torus $Z^\circ$, projection $P$,
spinor norm $N$, and outer involution $\theta$ of
\S\ref{ss:clifford-groups}, the parameter and component-group notation of
\S\ref{ss:parameter-notation}.

\subsection{Whittaker data}\label{ss:change-whittaker}

Let $B$ be a Borel subgroup of $\GSpin(V)$ containing a maximal torus $T$ and unipotent radical $U$. A Whittaker datum is a $T$-orbit of generic characters of $U$.
For the even-dimensional
space associated to $(d,c)$, put
\[
\mathcal C_V=cN_{E/F}(E^\times).
\]
\begin{lemma}\label{lem: Whittaker data}
    The set of Whittaker data of is in bijection with $\mathcal C_V/F^{\times2}$.
\end{lemma}
\begin{proof}
    By \cite[\S12]{GGP12}, the Whittaker data for the 
group $\SO(V)$ are indexed by
\[
\mathcal C_V/F^{\times2}
   =cN_{E/F}(E^\times)/F^{\times2}.
\]
The projection $P:\GSpin(V)\to\SO(V)$ is surjective and
identifies the unipotent radicals of corresponding Borel subgroups.
It therefore gives the same indexing for $\GSpin(V)$.
\end{proof}

We write $\mathfrak w_{c'}$ and $\mu_{c'}$ for the Whittaker datum and
generic character indexed by $c'\in\mathcal C_V$.
We note that, for split $V$, the norm is surjective and $\mathcal C_V=F^\times$.

Let us define a character of $\mathcal A_\phi^+$ analogous to the
orthogonal character of \cite[\S4]{GGP12}. Write
$\phi=\bigoplus_i m_i\phi_i$, with pairwise inequivalent irreducible $\phi_i$,
and let $I_{\mathrm{orth}}$ be the indices of the $\nu_\phi$-orthogonal
constituents. Define
\[
\begin{split}
B_\phi&=(\mathbb Z/2\mathbb Z)^{I_{\mathrm{orth}}},
\qquad z_\phi=(m_i\bmod2)_{i\in I_{\mathrm{orth}}},\\
B_\phi^+&=\left\{a=(a_i)\in B_\phi:
       \sum_i a_i\dim\phi_i\equiv0\pmod2\right\}.
\end{split}
\]
The total dimension of $\phi$ is even, so $z_\phi\in B_\phi^+$.
Lemma~\ref{lem:dualdichotomy} gives
\[
\mathcal A_\phi\cong B_\phi/\langle z_\phi\rangle,
\qquad
\mathcal A_\phi^+\cong B_\phi^+/\langle z_\phi\rangle.
\]
For $a\in B_\phi$, using the representatives $a_i\in\{0,1\}$, put
$\phi^a=\bigoplus_{a_i=1}\phi_i$. 

For $a\in B_\phi^+$ the expression
\[
D_\phi(a)=\det(\phi^a)\,
          \nu_\phi^{-\dim(\phi^a)/2}
\]
is a well-defined quadratic character of $W_F$. Moreover,
$a\mapsto D_\phi(a)$ is a homomorphism: the identity
$(\det\phi_i)^2=\nu_\phi^{\dim\phi_i}$ makes any constituent selected twice
cancel from the normalized determinant. This also explains why the
definition is independent of an involutive representative in $C_1$.
Changing the representative within its connected component changes the
$(-1)$-eigenspace by blocks with trivial normalized determinant. Indeed,
two copies of a $\nu_\phi$-orthogonal constituent contribute $1$, as do
a $\nu_\phi$-symplectic block and a paired non-self-dual block. Hence
\[
D_\phi(z_\phi)=\det\phi\,\nu_\phi^{-n}=\chi_V.
\]
Note that this is an equality of normalized determinants, although
$\phi^{z_\phi}$ need not be isomorphic to $\phi$.

For $t\in F^\times$, view $D_\phi(a)$ as a character of $F^\times$ by local
class field theory and set
\begin{equation}\label{eq:etaphi}
\eta_{\phi,t}(\bar a)=D_\phi(a)(t),
\qquad \bar a\in\mathcal A_\phi^+.
\end{equation}
This descends from $B_\phi^+$ to $\mathcal A_\phi^+$ exactly when
$\chi_V(t)=1$, equivalently when $t\in N_{E/F}(E^\times)$. For $c_1,c_2\in\mathcal C_V$, the ratio $c_2/c_1$ is a norm. Hence \eqref{eq:etaphi} gives a character $\eta_{\phi,c_2/c_1}$ of $\mathcal A_\phi^+$.

\subsection{The weak local Langlands correspondence}

We now state the weak local Langlands correspondence for $\GSpin(V)$.
As in the even orthogonal case, it is formulated on classes modulo
the outer action (see \cite[Desideratum 3.5]{AG17}).

\begin{desideratum}[Weak LLC for quasi-split $\GSpin(V_{2n})$]\label{des:GSpin}
Let $V=V_{2n}$ be associated to $(d,c)$, with $n\geq2$.
\begin{enumerate}
\item There is a canonical finite-to-one surjection
\[
\mathcal L^0:\Irr(\GSpin(V))/\!\sim_\theta
\longrightarrow\Phi(\GSpin(V))/\!\sim,
\]
compatible with scalar central characters:
$\omega_\sigma|_{Z^\circ(F)}=\omega_\phi$ when
$\mathcal L^0([\sigma])=[\phi]$. Its fiber is denoted $\Pi^0_\phi=\Pi_\phi(\GSpin(V))$.

\item For every Whittaker datum $\mathfrak w_{c'}$, with
$c'\in\mathcal C_V$, there is a canonical bijection
\[
\iota_{c'}:\Pi^0_\phi\longrightarrow\widehat{\mathcal A_\phi^+}.
\]
Equivalent Whittaker data give the same bijection.

\item The correspondence has the following temperedness, discreteness,
and genericity properties.
A parameter is tempered (resp.\ discrete tempered) exactly when the
members of its packet are tempered (resp.\ square-integrable modulo
center). For each fixed $c'\in\mathcal C_V$, regularity of $L(s,\phi,\Ad)$ at $s=1$ (such $\phi$ is called generic) is equivalent to the existence of a $\mu_{c'}$-generic representation in the packet $\Pi_\phi^0$. When it exists, this class is unique and is the trivial representation $\mathbf1$ under $\iota_{c'}$.

\item The following are equivalent:
\begin{itemize}
\item $\phi\in\breve\Phi(\GSpin(V))/\!\sim$;
\item some $[\sigma]\in\Pi^0_\phi$ satisfies $\sigma^\theta\cong\sigma$;
\item all $[\sigma]\in\Pi^0_\phi$ satisfy $\sigma^\theta\cong\sigma$.
\end{itemize}

\item For $c_1,c_2\in\mathcal C_V$ and $[\sigma]\in\Pi^0_\phi$,
\[
\iota_{c_2}([\sigma])=
\iota_{c_1}([\sigma])\otimes\eta_{\phi,c_2/c_1}.
\]
Here $c_2/c_1\in N_{E/F}(E^\times)$, so \eqref{eq:etaphi} is defined.

\item When $\GSpin(V)$ is unramified, fix a hyperspecial subgroup which is stable under
a representative of the outer involution, and choose
a compatible unramified Whittaker datum $\mathfrak w_{c_{\mathrm{ur}}}$.
For unramified $\phi$, there is a unique spherical class $[\sigma]\in\Pi^0_\phi$ and
$\iota_{c_{\mathrm{ur}}}([\sigma])=\mathbf1$.
Here spherical means that $\sigma$ has a
nonzero vector fixed by the chosen hyperspecial subgroup.
\end{enumerate}
\end{desideratum}

Note that (2) is assumed for every parameter, including non-tempered
parameters. We use this assumption in the packet construction of the
next section. When $\dim V\in\{4,6\}$ and $V$ is split, a local Langlands correspondence is defined by Asgari and Choiy (\cite{AC17}; see Theorems \ref{thm LLC GSpin(4)} and \ref{thm LLC GSpin(6)}). In this case, much of the above desideratum is known (see Proposition \ref{prop:low- rank LLC GSpin}). 

For now, we continue to consider the general setting and focus on Desideratum \ref{des:GSpin}(4). Specifically, we will prove that Desideratum \ref{des:GSpin}(4) holds (see Proposition \ref{prop:des14-fixedness}) under the assumption that there is a compatibility with the projection to $\SO(V)$ (see Equation \eqref{eq:des14-square-packets}). We note that this is an expected assumption as it is an instance of Langlands functoriality. 

Fix an anisotropic vector
$\epsilon\in V$, and put
$\theta=\operatorname{Int}(\epsilon)|_{\GSpin(V)}$,
$r=P(\epsilon)\in\Orthog(V)\smallsetminus\SO(V)$, and
$\bar\theta=\operatorname{Int}(r)|_{\SO(V)}$. Then
\[
 P\circ\theta=\bar\theta\circ P,\qquad N\circ\theta=N.
\]
For a smooth character $\eta$ of $F^\times$, denote its Weil-group character
by $\eta_W$, extended trivially to the $\SL_2(\BC)$-factor of $\WDF$.

Suppose that $\omega_\phi=\eta^2$. Put
$\phi_0=\eta_W^{-1}\otimes\phi$ and require
\begin{equation}\label{eq:des14-square-packets}
 \Pi^0_\phi=
 \left\{\left[(\tau\circ P)\otimes(\eta\circ N)\right]:
       [\tau]\in\Pi^{\SO,0}_{\phi_0}\right\}.
\end{equation}
Here $\Pi^{\SO,0}_{\phi_0}$ is the established weak $L$-packet on the
 quasi-split group $\SO(V)$, taken modulo $\bar\theta$ (\cite[Theorem 1.5.1]{Art13}; see also \cite[Theorem 3.6]{AG17}).
Since
\[
 \nu_{\phi_0}=1,\qquad
 \det\phi_0=\eta_W^{-2n}\det\phi=\chi_V,
\]
$\phi_0$ is a parameter for $\SO(V)$, including when $V$ is nonsplit.
We note that the representations of the right hand side of \eqref{eq:des14-square-packets} are irreducible. Indeed, since $P:\GSpin(V)\to\SO(V)$ is surjective on $F$-points, the inflation $\tau\circ P$
of an irreducible representation $\tau$ of $\SO(V)$ is
irreducible (and twisting by the character $\eta\circ N$ preserves
irreducibility). Moreover, since
$P\circ\theta=\bar\theta\circ P$ and $N\circ\theta=N$, we have
\[
 \bigl((\tau\circ P)\otimes(\eta\circ N)\bigr)^\theta
 \cong
 (\tau^{\bar\theta}\circ P)\otimes(\eta\circ N).
\]
Thus the right-hand side of \eqref{eq:des14-square-packets}
is a well-defined subset of
$\Irr(\GSpin(V))/\!\sim_\theta$.

We note that
\eqref{eq:des14-square-packets} constructs the weak $L$-packet by inflation
along $P$ and twisting by $\eta\circ N$. This only concerns
the $L$-packets. That is, it imposes no conditions on the internal parametrizations. For the argument below, we fix one such $\eta$ satisfying $\omega_\phi=\eta^2$, and assume \eqref{eq:des14-square-packets} for this choice.

We first need the following lemma.

\begin{lemma}\label{lem:des14-square-root}
A smooth character $\omega:F^\times\to\BC^\times$ has a smooth square
root if and only if $\omega(-1)=1$.
\end{lemma}
\begin{proof}
The forward implication is immediate. Conversely, if $\omega(-1)=1$,
then $\alpha(x^2)=\omega(x)$ is a well-defined character of
$F^{\times2}$. For smoothness, choose a sufficiently small open subgroup
$K\subset F^\times$ on which $\omega$ is trivial.  Then $K^2$ is open and
$\alpha$ is trivial on $K^2$. Since $F^\times/F^{\times2}$ is finite,
we may extend $\alpha$ to $F^\times$ by adjoining representatives of
generators of this quotient one at a time. At each step, the required
value at a new representative $t$ is a square root of $\alpha(t^2)$
(which exists because $\BC$ is algebraically closed). This yields a
character $\eta:F^\times\to\BC^\times$ extending $\alpha$.
This extension is smooth because its kernel contains the open subgroup
$K^2$, and, for $x\in F^\times$,
\[
 \eta(x)^2=\eta(x^2)=\alpha(x^2)=\omega(x). \qedhere
\]
\end{proof}

We now show that Desideratum~\ref{des:GSpin}(1) along with the expected functoriality \eqref{eq:des14-square-packets} implies Desideratum~\ref{des:GSpin}(4). 

\begin{prop}
\label{prop:des14-fixedness}
Assume the existence of the map in Desideratum~\ref{des:GSpin}(1) and that it satisfies
\eqref{eq:des14-square-packets}. Then, for every parameter $\phi$ and
every $[\sigma]\in\Pi^0_\phi$,
\begin{equation}\label{eq:des14-pointwise}
 \sigma^\theta\cong\sigma
 \quad\Longleftrightarrow\quad
 \phi\in\breve\Phi(\GSpin(V))/\!\sim.
\end{equation}
Consequently, the three conditions in Desideratum~\ref{des:GSpin}(4)
are equivalent for every $L$-parameter.
\end{prop}

\begin{proof}
Let $e_1,\ldots,e_{2n}$ be an orthogonal $F$-basis of $V$ and set
$\Omega=e_1\cdots e_{2n}$ in the Clifford algebra. The Clifford
relations give
\[
\Omega e_i=(-1)^{2n-1}e_i\Omega=-e_i\Omega.
\]
Thus $\Omega$ anticommutes with every vector in $V$ and commutes with
every product of an even number of vectors. Since these products span
$C^+(V)$, we have $\Omega\in Z(C^+(V))$. In particular, $\Omega$
is central in $\GSpin(V)$, whereas $\theta(\Omega)=-\Omega$.

Let $\omega=\omega_\sigma|_{Z^\circ(F)}$. By admissibility and Schur's
lemma, $\sigma(\Omega)=a_\sigma\operatorname{id}$ with
$a_\sigma\ne0$. If $\sigma^\theta\cong\sigma$, then
\[
 a_\sigma\operatorname{id}
  =\sigma^\theta(\Omega)
  =\sigma(-\Omega)
  =\omega(-1)a_\sigma\operatorname{id}.
\]
Hence $\omega(-1)=1$, and Lemma~\ref{lem:des14-square-root} shows that
$\omega$ is a square.

Next, suppose that $\phi$ has an irreducible $\nu_\phi$-orthogonal constituent
$\rho$ of dimension $2a+1$. Taking determinants in
$\rho\cong\rho^\vee\otimes\nu_\phi$ gives
\[
 (\det\rho)^2=\nu_\phi^{2a+1}.
\]
Therefore
\begin{equation}\label{eq:des14-det-root}
 \eta_W=(\det\rho)\nu_\phi^{-a}
 \qquad\text{satisfies}\qquad \eta_W^2=\nu_\phi.
\end{equation}
The determinant is trivial on $\SL_2(\BC)$, so $\eta_W$ corresponds by local
class field theory to a smooth character $\eta$ of $F^\times$. In
particular, $\omega_\phi=\eta^2$.

Suppose first that $\omega_\phi$ is not a square. The preceding
calculation shows that $\phi\notin\breve\Phi$. By compatibility with
scalar central characters, the first part of the proof also gives
$\sigma^\theta\not\cong\sigma$ for every member of $\Pi^0_\phi$.
This proves \eqref{eq:des14-pointwise} in this case.

Now suppose that $\omega_\phi=\eta^2$ and put
$\phi_0=\eta_W^{-1}\otimes\phi$. For $\sigma\in\Pi^0_\phi$,
\eqref{eq:des14-square-packets} implies that there exists
$\tau\in\Pi^{\SO,0}_{\phi_0}$ with
\[
 \sigma\cong(\tau\circ P)\otimes(\eta\circ N).
\]
Equivalently, $\sigma\otimes(\eta^{-1}\circ N)$ is trivial on the scalar
center and descends to $\tau$. Since $N\circ\theta=N$ and $P$ is
surjective, we have
\begin{equation}\label{eq:des14-rep-reduction}
 \sigma^\theta\cong\sigma
 \quad\Longleftrightarrow\quad
 \tau^{\bar\theta}\cong\tau.
\end{equation}
Twisting an irreducible constituent by $\eta_W^{-1}$ preserves its
dimension and turns a $\nu_\phi$-equivariant symmetric pairing into an
invariant symmetric pairing. Conversely, twisting by $\eta_W$ reverses
this operation. Hence
\begin{equation}\label{eq:des14-param-reduction}
 \phi\in\breve\Phi
 \quad\Longleftrightarrow\quad
 \begin{gathered}
 \phi_0\text{ contains an odd-dimensional}\\
 \text{irreducible orthogonal constituent}.
 \end{gathered}
\end{equation}

The weak correspondence for quasi-split $\SO(V)$ (\cite[Theorem 1.5.1]{Art13}; see also \cite[Theorem 3.6]{AG17}) gives,
for every $\tau\in\Pi^{\SO,0}_{\phi_0}$,
\begin{equation}\label{eq:des14-SO-input}
 \tau^{\bar\theta}\cong\tau
 \quad\Longleftrightarrow\quad
 \begin{gathered}
 \phi_0\text{ contains an odd-dimensional}\\
 \text{irreducible orthogonal constituent}.
 \end{gathered}
\end{equation}
Indeed, this is exactly \cite[Desideratum 3.5(4)]{AG17}. 
Combining \eqref{eq:des14-rep-reduction},
\eqref{eq:des14-SO-input}, and \eqref{eq:des14-param-reduction} proves
\eqref{eq:des14-pointwise} when $\omega_\phi$ is a square as well.

Finally, 
we note that the right hand side of
Equation~\eqref{eq:des14-pointwise} depends only on $\phi$. It follows that
$\phi\in\breve\Phi$ if and only if some member of $\Pi_\phi^0$ is fixed by outer
conjugation, and this holds if and only if every member is fixed.
\end{proof}

\endgroup

\section{\texorpdfstring{The Local Langlands Correspondence for $\GPin(V_{2n})$}{}}\label{sec:LLCGPin}

In this section we construct packets for $\GPin(V_{2n})$, with $n\geq2$,
from the weak correspondence for $\GSpin(V_{2n})$ in
Desideratum~\ref{des:GSpin}. The construction uses the Clifford-Mackey
theory of Lemma~\ref{lem:clifford} and its counterpart for component
groups, Lemma~\ref{lem:dualdichotomy}.
Desideratum~\ref{des:GSpin}(4) identifies the two cases on the
representation and parameter sides.

The argument is analogous to the passage between $\SO(V_{2n})$ and
$\Orthog(V_{2n})$ in \cite[\S\S2-3]{AG17}. There the local Langlands correspondence for
the disconnected group $\Orthog(V_{2n})$ gives a local Langlands correspondence for the connected group $\SO(V_{2n})$ modulo the outer
action. Here we start with the latter (for $\GSpin(V_{2n}$) and construct the
local Langlands correspondence for the disconnected group $\GPin(V_{2n})$. 

\subsection{Conventions}\label{ss:GPinconventions}

Throughout this section, let $V=V_{2n}$ be associated to
$(d,c)$, $n\geq2$, and assume $\GSpin(V)$ is quasi-split. Let $E$ be the
discriminant quadratic \'{e}tale algebra and $\chi_V=(\,\cdot\,,d)$.
We retain $Z^\circ=\ker P\cong\GL_1$ and
\[
\sign:\GPin(V)\longrightarrow\{\pm1\},
\qquad \ker\sign=\GSpin(V).
\]
For the Clifford-theoretic argument, choose an anisotropic vector $\epsilon\in V$ so that
$\epsilon\in\GPin(V)\smallsetminus\GSpin(V)$ and put
$\theta=\mathrm{Int}(\epsilon)|_{\GSpin(V)}$. Since
$\epsilon^2=q(\epsilon)\in Z^\circ(F)$, this is an involution. Any other
representative of the nonidentity component differs from $\epsilon$ by an
element of $\GSpin(V)$, so the induced action on isomorphism classes is
independent of the choice. Write
\[
\sigma\sim_\theta\sigma^\theta,
\qquad \pi\sim_{\sign}\pi\otimes\sign,
\]
and denote the respective classes by $[\sigma]$ and $[\pi]$.
The automorphism
\[
g\longmapsto\sign(g)\,g
\]
acts on a representation by
$\pi\mapsto(\omega_\pi\circ\sign)\otimes\pi$.

\subsection{Whittaker data}\label{sec GPin Whittaker}
Let us next describe the Whittaker data. Recall that
$\mathcal C_V=cN_{E/F}(E^\times)$. The set $\mathcal C_V/F^{\times2}$
indexes Whittaker data of $\GSpin(V)$ (Lemma \ref{lem: Whittaker data}). We show below that each choice of Whittaker datum of $\GSpin(V)$ gives rise to two choices of Whittaker data for $\GPin(V)$. This is analogous to the case of even orthogonal groups (\cite[\S2.2]{AG17}).

We recall some notation from \S\ref{ss:change-whittaker}.
Fix a Whittaker datum $\mathfrak w_{c'}$ with
$c'\in\mathcal C_V$. Let $B_0\subseteq\SO(V)$ be an $F$-rational Borel
subgroup, and put
$U_0^{\SO}=R_u(B_0)$. Then
$\widetilde B_0=P^{-1}(B_0)$ is an $F$-rational Borel
subgroup of $\GSpin(V)$, and the restriction of $P$ induces
an $F$-isomorphism
\[
P\colon
U_0:=R_u(\widetilde B_0)\xrightarrow{\;\sim\;}U_0^{\SO}.
\]
This identifies $U_0^{\SO}$ with its unique unipotent lift to
$\GSpin(V)$, see \cite[\S4.4]{HS12}.
We use this identification to regard the chosen generic character
of $U_0^{\SO}(F)$ as a character of $U_0(F)$.
We choose a representative of the Whittaker datum $\mathfrak w_{c'}$
in the explicit model of \cite[\S\S2.1-2.2]{AG17}.
In this model, the reflection $r_{c'}$ fixing the hyperbolic
summands and $e$, and sending $e'$ to $-e'$, normalizes the
unipotent radical and preserves $\mu_{c'}$. Taking
$\epsilon_{c'}=e'$ in the Clifford algebra gives
$P(\epsilon_{c'})=r_{c'}$. Here $e=1$ and $e'=\sqrt d$ in the $c'$-model of $E$ (using the corresponding orthogonal basis in the split algebra). Thus $q(e')=-c'd$ for the chosen representative of $d$. Thus
\[
\theta_{c'}=\mathrm{Int}(\epsilon_{c'}),\qquad
\epsilon_{c'}^2=q(\epsilon_{c'})\in F^\times,
\qquad \mu_{c'}\circ\theta_{c'}=\mu_{c'}.
\]
We may then conjugate the Borel and the vector together so that the
unipotent radical is the chosen $U_0$. Note that $\epsilon_{c'}$ may
depend on the datum; one vector need not preserve all the characters
$\mu_{c'}$. Here anisotropic means $q(\epsilon_{c'})\ne0$, so such a
vector can also be chosen when $V$ is split.

For each datum and scalar central character $\omega$, fix a
square root
\[
r_{\omega,c'}^2=\omega(q(\epsilon_{c'})).
\]
We use this same root for every representation with scalar central
character $\omega$, including both members of a sign-twist pair. When the same Whittaker datum is written with two square-class representatives, we use one chosen model, vector, and root for that datum.

Let $V_\pi$ denote the complex representation space of $\pi$.
The Whittaker space, denoted $\Hom_{U_0(F)}(\pi,\mu_{c'})$, consists of the
linear functionals $\ell:V_\pi\to\BC$ satisfying
\[
\ell(\pi(u)v)=\mu_{c'}(u)\ell(v)
\qquad(u\in U_0(F),\ v\in V_\pi).
\]
Since $\epsilon_{c'}$ normalizes $U_0(F)$ and its conjugation
action preserves $\mu_{c'}$, precomposition with
$\pi(\epsilon_{c'})$ defines an endomorphism of this space:
\[
T_{\pi,c'}:
\Hom_{U_0(F)}(\pi,\mu_{c'})
\longrightarrow
\Hom_{U_0(F)}(\pi,\mu_{c'}),
\qquad
(T_{\pi,c'}\ell)(v)
=
\ell\bigl(\pi(\epsilon_{c'})v\bigr).
\]
This operator satisfies
$T_{\pi,c'}^2=\omega_\pi(q(\epsilon_{c'}))$.
We call $\pi$ \emph{$\mu_{c'}^\pm$-generic} if the
$\pm r_{\omega_\pi,c'}$-eigenspace is nonzero. Twisting by the sign character negates the
operator and hence interchanges the labels. Thus the signs depend
on our chosen datum, vector, and square root.

We next consider the effect of Lemma~\ref{lem:clifford} on
Whittaker functionals. The following is the analogue of
\cite[Lemma~2.3]{AG17} for $\GSpin(V)$ and $\GPin(V)$, with the $\sign$ character
in place of the determinant character. We use the normalization
$\pi(\epsilon)=\pm A$ and $A^2=\omega_\sigma(q(\epsilon))$ from
Lemma~\ref{lem:clifford}(C).

\begin{lemma}\label{lem:genericity}
Let $\sigma\in\Irr(\GSpin(V))$ and $c'\in\mathcal C_V$.
Use the representative $\epsilon_{c'}$ and the common square root fixed in
\S\ref{sec GPin Whittaker}. The action on isomorphism classes is denoted
by $\theta$ as before.
\begin{enumerate}
\item Suppose $\sigma^\theta\cong\sigma$, and let $\pi,\pi\otimes\sign$ be its
two extensions to $\GPin(V)$. Then $\sigma$ is $\mu_{c'}$-generic if and
only if exactly one of the two extensions is $\mu_{c'}^{+}$-generic and not
$\mu_{c'}^{-}$-generic, and the other is $\mu_{c'}^{-}$-generic and not
$\mu_{c'}^{+}$-generic.
\item Suppose $\sigma^\theta\not\cong\sigma$ and put
$\pi=\Ind_{\GSpin(V)}^{\GPin(V)}\sigma$. Then $\sigma$ is
$\mu_{c'}$-generic if and only if $\pi$ is both $\mu_{c'}^{+}$- and
$\mu_{c'}^{-}$-generic.
\end{enumerate}
\end{lemma}

\begin{proof}
Write $\epsilon=\epsilon_{c'}$ and $\theta=\theta_{c'}$ in this proof.
By construction, $\epsilon$ normalizes $U_0$ and preserves $\mu_{c'}$.
Uniqueness of Whittaker models for the connected quasi-split group (\cite{Sha74}) gives
\[
\dim_\BC\Hom_{U_0(F)}(\sigma,\mu_{c'})\leq1.
\]

Suppose first that $\sigma^\theta\cong\sigma$. Each extension $\pi$
has the same restriction to $U_0(F)$ as $\sigma$, so
\[
\Hom_{U_0(F)}(\pi,\mu_{c'})
=\Hom_{U_0(F)}(\sigma,\mu_{c'}).
\]
If this space is nonzero, it is one-dimensional. The operator
$T_{\pi,c'}$ therefore acts by one of the scalars
$\pm r_{\omega_\sigma,c'}$, since its square is
$\omega_\sigma(q(\epsilon))$. Tensoring by $\sign$ negates the operator.
Hence one extension is $\mu_{c'}^+$-generic and the other is
$\mu_{c'}^-$-generic. If the space is zero, neither extension is
generic. This proves (1).

Now suppose that $\sigma^\theta\not\cong\sigma$, and put
$\pi=\Ind_{\GSpin(V)}^{\GPin(V)}\sigma$. By Lemma~\ref{lem:clifford}(B),
we have $\pi|_{\GSpin(V)}\cong\sigma\oplus\sigma^\theta$, and hence
\[
\Hom_{U_0(F)}(\pi,\mu_{c'})
\cong\Hom_{U_0(F)}(\sigma,\mu_{c'})
\oplus\Hom_{U_0(F)}(\sigma^\theta,\mu_{c'}).
\]
The operator $T_{\pi,c'}$ interchanges these two summands. Since
$\theta$ preserves $\mu_{c'}$, the summands have the same dimension.
If $\sigma$ is generic, both are one-dimensional, and the operator
has eigenvalues $+r_{\omega_\sigma,c'}$ and $-r_{\omega_\sigma,c'}$.
Thus $\pi$ is generic for both signs. Conversely, if $\pi$ is generic
for either sign, the displayed space is nonzero, so $\sigma$ is
$\mu_{c'}$-generic. This proves (2).
\end{proof}

For spherical representations, fix the hyperspecial subgroup of
Desideratum~\ref{des:GSpin}(6). It is stable under a representative
of the outer involution. Being spherical is then well defined on a
$\theta$-orbit: either
all of its constituents are spherical or none are. A finite-length representation of $\GPin(V)$ is called spherical if its
restriction to $\GSpin(V)$ has all of its
irreducible constituents being spherical for this subgroup. 

\subsection{$L$-parameters for $\GPin(V_{2n})$}\label{ss:dualdichotomy}

Recall from \S\ref{ss:parameter-notation} that
\[
\begin{aligned}
\Phi(\GSpin(V_{2n}))&=
\Bigl\{\phi\colon\WDF\to\GO_{2n}(\BC) \text{ admissible}\Big|\
\det\phi=\nu_\phi^{\,n}\chi_V\Bigr\}\\
&\hspace{2em}\big/\ \GSO_{2n}(\BC)\text{-conj.},
\end{aligned}
\]
 $\nu\colon\GO_{2n}\to\GL_1$ is the similitude character,
$\nu_\phi=\nu\circ\phi$,  $\omega_\phi$ is the character of $F^\times$
attached to $\nu_\phi$ by local class field theory, and, with
$Z=\BC^\times\cdot 1_{2n}$,
\[
\begin{aligned}
\mathcal A_\phi&=\pi_0\bigl(\Cent(\Imm\phi,\GO_{2n}(\BC))/Z\bigr),\\
\mathcal A_\phi^{+}&=\pi_0\bigl(\Cent(\Imm\phi,\GSO_{2n}(\BC))/Z\bigr).
\end{aligned}
\]
Thus a parameter $\phi$ is a $2n$-dimensional representation of $\WDF$
equipped with a nondegenerate symmetric pairing realizing
$\phi\cong\phi^\vee\otimes\nu_\phi$ and satisfying the determinant
condition above. Recall an irreducible constituent $\rho$ of $\phi$ is called
$\nu_\phi$-orthogonal (resp.\ $\nu_\phi$-symplectic) if
$\rho\cong\rho^\vee\otimes\nu_\phi$ via a symmetric (resp.\ alternating)
pairing. For $\nu_\phi=1$ this is the usual dichotomy of \cite[\S\S 3-4]{GGP12}.

We emphasize our earlier definition of the set of $L$-parameters for $\GPin(V_{2n})$.

\begin{defn}\label{def:PhiGPin}
We recall that
\begin{equation}\label{eq:PhiGPin}
\Phi(\GPin(V_{2n})):=\Phi(\GSpin(V_{2n}))/\!\sim\ ,
\end{equation}
where $\sim$ is $\GO_{2n}(\BC)$-conjugacy.  That is, $\Phi(\GPin(V_{2n}))$ is
the set of equivalence classes, as representations of $\WDF$ equipped with a
$\nu_\phi$-pairing, of $\nu_\phi$-orthogonal $2n$-dimensional representations
$\phi$ with $\det\phi=\nu_\phi^{\,n}\chi_V$. For
$*\in\{\mathrm{temp},\mathrm{disc}\}$, use the tempered and discrete tempered
conventions of \S\ref{ss:parameter-notation}.  Write $\Phi_{\mathrm{gen}}$
for the generic classes, characterized by regularity of $L(s,\phi,\Ad)$
at $s=1$. These conditions are invariant under $\GO_{2n}(\BC)$-conjugacy,
so they are defined compatibly on both sides of \eqref{eq:PhiGPin}.
\end{defn}

\begin{remark}\label{rem:Lgroup}
We note that we do not use a general $L$-group formalism for disconnected groups as \cite{CHLLRXS26} does. However, the two viewpoints are equivalent.
\end{remark}

\subsection{The main theorem}\label{ss:mainthm} In the next theorem, we show that the weak local Langlands correspondence for $\GSpin(V_{2n})$ (Desideratum~\ref{des:GSpin}) implies the local Langlands correspondence for $\GPin(V_{2n})$.

\begin{thm}[LLC for $\GPin(V_{2n})$]\label{thm:LLCGPin}
Let $n\geq2$ and assume Desideratum~\ref{des:GSpin}. Then there is a local Langlands correspondence for $\GPin(V_{2n})$ satisfying
the following properties. 
\begin{enumerate}
\item[(a)] There is a surjection
\[
\mathcal L\colon\Irr(\GPin(V_{2n}))\longrightarrow\Phi(\GPin(V_{2n}))
\]
whose fibers $\Pi_\phi(\GPin(V))=\Pi_\phi:=\mathcal L^{-1}(\phi)$ are finite, and such that
$\omega_\pi|_{Z^\circ(F)}=\omega_\phi$ for every $\pi\in\Pi_\phi$.
\item[(b)] We have
\[
\Irr_*(\GPin(V_{2n}))=\bigsqcup_{\phi\in\Phi_*(\GPin(V_{2n}))}\Pi_\phi
\qquad\text{for }*\in\{\mathrm{temp},\mathrm{disc}\}.
\]
\item[(c)] For every Whittaker datum $\mathfrak w_{c'}$, with
$c'\in\mathcal C_V$, and every $\phi$, there is a bijection
\[
\iota_{c'}\colon\Pi_\phi\longrightarrow\widehat{\mathcal A_\phi}.
\]
\item[(d)] For every $\phi$, the image
of $\Pi_\phi$ under
\[
\Irr(\GPin(V_{2n}))\longrightarrow\Irr(\GPin(V_{2n}))/\!\sim_{\sign}
\ \xrightarrow{\ \sim\ }\
\Irr(\GSpin(V_{2n}))/\!\sim_\theta
\]
of Lemma~\ref{lem:clifford} (D) equals $\Pi^{0}_\phi$, and the square
\[
\begin{array}{ccc}
\Pi_\phi & \xrightarrow{\ \iota_{c'}\ } & \widehat{\mathcal A_\phi}\\[2pt]
\downarrow & & \downarrow\\[2pt]
\Pi^{0}_\phi & \xrightarrow{\ \iota_{c'}\ } & \widehat{\mathcal A^{+}_\phi}
\end{array}
\]
commutes, the right vertical map being restriction of characters along
$\mathcal A^{+}_\phi\subseteq\mathcal A_\phi$.
\item[(e)] For $\pi\in\Pi_\phi$ we have
$\pi\otimes\sign\in\Pi_\phi$ and
\[
\iota_{c'}(\pi\otimes\sign)=\iota_{c'}(\pi)\cdot\zeta ,
\]
with $\zeta\in\widehat{\mathcal A_\phi}$ as in Lemma
\ref{lem:dualdichotomy} (1).
\item[(f)] For each $c'\in\mathcal C_V$, $\phi$ is generic
if and only if $\Pi_\phi$ contains a $\mu_{c'}^\eta$-generic member for each
$\eta\in\{\pm1\}$. The $\mu_{c'}^\eta$-generic members are unique when they exist, but they need not be distinct. The bijection $\iota_{c'}$ may
be, and is, normalized so that for generic $\phi$ the
$\mu_{c'}^{+}$-generic member corresponds to the trivial character of
$\mathcal A_\phi$ and the $\mu_{c'}^{-}$-generic member corresponds to $\zeta$.

\item[(g)] For $c_1,c_2\in\mathcal C_V$ and $\pi\in\Pi_\phi$,
\[
\iota_{c_2}(\pi)|_{\mathcal A_\phi^{+}}
=\bigl(\iota_{c_1}(\pi)|_{\mathcal A_\phi^{+}}\bigr)
 \otimes\eta_{\phi,\,c_2/c_1}.
\]
If $\phi\notin\breve\Phi$, then $\mathcal A_\phi=\mathcal A_\phi^{+}$ and this
is an equality of characters of $\mathcal A_\phi$ itself.
\item[(h)] Suppose $\GSpin(V_{2n})$ and
$\phi$ are unramified, and let $[\sigma]\in\Pi^{0}_\phi$ be the unramified
class of Desideratum~\ref{des:GSpin} (6). Then the fiber of
$\Pi_\phi\to\Pi^{0}_\phi$ above $[\sigma]$ consists exactly of the members of
$\Pi_\phi$ whose restriction to $\GSpin(V_{2n})$ is unramified in the sense
fixed in \S\ref{sec GPin Whittaker}.  Under $\iota_{c_{\mathrm{ur}}}$, this fiber maps to the
fiber of $\widehat{\mathcal A_\phi}\to\widehat{\mathcal A^{+}_\phi}$ above the trivial representation
$\mathbf 1$: it is $\{\mathbf 1,\zeta\}$ in Case A and $\{\mathbf 1\}$ in
Case B.
\end{enumerate}
We note that the correspondence $\mathcal L$ is determined by the 
weak local Langlands correspondence $\mathcal L^0$ of $\GSpin(V_{2n})$. However, for a fixed Whittaker datum,
each $\theta$-fixed $\sigma$ has two extensions, and so
$\iota_{c'}([\sigma])$ also has two extensions. Either choice gives the commutative square in (d). Changing the choice corresponds to multiplication by $\zeta$.
\end{thm}

\begin{proof}
Let us first define the local Langlands correspondence. For
$\pi\in\Irr(\GPin(V_{2n}))$, choose an irreducible constituent $\sigma$
of its restriction to $\GSpin(V_{2n})$.  Lemma~\ref{lem:clifford} shows
that the class $[\sigma]$ modulo $\theta$ is independent of this choice.
Put
\[
\mathcal L(\pi)=\mathcal L^0([\sigma])
\in\Phi(\GSpin(V_{2n}))/\!\sim
=\Phi(\GPin(V_{2n})),
\]
where $\mathcal L^0$ is the weak local Langlands correspondence of Desideratum \ref{des:GSpin}. 
This is well defined because $\mathcal L^0$ is defined on classes
modulo $\theta$. Surjectivity follows from
Desideratum~\ref{des:GSpin}(1) and Lemma~\ref{lem:clifford}(D).
The assertion on scalar central characters follows from
Desideratum~\ref{des:GSpin}(1) and Lemma~\ref{lem:clifford}(E). This proves (a), except for showing that the $L$-packets $\Pi_\phi$ are finite (which we show below).

By construction, $\pi\in\Pi_\phi$ if and only if $[\sigma]\in\Pi^0_\phi$.
Hence the image of $\Pi_\phi$ under restriction is exactly $\Pi^0_\phi$,
and tensoring by $\sign$ preserves $\Pi_\phi$. This proves the first
assertion in (d) and the first assertion in (e).

Fix $\phi$ and note that the two cases of Lemma~\ref{lem:dualdichotomy}(2) agree
with those of Lemma~\ref{lem:clifford}, by
Desideratum~\ref{des:GSpin}(4).

\emph{Case A: Assume $\phi\in\breve\Phi$.} In this case,
$[\mathcal A_\phi:\mathcal A_\phi^+]=2$, and every class
$[\sigma]\in\Pi^0_\phi$ is a singleton with
$\sigma^\theta\cong\sigma$. By Lemma~\ref{lem:clifford}(A), it gives
exactly two members of $\Pi_\phi$, namely the two extensions
$\pi_\sigma$ and $\pi_\sigma\otimes\sign$. Thus
\[
|\Pi_\phi|=2|\Pi^0_\phi|,
\]
and the restriction map $\Pi_\phi\to\Pi^0_\phi$ is two-to-one.

\emph{Case B: Assume $\phi\notin\breve\Phi$.} Here
$\mathcal A_\phi=\mathcal A_\phi^+$, and each class is
$[\sigma]=\{\sigma,\sigma^\theta\}$ with
$\sigma^\theta\not\cong\sigma$. By Lemma~\ref{lem:clifford}(B), it
gives the single irreducible representation
\[
\pi\cong\Ind_{\GSpin(V)}^{\GPin(V)}\sigma
\cong\Ind_{\GSpin(V)}^{\GPin(V)}\sigma^\theta,
\qquad \pi\otimes\sign\cong\pi.
\]
Thus the restriction $\Pi_\phi\to\Pi^0_\phi$ is a bijection.

Since the $L$-packets $\Pi^0_\phi$ are finite, both cases show that $\Pi_\phi$ is finite. This completes the proof of (a). For (b),
Lemma~\ref{lem:clifford}(E) shows that $\pi$ is tempered, or
square-integrable modulo center, exactly when its restriction has
the corresponding property. By Desideratum~\ref{des:GSpin}(3), this
is equivalent to $\mathcal L(\pi)$ being tempered, or discrete tempered,
respectively. Since the $L$-packets are finite and disjoint, this completes the proof of (b).

We next construct $\iota_{c'}$. Fix $c'\in\mathcal C_V$, and recall the
connected parametrization
\[
\iota_{c'}:\Pi^0_\phi\longrightarrow\widehat{\mathcal A_\phi^+}
\]
of Desideratum~\ref{des:GSpin}(2). Recall that this is assumed for
every parameter. By Lemma~\ref{lem:dualdichotomy}(3),
$\mathcal A_\phi$ is a finite abelian $2$-group. Each character of
$\mathcal A_\phi^+$ therefore has exactly
$[\mathcal A_\phi:\mathcal A_\phi^+]$ extensions to $\mathcal A_\phi$.

In Case B, define $\iota_{c'}$ by composing the bijection (coming from restriction)
with the connected parametrization:
\[
\Pi_\phi\xrightarrow{\ \sim\ }\Pi^0_\phi
\xrightarrow{\ \iota_{c'}\ }\widehat{\mathcal A_\phi^+}
=\widehat{\mathcal A_\phi}.
\]
The square in (d) commutes by construction. Also, $\zeta=1$ and
$\pi\otimes\sign\cong\pi$, so (e) holds. Thus the connected
parametrization determines the labels in this case.

In Case A, let $[\sigma]=\{\sigma\}\in\Pi^0_\phi$ and put
$\eta_\sigma=\iota_{c'}([\sigma])$. Its two extensions to
$\mathcal A_\phi$ are $\widetilde\eta_\sigma$ and
$\widetilde\eta_\sigma\zeta$. Choose a matching with the two
extensions of $\sigma$, and set
\[
\begin{aligned}
\iota_{c'}(\pi_\sigma)&=\widetilde\eta_\sigma,\\
\iota_{c'}(\pi_\sigma\otimes\sign)&=\widetilde\eta_\sigma\zeta.
\end{aligned}
\]
As $[\sigma]$ varies, $\eta_\sigma$ runs over
$\widehat{\mathcal A_\phi^+}$. The description of the fibers above
therefore gives a bijection
$\iota_{c'}:\Pi_\phi\to\widehat{\mathcal A_\phi}$.
Assertions (d) and (e) follow from its definition.
This completes the proofs of (c), (d), and (e).

For (f), suppose that $\phi$ is generic. By
Desideratum~\ref{des:GSpin}(3), there is a unique generic class
$[\sigma_{\mathrm{gen}}]\in\Pi^0_\phi$ corresponding to the trivial representation $\mathbf1\in \hat{\mathcal A}^+_\phi$.
In Case A, Lemma~\ref{lem:genericity}(1) gives one
$\mu_{c'}^+$-generic extension and one $\mu_{c'}^-$-generic extension.
Choose the matching so that the former corresponds to the trivial representation $\mathbf1\in \hat{\mathcal A}_\phi$.
Then the latter corresponds to $\zeta$, by (e).
In Case B, Lemma~\ref{lem:genericity}(2) gives one representation
which is generic for both signs. It corresponds to the trivial representation $\mathbf1=\zeta\in \hat{\mathcal A}^+_\phi$.
Conversely, a member of $\Pi_\phi$ which is generic for either sign
restricts to a generic class in $\Pi^0_\phi$, by the same lemma.
Desideratum~\ref{des:GSpin}(3) then implies that $\phi$ is generic. This completes the proof of (f).

For (g), let $[\sigma]$ be the image of $\pi\in\Pi_\phi$ under
restriction. By (d), we have
\[
\iota_{c_i}(\pi)|_{\mathcal A_\phi^+}=\iota_{c_i}([\sigma])
\qquad(i=1,2).
\]
Desideratum~\ref{des:GSpin}(5) then implies (g). In Case B, we note that $\mathcal A_\phi=\mathcal A_\phi^+.$

Finally, suppose that $\phi$ is unramified, and let $[\sigma]$ be
the unramified class of Desideratum~\ref{des:GSpin}(6).
The members of $\Pi_\phi$ whose restriction is unramified are
exactly those above $[\sigma]$. Since
$\iota_{c_{\mathrm{ur}}}([\sigma])=\mathbf1$, the square in (d)
identifies their labels with the extensions of $\mathbf1$ from
$\mathcal A_\phi^+$ to $\mathcal A_\phi$. These are
$\{\mathbf1,\zeta\}$ in Case A and $\{\mathbf1\}$ in Case B.
This proves (h).

The construction determines $\mathcal L$ and its packets from
$\mathcal L^0$, while every matching of extension pairs satisfies
(d). The remaining choices in the internal parametrization are
therefore exactly those stated in the theorem. This completes the proof.
\end{proof}

\begin{remark}\label{rmk canonicity of LLC GPin even}

In defining $\iota_{c'}$ in Case A of the above proof, given $[\sigma]\in\Pi_\phi^0$, we made an arbitrary choice of an irreducible component $\pi_\sigma$ of $\mathrm{Ind}_{\GSpin(V_{2n})}^{\GPin(V_{2n})}(\sigma)$. There are some instances where the choice can be made without being arbitrary. For example, in the proof of (f), if $\sigma$ was generic, then we chose the unique $\mu_{c'}^+$-generic irreducible component to correspond to the trivial representation of the component group.

For $\GSpin(V_{2n})$, it is expected that $\iota_{c'}$ is determined canonically via twisted endoscopic character relations for tempered $L$-parameters, analogous to the orthogonal setting of \cite[Theorems~2.2.1, 2.2.4]{Art13}. A well-understood argument would then extend the result to all $L$-parameters via compatibility with the Langlands classification (see Conjecture \ref{conj compatibility of LLC and Langlands classification}) along with the fact that $\widehat{\mathcal{A}}^+_\phi=\widehat{\mathcal{A}}^+_{\phi_{temp}}$ for a certain tempered $L$-parameter of $\GSpin(V_{2m})$ (\cite[\S7.2]{SZ18}).

To determine $\iota_{c'}$ canonically for $\GPin(V_{2n})$, we expect similar twisted endoscopic character relations should hold in the tempered case. However, to state these precisely, we would need to discuss Kottwitz-Shelstad transfer for disconnected groups. In some cases, this can be done (see \cite{CHLLRXS26, Kal26}), but we do not state this here (see also Lemma \ref{lemma qs comparison} for an obstruction).
However, we note that pinning down $\iota_{c'}$ canonically in the tempered case is sufficient to determine it canonically in general via an analogous argument to the one for $\GSpin(V_{2n})$. More specifically, for $\GPin(V_{2n})$, the argument would make use of Conjecture \ref{conj compatibility of LLC and Langlands classification for GPin} and \cite[Lemma 5.14]{CHLLRXS26} to obtain that $\widehat{\mathcal{A}}_\phi=\widehat{\mathcal{A}}_{\phi_{temp}}$ for a certain tempered $L$-parameter of $\GPin(V_{2m})$.
\end{remark}

\begin{remark}\label{rem:cdependenceGPin}
Theorem~\ref{thm:LLCGPin}(g) is stated for $\mathcal A_\phi^+$, where the
normalized determinant \eqref{eq:etaphi} needs no square root of
$\nu_\phi$. In Case A, the required square root does exist. Indeed, if $\rho$ is a
$\nu_\phi$-orthogonal constituent of dimension $2k+1$, then
\[
\lambda_\rho=\det\rho\,\nu_\phi^{-k},\qquad
\lambda_\rho^2=\nu_\phi.
\]
However, there is no distinguished choice of root in the given data.
Once a root $\lambda$ is chosen, we may use
$\det(\phi^a)\lambda^{-\dim\phi^a}$ on all of $B_\phi$.  Evaluation at
$t\in N_{E/F}(E^\times)$ descends to $\mathcal A_\phi$. Replacing
$\lambda$ by $\lambda\xi$, with $\xi^2=1$, changes that character by
$\xi(t)^{\dim\phi^a}$, which is either $1$ or $\zeta(\bar a)$.
To obtain a formula on all of $\mathcal A_\phi$, one must also choose
such a root and match the extension pairs across Whittaker data.
These choices are not part of the connected desideratum, so (g) is
stated on $\mathcal A_\phi^+$. Similarly, the unramified assertion
concerns restriction to $\GSpin(V)$ with the hyperspecial subgroup
fixed in \S\ref{sec GPin Whittaker}.
\end{remark}

\begin{remark}\label{rem:doubling}
Recall that our chosen anisotropic vector $\epsilon$ satisfies
$\epsilon^2=q(\epsilon)\in F^\times$, and need not have order $2$.
In particular, our choice  does not necessarily give a splitting
$\GPin(V_{2n})=\GSpin(V_{2n})\rtimes\langle\theta\rangle$ (which is an important point below). However, our argument above does not require such a splitting.

We also compare the representatives $\epsilon$ and $-\epsilon$.
For an orthogonal basis $\{v_1,\dots,v_{2n}\}$, let
$\varpi=v_1\cdots v_{2n}\in\GSpin(V_{2n})$. Moving a vector past the other
$2n-1$ factors shows that $\varpi$ anticommutes with vectors and hence commutes
with even Clifford elements and anticommutes with odd ones. Thus
\[
\mathrm{Int}(\varpi)(g)=\sign(g)g,
\qquad
\pi\cong(\omega_\pi\circ\sign)\otimes\pi.
\]
The automorphism relating the two representatives is inner and acts
trivially on isomorphism classes. In particular, if $\pi|_{\GSpin(V)}$ is
irreducible, then $\omega_\pi(-1)=1$: otherwise the last isomorphism would
give $\pi\cong\pi\otimes\sign$, contradicting Case A of Lemma
\ref{lem:clifford}. Thus this inner automorphism fixes each member
of an extension pair.

The proof shows that the map induced by restriction $\Pi_\phi\to\Pi^{0}_\phi$ is either two-to-one
or bijective according to whether $\phi\in\breve\Phi$ or not, and dually
$\widehat{\mathcal A_\phi}\to\widehat{\mathcal A^{+}_\phi}$ is two-to-one
or bijective in the same cases. The square in
Theorem~\ref{thm:LLCGPin}(d) identifies the corresponding $L$-packets.
Thus Desideratum~\ref{des:GSpin}(4) matches the expectations coming from Clifford theory.
\end{remark}
\begin{remark}\label{rem:twoidentifications}
We note that in Section~\ref{sec notation}, we chose an anisotropic vector $\epsilon$ with
$\epsilon^2=q(\epsilon)\in F^\times$ and set $\theta=\mathrm{int}(\epsilon)|_{\GSpin(V_{2n})}.$ Although $\theta^2=1$, $\epsilon$ does not necessarily need to have order $2$. That is,
our choice of $\epsilon$ need not give a splitting
$\GPin(V)=\GSpin(V)\rtimes\langle\theta\rangle$. This is in contrast with \cite[\S3]{Kal26} and \cite[Definition 3.1]{CHLLRXS26} which would require $\epsilon^2=1$. 
\end{remark}

Finally, we remark that our formulation of the above local Langlands correspondence is broader than the disconnected settings considered in \cite{CHLLRXS26} or \cite{Kal26}. Indeed, \cite{CHLLRXS26} takes the definition of quasi-split reductive groups as given in \cite[\S3.1]{Kal26}. This definition requires that $\GPin(V_{2n})=\GSpin(V_{2n})\rtimes A$ where $A$ is a finite group scheme over $F$ which acts on $\GSpin(V_{2n})$ by automorphisms preserving some fixed $F$-pinning.

\begin{lemma}\label{lemma qs comparison}
    For $n\geq 2,$ $\GPin(V_{2n})$ is quasi-split in the sense of \cite{Kal26} if and only if $1\in \mathcal{C}_V$.
\end{lemma}

\begin{proof}
    We begin with the forwards implication. Suppose that $\GPin(V_{2n})=\GSpin(V_{2n})\rtimes A$ where $A$ is a finite group scheme over $F$ which acts on $\GSpin(V_{2n})$ by automorphisms preserving some fixed $F$-pinning. We note that $A\cong\GPin(V_{2n})/\GSpin(V_{2n})\cong\mathbb{Z}/2\mathbb{Z}$. In particular, there exists $h\in \GPin(V_{2n})\setminus \GSpin(V_{2n})$ such that $h^2=1$ and $\mathrm{Int}(h)|_{\GSpin(V_{2n})}$ preserves an $F$-pinning $\mathcal{P}$. 
    
    From \cite[Fact 3.4.4]{Kal26}, the ($\GSpin(V_{2n})$-conjugacy classes of) $F$-pinnings are in bijection with the set of Whittaker data for $\GSpin(V_{2n})$. From Lemma \ref{lem: Whittaker data}, this is further in bijection with $\mathcal{C}_V/(F^\times)^2$. Consequently, after possibly conjugating $h$ by $\GSpin(V_{2n})$, we may assume that $\mathcal{P}=\mathcal{P}_{c'}$ where $\mathcal{P}_{c'}$ denotes the $F$-pinning associated to $c'\in \mathcal{C}_V$ via \S\ref{sec GPin Whittaker}. Further recall from \S\ref{sec GPin Whittaker}, the element $\epsilon_{c'}$ and that $\epsilon_{c'}^2=-c'd.$
    By Remark \ref{rem:theta-pinning}, $\mathrm{Int}(\epsilon_{c'})|_{\GSpin(V_{2n})}$ preserves the $F$-pinning $\mathcal{P}$. We obtain that 
    $\mathrm{Int}(h\epsilon_{c'})|_{\GSpin(V_{2n})}$ also preserves the $F$-pinning $\mathcal{P}$ and that $h\epsilon_{c'}\in \GSpin(V_{2n})$. Thus we must have that
    \[
    h=z\epsilon_{c'},
    \]
    for some $z\in Z(\GSpin(V_{2n}))=F^\times\sqcup\varpi F^\times,$ where $\varpi$ is as in Remark \ref{rem:doubling}.
    
    We have that
    \[
    \varpi^2=(-1)^n\prod q(v_i)=b^2d, \qquad \varpi\epsilon_{c'}=-\epsilon_{c'}\varpi,
    \]
    for some $b\in F^\times$. Without loss of the generality, we assume that $b^2=1$ by replacing $v_1$ with $\frac{1}{b}v_1$ if necessary.
    For $a\in F^\times,$ we obtain
    \[
    (a\epsilon_{c'})^2=-a^2c'd, \qquad (a\varpi \epsilon_{c'})^2=a^2c'd^2.
    \]
    If $z=a,$ then $1=t^2=-a^2c'd$ and so $c'=\frac{1}{-a^2d}=N_{E/F}(\frac{1}{a\sqrt{d}}).$ If $z=a\varpi,$ then $1=t^2=a^2c'd^2$ and so $c'=\frac{1}{a^2d^2}=N_{E/F}(\frac{1}{ad}).$ In either case, we obtain $c'\in N_{E/F}(E^\times)$. Since $c'\in \mathcal{C}_{V_{2n}}=c N_{E/F}(E^\times)$, it follows that $1\in \mathcal{C}_{V_{2n}}$. 

    Conversely, if $1\in \mathcal{C}_V$, then we let $c'=-d^{-1}\in \mathcal{C}_{V_{2n}}.$ We have $\epsilon_{c'}^2=-c'd=1$ and so, by Remark \ref{rem:theta-pinning}, $\mathrm{Int}(\epsilon_{c'})|_{\GSpin(V_{2n})}$ preserves an $F$-pinning. Furthermore, we have $\GPin(V_{2n})=\GSpin(V_{2n})\rtimes\langle \mathrm{Int}(\epsilon_{c'})|_{\GSpin(V_{2n})}\rangle$ and hence $\GPin(V_{2n})$ is quasi-split in the sense of \cite{Kal26}.
\end{proof}

As a consequence of Lemma \ref{lemma qs comparison}, for $n\geq 2,$ we have that $\GPin(V_{2n})$ is quasi-split in the sense of \cite{Kal26} if and only if $c\in N_{E/F}(E^\times)$.

\begin{remark}\label{rmk qs gpin vs orthog}
    We remark that Lemma \ref{lemma qs comparison} is a departure from the even orthogonal case. An even orthogonal group is quasi-split in the sense of \cite{Kal26} if and only if its identity component, the special even orthogonal group, is quasi-split. Indeed, it follows from the construction of the order 2 reflection in \cite[\S2.1]{AG17}. 
\end{remark}


\section{\texorpdfstring{The Local Langlands Correspondence for $\GPin(V_{2n+1})$}{}}
\label{sec:LLCGPin-odd}

In this section, we construct $L$-packets for $\GPin(V_{2n+1})$ from those
for $\GSpin(V_{2n+1})$. We first state the local Langlands correspondence that we assume
for $\GSpin(V_{2n+1})$ (Desideratum \ref{des:GSpin-odd}). We then show that each $L$-packet of $\GSpin(V_{2n+1})$ gives rise
to two $L$-packets for $\GPin(V_{2n+1})$ (Proposition \ref{prop:odd-GPin-packets}), distinguished by their central
characters, and prove the corresponding assertions on internal
parametrizations, temperedness, discreteness, and genericity (Corollary \ref{cor:odd-GPin-properties}). 

Let $V=V_{2n+1}$ be a nondegenerate
quadratic space of dimension $2n+1$ and Witt index $n$, where $n\geq1$.
Write $Z=Z(\GPin(V))$. The quotient $\GPin(V)/\GSpin(V)$ has a unique
nontrivial character, which we denote by $\sign$.
Thus $\GSpin(V)$ is split, its center is $\mathbb G_m$, and its dual
group is
\[
\widehat{\GSpin(V)}=\GSp_{2n}(\BC),\qquad
{}^L\GSpin(V)=\GSp_{2n}(\BC)\times W_F.
\]
We write $\Phi(\GSpin(V))$ for the set of $\GSp_{2n}(\BC)$-conjugacy classes of
$L$-parameters $\phi:\WDF\to\GSp_{2n}(\BC)$.
Let $\nu_\phi=\nu\circ\phi$ be the similitude character and let
$\omega_\phi:F^\times\to\BC^\times$ be the corresponding character
under local class field theory. Put
\[
S_\phi=\pi_0\!\left(
  \Cent(\Imm\phi,\GSp_{2n}(\BC))/Z(\GSp_{2n}(\BC))
\right),
\]
and denote by $\widehat S_\phi$ the set of its irreducible characters.
Fix a Whittaker datum $\mathfrak w=(B,\mu)$ for $\GSpin(V)$, and let
$U$ be the unipotent radical of $B$.

\begin{desideratum}[LLC for quasi-split $\GSpin(V_{2n+1})$]
\label{des:GSpin-odd}
Keep the above notation. There is a local Langlands correspondence for
$\GSpin(V)$ satisfying the following properties.
\begin{enumerate}
\item There is a canonical finite-to-one
surjection
\[
\mathcal L_{\mathrm{odd}}:\Irr(\GSpin(V))\longrightarrow\Phi(\GSpin(V)).
\]
We denote the $L$-packet by $\Pi_\phi(\GPin(V))=\Pi_\phi^0:= \mathcal L_{\mathrm{odd}}^{-1}(\phi)$. Each member
$\sigma$ satisfies
\[
\omega_\sigma=\omega_\phi\qquad\text{on }Z(\GSpin(V))=F^\times.
\]

\item For every $\phi\in\Phi(\GSpin(V))$, there is
a canonical bijection (dependent on the choice of Whittaker datum)
\[
\iota^{\GSpin(V)}_{\mathfrak w}:\Pi_\phi^0\longrightarrow\widehat S_\phi.
\]
Equivalent Whittaker data give the same bijection.

\item A representation
$\sigma$ in $\Pi_\phi^0$ is tempered if
and only if $\phi$ is tempered, and $\sigma$ is square-integrable modulo
center if and only if $\phi$ is discrete tempered. 

Moreover, $\Pi_\phi^0$ contains a $\mu$-generic representation if and
only if $L(s,\phi,\Ad)$ is regular at $s=1$, where $\Ad$ acts on
$\mathfrak{sp}_{2n}(\BC)$. When these conditions hold, the
$\mu$-generic member $\sigma_{\mathrm{gen}}$ is unique and
\[
\iota^{\GSpin(V)}_{\mathfrak w}(\sigma_{\mathrm{gen}})=\mathbf1.
\]

\item Fix a hyperspecial subgroup $K$
and a compatible unramified Whittaker datum $\mathfrak w$. For every
unramified parameter $\phi$, the packet $\Pi_\phi^0$ contains a unique
$K$-spherical representation $\sigma_K$, its Satake parameter agrees
with $\phi$, and
\[
\iota^{\GSpin(V)}_{\mathfrak w}(\sigma_K)=\mathbf1.
\]
\end{enumerate}
\end{desideratum}

\begin{remark}\label{rmk GPin odd center}
Items (1)--(4) correspond to items (1), (2), (3), and (6) of
Desideratum~\ref{des:GSpin}. Let us explain why the other two items
are not needed here.

First, since $\dim V$ is odd, the Clifford volume element $\zeta$ is central in $\GPin(V)$ and lies
in $\GPin(V)\smallsetminus \GSpin(V)$. Hence each element of $\GPin(V)\smallsetminus \GSpin(V)$
can be written as $h\zeta$ with $h\in \GSpin(V)$, and its conjugation action
on $\GSpin(V)$ is inner. Thus $\sigma^\theta\cong\sigma$ for every
$\sigma\in\Irr(\GSpin(V))$. In particular, we do not need to take outer
orbits of representations or $L$-parameters as in the even-dimensional
case.

Second, the algebraic center of $\GSpin(V)$ is $\mathbb G_m$.
Hilbert's Theorem~90 therefore shows that the map
$\GSpin(V)\to\SO(V)$ to the adjoint group is surjective.
It follows that all Whittaker data are $\GSpin(V)$-conjugate, so that the
change-of-Whittaker formula has no nontrivial content in this case.
\end{remark}

Next we construct the $L$-packets for $\GPin(V)$. Define the set of $L$-parameters of $\GPin(V)$ to be
\[
\widetilde\Phi(\GPin(V))=
\left\{(\phi,\widetilde\omega):
\begin{array}{l}
\phi\in\Phi(\GSpin(V)),\\
\widetilde\omega:Z\to\BC^\times\text{ a smooth character},\\
\widetilde\omega|_{F^\times}=\omega_\phi
\end{array}\right\}.
\]
Note that $\Phi(\GSpin(V))$ is defined modulo conjugation by $\GSp_{2n}(\BC)$ and hence so is $\widetilde\Phi(\GPin(V))$ implicitly.
The reason for the second coordinate is the difference in the centers of $\GPin(V)$ and $\GSpin(V)$.

\begin{prop}\label{prop:odd-GPin-packets}
Assume item (1) of Desideratum~\ref{des:GSpin-odd}. Then the restriction
of each $\pi\in\Irr(\GPin(V))$ to $\GSpin(V)$ is irreducible, and the map
\[
\begin{aligned}
\mathcal L_{\GPin(V)}:\Irr(\GPin(V))&\longrightarrow\widetilde\Phi(\GPin(V)),\\
\pi&\longmapsto\bigl(\mathcal L_{\mathrm{odd}}(\pi|_{\GSpin(V)}),\omega_\pi\bigr)
\end{aligned}
\]
is a finite-to-one surjection. Write $\Pi_{\phi,\widetilde\omega}=\Pi_{\phi,\widetilde\omega}(\GPin(V))$
for its fiber. For each $(\phi,\widetilde\omega)\in\widetilde\Phi(\GPin(V))$,
restriction gives a bijection
\[
\Pi_{\phi,\widetilde\omega}
\xrightarrow{\ \sim\ }\Pi_\phi^0.
\]
We note that there are exactly two extensions $\widetilde\omega$ of $\omega_\phi$
to $Z=Z(\GPin(V))$ and that tensoring by $\sign$ exchanges the two corresponding $L$-packets.
\end{prop}

\begin{proof}
For an orthogonal basis $v_1,\ldots,v_{2n+1}$ of $V$, put
\[
\zeta=v_1\cdots v_{2n+1}.
\]
Each $v_i$ commutes with $\zeta$, since
it passes $2n$ other basis vectors. Thus $\zeta$ is central, lies in
the odd component, and satisfies
\[
\zeta^2=(-1)^n\prod_i q(v_i)\in F^\times
\]
(see \cite[Lemma~2.7, p.~19]{Shimura}). By
\cite[Theorem~3.6, p.~22]{Shimura}, we have
\[
Z=F^\times\sqcup F^\times\zeta,\qquad \GSpin(V)\cap Z=F^\times.
\]
Since $\GSpin(V)$ has index two in $\GPin(V)$ by
\cite[Theorem~3.7, p.~23]{Shimura}, it follows that
\begin{equation}\label{eq:odd-central-product}
\GPin(V)=\GSpin(V)Z.
\end{equation}

First let $\pi\in\Irr(\GPin(V))$. By Schur's lemma, $Z$ acts by scalars
on $\pi$. Hence every $\GSpin(V)$-invariant subspace is also $\GPin(V)$-invariant
by \eqref{eq:odd-central-product}. This shows that $\pi|_{\GSpin(V)}$ is
irreducible. Desideratum~\ref{des:GSpin-odd}(1) then implies that $\mathcal L_{\GPin(V)}$ is well defined.

Next fix $\phi\in\Phi(\GSpin(V))$. An extension $\widetilde\omega$ of
$\omega_\phi$ to $Z$ is determined by its value on $\zeta$, and
the only condition on this value is
\[
\widetilde\omega(\zeta)^2=\omega_\phi(\zeta^2).
\]
There are exactly two choices, namely the two square roots of the
nonzero complex number $\omega_\phi(\zeta^2)$. Both choices of characters are
smooth since their restriction to the open subgroup $F^\times$
is smooth. Replacing $\zeta$ by $t\zeta$ multiplies $\widetilde\omega(\zeta)$ by $\omega_\phi(t)$. Thus the characters themselves are intrinsic, i.e., independent of the the choice of volume element, although the corresponding square roots depend on $\zeta$.

For $\sigma\in\Pi_\phi^0$ and either choice of extension $\widetilde\omega$, we
define a representation of $\GPin(V)$ on the space of $\sigma$ by
\begin{equation}\label{eq:odd-extension}
\pi_{\sigma,\widetilde\omega}(hz)
=\sigma(h)\widetilde\omega(z)
\qquad(h\in \GSpin(V),\ z\in Z).
\end{equation}
The agreement of the two characters on $\GSpin(V)\cap Z=F^\times$ makes
this well defined, and the centrality of $Z$ makes it a representation.
It is smooth because $\GSpin(V)$ is open in $\GPin(V)$, and it is irreducible because
its restriction to $\GSpin(V)$ is $\sigma$. Its central character is
$\widetilde\omega$.

Conversely, if $\pi\in\Pi_{\phi,\widetilde\omega}$ and
$\sigma=\pi|_{\GSpin(V)}$, then
\[
\pi(hz)=\pi(h)\pi(z)=\sigma(h)\widetilde\omega(z).
\]
Thus \eqref{eq:odd-extension} recovers $\pi$. Any intertwining
operator between two restrictions also intertwines their extensions
with the same central character. This proves the asserted bijection,
and hence the surjectivity and finiteness of the fibers of
$\mathcal L_{\GPin(V)}$.

Finally, the $\sign$ representation is trivial on $\GSpin(V)$ and $\sign(\zeta)=-1$.
Consequently,
\[
\pi_{\sigma,\widetilde\omega}\otimes\sign
\cong\pi_{\sigma,\widetilde\omega\sign|_Z},
\]
where the two central characters have opposite values on $\zeta$.
Thus tensoring by $\sign$ exchanges the two packets.
\end{proof}

Proposition~\ref{prop:odd-GPin-packets} defines the local Langlands correspondence of $\GPin(V)$ and its
compatibility with central characters. The remaining properties of
the local Langlands correspondence also hold.

\begin{cor}\label{cor:odd-GPin-properties}
Assume Desideratum~\ref{des:GSpin-odd}. Then the local Langlands correspondence for $\GPin(V)$
(see Proposition~\ref{prop:odd-GPin-packets}) satisfies the following properties.
\begin{enumerate}
\item For each $(\phi,\widetilde\omega)\in\widetilde\Phi(\GPin(V))$, the map
\[
\begin{aligned}
\iota^{\GPin(V)}_{\mathfrak w}:\Pi_{\phi,\widetilde\omega}
&\longrightarrow\widehat S_\phi,\\
\pi&\longmapsto\iota^{\GSpin(V)}_{\mathfrak w}(\pi|_{\GSpin(V)})
\end{aligned}
\]
is a bijection. Equivalent Whittaker data give the same bijection,
and tensoring by $\sign$ preserves the label in $\widehat S_\phi$.

\item A member of $\Pi_{\phi,\widetilde\omega}$ is tempered if
and only if $\phi$ is tempered, and is square-integrable modulo $Z$
if and only if $\phi$ is discrete tempered.

\item The packet $\Pi_{\phi,\widetilde\omega}$ contains a
$\mu$-generic representation if and only if $L(s,\phi,\Ad)$ is
regular at $s=1$. When it exists, the generic member is unique and
corresponds to $\mathbf1$ under $\iota^{\GPin(V)}_{\mathfrak w}$.

\item Fix a hyperspecial subgroup $K\subset \GSpin(V)$ and a compatible
unramified Whittaker datum. For every unramified $\phi$ and every
extension $\widetilde\omega$, the packet
$\Pi_{\phi,\widetilde\omega}$ contains a unique $K$-spherical
representation. Its restriction to $\GSpin(V)$ has Satake parameter $\phi$,
and its label under $\iota^{\GPin(V)}_{\mathfrak w}$ is $\mathbf1$.
\end{enumerate}
\end{cor}

\begin{proof}
Let $\pi=\pi_{\sigma,\widetilde\omega}$ be as in
\eqref{eq:odd-extension}, so that $\pi|_{\GSpin(V)}=\sigma$ on the same
representation space. The bijection in (1) is the composition of
the restriction bijection in Proposition~\ref{prop:odd-GPin-packets}
with the connected parametrization given in Desideratum~\ref{des:GSpin-odd}(2). Since $\sign|_{\GSpin(V)}=1$, tensoring
by $\sign$ does not change this label. This proves (1). We note that (2) follows directly from Lemma~\ref{lem:clifford}(E) and Desideratum~\ref{des:GSpin-odd}(3) (the argument is analogous to the proof of Theorem \ref{thm:LLCGPin}(b)). 

For (3), since $U(F)\subset \GSpin(V)$ and $\pi|_{\GSpin(V)}=\sigma$, we have the equality
\[
\Hom_{U(F)}(\pi,\mu)=\Hom_{U(F)}(\sigma,\mu).
\]
Hence $\pi$ is $\mu$-generic if and only if $\sigma$ is. From (1) and Desideratum~\ref{des:GSpin-odd}(3), we obtain (3).

Finally, for (4), we have
\[
\pi^K=\sigma^K
\]
because $K\subset \GSpin(V)$. Consequently, (4) follows from Desideratum~\ref{des:GSpin-odd}(4).
This completes the proof of the corollary.
\end{proof}

\begin{remark}\label{rem:odd-generic-spherical}
We discuss two consequences of the choice of central character.
First, both extensions of a generic representation of $\GSpin(V)$ are
generic. However, they lie in different $L$-packets, namely the two $L$-packets
indexed by the extensions of $\omega_\phi$ to $Z$. 

Second, the subgroup $K$ in part (4) is hyperspecial in $\GSpin(V)$. It is also compact open in $\GPin(V)$, but both extensions of a
$K$-spherical representation of $\GSpin(V)$ have $K$-fixed vectors. A larger
compact subgroup can distinguish the two extensions. Indeed,
suppose that the central odd element $\zeta$ is chosen so that
$\zeta^2\in K$, and let
\[
K^+=K\langle\zeta\rangle=K\sqcup\zeta K.
\]
Then $K^+$ is a compact open subgroup of $\GPin(V)$, and
\[
\pi_{\sigma,\widetilde\omega}^{K^+}=
\begin{cases}
\sigma^K,&\widetilde\omega(\zeta)=1,\\
0,&\widetilde\omega(\zeta)\ne1.
\end{cases}
\]
If $\phi$ is unramified, then the $K$-spherical representation $\sigma_K$ of $\GSpin(V)$ has
$\omega_\phi(\zeta^2)=1$ because $\zeta^2\in K\cap Z(\GSpin(V))$. Hence
the two extensions of $\omega_\phi$ therefore take values
$1$ and $-1$ on $\zeta$. Exactly one of the two $L$-packets contains
a $K^+$-spherical member. This explains why the choice of compact
subgroup must be included in the unramified assertion. We note that the square class of $\zeta^2$ is intrinsic since replacing $\zeta$ by $t\zeta$ gives $(t\zeta)^2=t^2\zeta^2$. In particular, if the valuation of $\zeta^2$ is odd, no such rescaling puts its square in a compact subgroup.
\end{remark}

\begin{remark}
    When $\dim V$ is odd, the map $\iota^{\GPin(V)}_{\mathfrak w}$ is entirely determined by Desideratum \ref{des:GSpin-odd}(2). Indeed, we always have that $\pi|_{\GSpin(V)}$ is irreducible when $\dim V$ is odd. This is in contrast to the even dimensional case (see Remark \ref{rmk canonicity of LLC GPin even}) where the restriction may be reducible.
\end{remark}


\section{The Langlands Classification}\label{sec Langlands classification}

In this section, we recall the Langlands classification for the quasi-split groups $\GL_k(F)$, $\GSpin(V_n)$, and $\GPin(V_{2n})$. For $\GL_k(F)$, we extract our form of the  Langlands classification from \cite{Zel80} and \cite{MW86}. For the connected quasi-split groups $\GSpin(V_{n})(F)$, we obtain the Langlands classification from \cite{Kon03}, but in a slightly altered form. We then deduce the Langlands classification for the disconnected quasi-split group $\GPin(V_{2n})$ (Theorem \ref{thm Langlands Classification for GPin(2n)}). We also compare it with the Langlands classification obtained from Ban and Jantzen in \cite[Theorem 4.2]{BJ01} (Remark \ref{rmk compare Langlands classification BJ01}).

For any $k\in\Z_{\geq 1}$, we fix a Borel subgroup of $\GL_k(F)$. Let $P$ be the standard parabolic subgroup of $\GL_k$ with Levi subgroup isomorphic to $\GL_{k_1}(F)\times\cdots\times\GL_{k_r}(F)$, where $k=k_1+\cdots+k_r$. Given irreducible smooth representations $\pi_i$ of $\GL_{k_i}(F)$, we let 
\[
\pi_1\times\cdots\times\pi_r
\]
denote the normalized parabolic induction of $\pi_1\otimes\cdots\otimes\pi_r$ from $P$ to $\GL_k(F).$

A \emph{segment} is a set $[x,y]_\rho=\{\rho\lvert\cdot\rvert^x,\rho\lvert\cdot\rvert^{x-1},\dots,\rho\lvert\cdot\rvert^y\}$, where $\rho$ is an irreducible unitary supercuspidal representation of $\GL_d(F)$ for some $d\in\mathbb{Z}_{\geq1}$ and $x,y\in\mathbb{R}$ with $x-y\in\mathbb{Z}_{\geq 0}.$
A theorem of Bernstein associates to each segment an irreducible essentially discrete representation of $\GL_{d(x-y+1)}(F)$.

\begin{thm}[{\cite[Theorem 9.3]{Zel80}}]\label{thm segment rep} 
Let $[x,y]_\rho$ be a segment. Then, there exists a unique irreducible subrepresentation, denoted $\Delta_\rho[x,y]$, of $\rho|\cdot|^x\times\cdots\times\rho|\cdot|^y.$ Moreover, for any irreducible essentially discrete series representation $\pi$ of $\GL_k(F)$ there exists a segment such that $\Delta_\rho[x,y]=\pi.$
\end{thm}

The following form of the Langlands classification for $\GL_k(F)$ follows from \cite[Theorem 6.1]{Zel80} and \cite[Corollaire I.7.4]{MW86}.

\begin{thm}[The Langlands classification for $\GL_k(F)$]\label{thm Langlands classification GLn}
Any irreducible smooth representation $\tau$ of $\GL_k(F)$ is equivalent to a unique irreducible subrepresentation of a normalized parabolic induction of the form, called a standard module,
\[\Delta_{\rho_1}[x_1,y_1]\times\cdots\times\Delta_{\rho_r}[x_r,y_r],\]
where $\rho_i$ is an irreducible unitary supercuspidal representation of $\GL_{n_i}(F),$ $[x_i,y_i]_{\rho_i}$ is a segment, and $x_1+y_1\leq\cdots\leq x_r+y_r.$ Moreover, this collection of segments is unique. Here $\sum_{i=1}^r(x_i-y_i+1)n_i=k$, since $\Delta_{\rho_i}[x_i,y_i]$ is a representation of $\GL_{(x_i-y_i+1)n_i}(F)$. In this setting, we write
$$
\tau=L(\Delta_{\rho_1}[x_1,y_1],\dots,\Delta_{\rho_r}[x_r,y_r]).
$$
\end{thm}
In the terminology of \cite{Zel80}, we note that since $x_1+y_1\leq\cdots\leq x_r+y_r$ the segments are ordered so that if $[x_i,y_i]_{\rho_i}$ and $[x_j,y_j]_{\rho_j}$ are linked segments and $i<j$, then $[x_i,y_i]_{\rho_i}$ precedes $[x_j,y_j]_{\rho_j}$. Also, we allow for $r=0$ in the above theorem. This corresponds to the trivial representation of the trivial group $\GL_0(F)$.

Next, we recall the Langlands classification for $\GSpin(V_{2n+1}).$ Fix a Borel subgroup of $\GSpin(V_{2n+1}).$ Consider the standard parabolic subgroup $P$ of $\GSpin(V_{2n+1})$ with Levi subgroup $M$ isomorphic to $\GL_{k_1}(F)\times\cdots\times\GL_{k_r}(F)\times\GSpin(V_{2n_0+1})$. Note that all Levi subgroups of $\GSpin(V_{2n+1})$ are of this form (\cite[Theorem 2.7]{Asg02}). We classify the unramified quasi-characters of $M$.

\begin{lemma}\label{lemma GSpin odd unram chars}
    Consider a Levi subgroup $M\cong \GL_{k_1}(F)\times\cdots\times\GL_{k_r}(F)\times\GSpin(V_{2n_0+1})$ of $\GSpin(V_{2n+1})$. Let $\lambda$ be an unramified quasi-character of $M$. Then there exist  $a_1,\dots,a_r,x\in\mathbb{C}$ such that, for $(m_1,m_2,\dots,m_r,m_0)\in \GL_{k_1}(F)\times\cdots\times\GL_{k_r}(F)\times \GSpin(V_{2n_0+1})\cong M,$ we have
    \[
    \lambda(m_1,m_2,\dots,m_r,m_0)=|m_1|^{a_1}\cdots|m_r|^{a_r}|N(m_0)|^x.
    \]
\end{lemma}

\begin{proof}
    It is well-known that any unramified quasi-character of $\GL_k(F)$ is of the form $|\cdot|^a$ for some $a\in\mathbb{C}$. This also gives the claim for $\GSpin(V_1)(F)=\GL_1(F)$. Thus it suffices to show that, for $n\geq 1$, any unramified quasi-character of $\GSpin(V_{2n+1})$ is of the form $|N(g)|^x$ for some $x\in\mathbb{C}$. 

    Let $\RG=\GSpin(V_{2n+1})$ for brevity. It is know that $\RG_{der}=\Spin(V_{2n+1})$ and the norm map induces an isomorphism $\RG/\RG_{der}\cong\GL_1$ (e.g., see \cite[\S2.1]{GT19}). Consequently, we have
    $X^*_F(\RG)=\mathbb{Z}N$. Let $\chi$ be an unramified character of $G=\RG(F).$ Then $\chi$ is trivial on $\RG_{der}(F)$. Furthermore, since $\chi$ is unramified, it is trivial on $\cap_{\lambda\in X^*_F(\RG)}\ker(|\lambda|).$ However, since $\RG/\RG_{der}\cong\mathbb{G}_m$ and $X^*_F(\RG)=X^*_F(\RG/\RG_{der})$, we obtain that $\chi$ is trivial on $\ker(|N|)$.

    Since $n\geq 1$, $V_{2n+1}$ contains a hyperbolic place (as it is quasi-split). In particular, given $a\in F^\times$, there exist $v,w\in V_{2n+1}$ such that $q(v)=a$ and $q(w)=1$. We have $vw\in \RG(F)$ by Lemma \ref{lemma:homogeneous} and $N(vw)=a$ by Equation \eqref{eq:Clifford_norm}. Consequently, $N:G\rightarrow F^\times$ is surjective. 
    Thus, we obtain an isomorphism
    \[
    \RG(F)/\ker(|N|)\cong q^\mathbb{Z}=\{q^t \ | \ t\in\mathbb{Z}\},
    \]
    where $q^{-1}=|\varpi|_F$ for some choice of uniformizer $\varpi$. Since every character of $q^\mathbb{Z}$ is of the form $t\mapsto t^s$ for some $s\in\mathbb{C}$, the lemma follows. \qedhere 
\end{proof}

 Recall from \cite[Proposition 2.4]{Asg02} that the root datum for $\GSpin(V_{2n+1})$ is given by $X=\mathrm{span}_\mathbb{Z}\{e_0,e_1,\dots,e_n\}$ and $X^\vee=\mathrm{span}_\mathbb{Z}\{e_0^\vee,e_1^\vee,\dots,e_n^\vee\}$ with respect to the standard choice of simple roots $\Delta=\{\alpha_i \ | \ i=1,\dots,n\}$, where $\alpha_i=e_i-e_{i+1}$ and $\alpha_n=e_n$ and dual roots $\Delta^\vee=\{\alpha_1^\vee,\dots,\alpha_n^\vee\}$, where $\alpha_i^\vee=e_{i}^\vee-e_{i+1}^\vee$ for $i=1,\dots,n-1$ and $\alpha_n^\vee=2e_n^\vee-e_0^\vee$. We describe the norm map $N$ in terms of this character lattice next.

 \begin{lemma}\label{lemma description of N for GSpin odd}
     On a maximal torus $T$ of $\GSpin(V_{2n+1})$, we have $|N|=2e_0+e_1+\cdots+e_n.$
 \end{lemma}

 \begin{proof}
    Here, we abuse notation and often write $|N|$  also for its restriction to $T$.
     Since $|N|$ is a character of $\GSpin(V_{2n+1})$, it is trivial on its derived subgroup \[[\GSpin(V_{2n+1}),\GSpin(V_{2n+1})].\] Since \[\alpha_i^\vee(\mathbb{G}_m)\subseteq [\GSpin(V_{2n+1}),\GSpin(V_{2n+1})],\] it follows that $\langle N, \alpha_i^\vee\rangle=0$ for $i=1,\dots,n$. Write
     \[
     N=\sum_{i=0}^n c_ie_i.
     \]
     For $i=1,\dots,n-1$, we obtain $0=\langle N, \alpha_i^\vee\rangle=c_i-c_{i+1}$ and so $c_1=c_2=\cdots =c_n$. We also obtain $0=\langle N, \alpha_n^\vee\rangle=2c_n-c_0.$ Thus it suffices to determine $c_0.$ For this, we note that on the scalar torus, we have $|N(z)|=|z|^2$ and $e_0(z)=|z|$. Thus $c_0=2$ and we obtain $|N|=2e_0+e_1+\cdots+e_n.$ This completes the proof of the lemma.
 \end{proof}

Given irreducible smooth representations $\pi_i$ of $\GL_{k_i}(F)$ and $\sigma$ of $\GSpin(V_{2n_0+1})$, we let 
\[
\pi_1\times\cdots\times\pi_r\rtimes\sigma
\]
denote the normalized parabolic induction of $\pi_1\otimes\cdots\otimes\pi_r\otimes\sigma$ from the standard parabolic subgroup $P$ of $\GSpin(V_{2n+1})$ with Levi subgroup isomorphic to $\GL_{k_1}(F)\times\cdots\times\GL_{k_r}(F)\times\GSpin(V_{2n_0+1})$ to $\GSpin(V_{2n+1})$. The Langlands classification for $\GSpin(V_{2n+1})$ takes the following form.

\begin{thm}[The Langlands classification for $\GSpin(V_{2n+1})$]\label{thm Langlands Classification for GSpin(2n+1)}
    Every irreducible smooth representation $\pi$ of $\GSpin(V_{2n+1})$ is equivalent to a unique irreducible subrepresentation of a normalized parabolic induction of the form, called a standard module,
\[\Delta_{\rho_1}[x_1,y_1]\times\cdots\times\Delta_{\rho_r}[x_r,y_r]\rtimes|N|^x\pi_{temp},\]
where $\rho_i$ is an irreducible unitary supercuspidal representation of $\GL_{n_i}(F),$ $x_1+y_1\leq\cdots\leq x_r+y_r<2x,$ $x\in\mathbb{R},$  and  $\pi_{temp}$ is an irreducible tempered representation of $\GSpin(V_{2n_0+1})$ with $|N|^x\pi_{temp}(g):=|N(g)|^x\pi_{temp}(g)$ for $g\in \GSpin(V_{2n_0+1})$. We note that $r=0$ is allowed.

In this situation, we write 
\[
\pi=L(\Delta_{\rho_1}[x_1,y_1],\dots,\Delta_{\rho_r}[x_r,y_r];|N|^x\pi_{temp})
\]
and call $(\Delta_{\rho_1}[x_1,y_1],\dots,\Delta_{\rho_r}[x_r,y_r];|N|^x\pi_{temp})$ the \emph{Langlands data}, or $L$-data, of $\pi.$ Moreover, the $L$-data is unique up to rearrangement.
\end{thm}

\begin{proof}
    Recall from \cite[Proposition 2.4]{Asg02} that the root datum for $\GSpin(V_{2n+1})$ is given by $X=\mathrm{span}_\mathbb{Z}\{e_0,e_1,\dots,e_n\}$ and $X^\vee=\mathrm{span}_\mathbb{Z}\{e_0^\vee,e_1^\vee,\dots,e_n^\vee\}$ with respect to the standard choice of simple roots $\Delta=\{\alpha_i \ | \ i=1,\dots,n\}$, where $\alpha_i=e_i-e_{i+1}$ and $\alpha_n=e_n$ and dual roots $\Delta^\vee=\{\alpha_1^\vee,\dots,\alpha_n^\vee\}$, where $\alpha_i^\vee=e_{i}^\vee-e_{i+1}^\vee$ for $i=1,\dots,n-1$ and $\alpha_n^\vee=2e_n^\vee-e_0^\vee$.

    Let $\pi$ be an irreducible smooth representation of $\GSpin(V_{2n+1})$. By the usual Langlands classification for $\GSpin(V_{2n+1})$, there exists a Levi subgroup $M\cong\GL_{k_1}(F)\times\cdots\times\GL_{k_s}(F)\times \GSpin(V_{2n_0+1})$, tempered representations $\tau_i$ of $\GL_{k_i}(F)$ for $i=1,\dots,s$ and $\tau_0$ of $\GSpin(V_{2n_0+1})$ along with an unramified quasi-character $\lambda$ of $M$ satisfying $\alpha^\vee(\lambda)<0$ for any $\alpha\in\Delta_M$ where $\Delta_M$ denotes the subset $\Delta$ which do not lie in the set of simple roots of $M$ such that $\pi$ is the unique irreducible subrepresentation of 
    \[
     i_{P}^{\GSpin(V_{2n+1})}((\tau_1\otimes\cdots\otimes\tau_s\otimes\tau_0)\otimes\lambda).
    \]
    Explicitly, there exist $a_1,\dots,a_s\in\mathbb{R}$ and $x\in\mathbb{R}$ such that $\lambda(m_1,m_2,\dots,m_s,m_0)=|m_1|^{a_1}\cdots|m_s|^{a_s}|N(m_0)|^x$ for \[(m_1,m_2,\dots,m_s,m_0)\in \GL_{k_1}(F)\times\cdots\times\GL_{k_s}(F)\times \GSpin(V_{2n_0+1}).\] Here, we used Lemma \ref{lemma GSpin odd unram chars} and note that the imaginary parts of the exponents are absorbed into the $\tau_i$'s in our notation.
    The condition $\alpha^\vee(\lambda)<0$ for any $\alpha\in\Delta_M$ is equivalent to $a_1<a_2<\cdots<a_s<x$ (this can be seen directly from Lemma \ref{lemma description of N for GSpin odd}).

    Now, by Harish-Chandra's classification of tempered representations (\cite[Proposition III.4.1]{Wal03}), any tempered representation of $\GL_n(F)$ can be expressed as an irreducible parabolic induction of discrete series representations and essentially discrete series representations of $\GL_n(F)$ are of the form $\Delta_\rho[x,y]=\Delta_\rho[\frac{x-y}{2}, -\frac{x-y}{2}]|\cdot|^{\frac{x+y}{2}}$, where $\Delta_\rho[\frac{x-y}{2},-\frac{x-y}{2}]$ is a unitary discrete series representation (\cite[Theorems 9.3 and 9.7]{Zel80}). The theorem then follows directly from the description of the Langlands classification and decomposing each $\tau_i.$
\end{proof}

Extending the Langlands classification to $\GPin(V_{2n+1})$ is relatively straightforward. We note that unlike the even dimensional cases below, the standard Levi subgroups of $\GPin(V_{2n+1})$ are simple to describe. Indeed, as in the proof of Proposition \ref{prop:odd-GPin-packets}, fix an orthogonal basis $v_1,\dots,v_{2n+1}$ of $V_{2n+1}$ and set
    \[
    \zeta=v_1\cdots v_{2n+1}.
    \]
    Recall that $Z=Z(\GPin(V_{2n+1}))=F^\times\sqcup F^\times\zeta, \GSpin(V_{2n+1})\cap Z=F^\times,$ and \[\GPin(V_{2n+1})=\GSpin(V_{2n+1})Z.\] It follows that any standard parabolic subgroup $P$ of $\GPin(V_{2n+1})$ satisfies $P=P^0Z$ and similarly for its Levi subgroups. 
We obtain that each standard Levi subgroup is of the form $\GL_{k_1}(F)\times\cdots\times\GL_{k_r}(F)\times\GPin(V_{2n_0+1})$.

Given irreducible smooth representations $\pi_i$ of $\GL_{k_i}(F)$ and $\sigma$ of $\GPin(V_{2n_0+1})$, we let 
\[
\pi_1\times\cdots\times\pi_r\rtimes\sigma
\]
denote the normalized parabolic induction of $\pi_1\otimes\cdots\otimes\pi_r\otimes\sigma$ from the standard parabolic subgroup $P$ of $\GPin(V_{2n+1})$ with Levi subgroup isomorphic to $\GL_{k_1}(F)\times\cdots\times\GL_{k_r}(F)\times\GPin(V_{2n_0+1})$ to $\GPin(V_{2n+1})$. The Langlands classification of $\GPin(V_{2n+1})$ takes the following form. 

\begin{thm}[The Langlands classification for $\GPin(V_{2n+1})$]\label{thm Langlands Classification for GPin(2n+1)}
    Every irreducible smooth representation $\pi$ of $\GPin(V_{2n+1})$ is equivalent to a unique irreducible subrepresentation of a normalized parabolic induction of the form, called a standard module,
\[\Delta_{\rho_1}[x_1,y_1]\times\cdots\times\Delta_{\rho_r}[x_r,y_r]\rtimes|N|^x\pi_{temp},\]
where $\rho_i$ is an irreducible unitary supercuspidal representation of $\GL_{n_i}(F),$ $x_1+y_1\leq\cdots\leq x_r+y_r<2x,$ $x\in\mathbb{R},$  and  $\pi_{temp}$ is an irreducible tempered representation of $\GPin(V_{2n_0+1})$ with $|N|^x\pi_{temp}(g):=|N(g)|^x\pi_{temp}(g)$ for $g\in \GPin(V_{2n_0+1})$. We note that $r=0$ is allowed.

In this situation, we write 
\[
\pi=L(\Delta_{\rho_1}[x_1,y_1],\dots,\Delta_{\rho_r}[x_r,y_r];|N|^x\pi_{temp})
\]
and call $(\Delta_{\rho_1}[x_1,y_1],\dots,\Delta_{\rho_r}[x_r,y_r];|N|^x\pi_{temp})$ the \emph{Langlands data}, or $L$-data, of $\pi.$ Moreover, the $L$-data is unique up to rearrangement.
\end{thm}

\begin{proof}
    Let $\pi\in\mathrm{Irr}(\GPin(V_{2n+1})).$ We have that $\pi|_{\GSpin(V_{2n+1})}=\sigma$ is irreducible by Schur's lemma. From Theorem \ref{thm Langlands Classification for GSpin(2n+1)}, consider the Langlands classification
    \[
    \sigma=L(\Delta_{\rho_1}[x_1,y_1],\dots,\Delta_{\rho_r}[x_r,y_r];|N|^x\sigma_{temp}).
    \]
    Since $\sigma_{temp}\in \mathrm{Irr}(\GSpin(V_{2n_0+1}))$ is tempered and $\sigma_{temp}^\theta\cong\sigma_{temp}$, from Lemma \ref{lem:clifford}(C,E), we obtain that 
    \[
    \mathrm{Ind}_{\GSpin(V_{2n_0+1})}^{\GPin(V_{2n_0+1})}\sigma_{temp}=\pi_{temp}\oplus\pi_{temp}\otimes\sign,
    \]
    where $\pi_{temp},\pi_{temp}\otimes\sign\in\mathrm{Irr}(\GPin(V_{2n_0+1}))$ are tempered. 

    We have that both
    \[
    I_1:=\Delta_{\rho_1}[x_1,y_1]\times\cdots\times\Delta_{\rho_r}[x_r,y_r]\rtimes|N|^x\pi_{temp}
    \]
    and
    \[
    I_2:=\Delta_{\rho_1}[x_1,y_1]\times\cdots\times\Delta_{\rho_r}[x_r,y_r]\rtimes|N|^x(\pi_{temp}\otimes\sign)
    \]
    are standard modules of $\GPin(V_{2n+1})$. Note that
    \[
    I_1\cong I_2\otimes\sign.
    \]

Let $P$ denote the standard parabolic subgroup of $\GPin(V_{2n+1})$ underlying the above parabolic inductions and let $M$ denote its standard Levi subgroup. Since $Z\subseteq M$ and $\GPin(V_{2n+1})=\GSpin(V_{2n+1})Z$, we have $\GPin(V_{2n+1})=P\cdot\GSpin(V_{2n+1})$. From Mackey theory, for $j=1,2,$ we obtain
\[
\mathrm{Res}_{\GSpin(V_{2n+1})}^{\GPin(V_{2n+1})}(I_j)\cong \Delta_{\rho_1}[x_1,y_1]\times\cdots\times\Delta_{\rho_r}[x_r,y_r]\rtimes|N|^x\sigma_{temp}.
\]
From Theorem \ref{thm Langlands Classification for GSpin(2n+1)}, we know that $\sigma$ is the unique irreducible subrepresentation of $\mathrm{Res}_{\GSpin(V_{2n+1})}^{\GPin(V_{2n+1})}(I_j)$. Since $Z\subseteq Z(M)$, both $I_j$ admit central characters. Furthermore, any $\GSpin(V_{2n+1})$-invariant subspace of $I_j$ must also be $\GPin(V_{2n+1})$-invariant since $\GPin(V_{2n+1})=\GSpin(V_{2n+1})Z$. Therefore, each $I_j$ admits a unique irreducible subrepresentation $\pi_j$ such that \[\mathrm{Res}_{\GSpin(V_{2n+1})}^{\GPin(V_{2n+1})}(\pi_j)=\sigma.\]
Since $I_1\cong I_2\otimes\sign,$ we have $\pi_1\cong \pi_2\otimes\sign.$ From Lemma \ref{lem:clifford}(A), it follows that $\pi$ is isomorphic to exactly one of $\pi_j$ (exactly which one is determined by the central character; see the proof of Proposition \ref{prop:odd-GPin-packets}). Finally, uniqueness of the $L$-data follows from Theorem \ref{thm Langlands Classification for GSpin(2n+1)} and the fact that the two extensions of $\sigma$ are not isomorphic. \qedhere
\end{proof}

Next we discuss the Langlands classification for $\GSpin(V_{2n})$. The Levi subgroups require further discussion in this case. First, we fix a Borel subgroup. Any standard Levi subgroup $M$ of $\GSpin(V_{2n})$ is isomorphic to a product $\GL_{k_1}(F)\times\cdots\times\GL_{k_r}(F)\times \GSpin(V_{2n_0}).$ Let $P$ be the associated standard parabolic subgroup. If $n_0=0$ and $k_r>1$, then there exists another standard parabolic subgroup $P'$ (with Levi subgroup isomorphic to $M$) which is related to $P$ via the outer conjugation. To account for this, we must keep track of the standard parabolic subgroup which we are inducting from. Given irreducible smooth representations $\pi_i$ of $\GL_{k_i}(F)$ and $\sigma$ of $\GSpin(V_{2n_0})$, along with a standard parabolic subgroup $P$ with Levi subgroup isomorphic to $\GL_{k_1}(F)\times\cdots\times\GL_{k_r}(F)\times \GSpin(V_{2n_0})$, we let 
\[
i_{P}^{\GSpin(V_{2n})}(\pi_1\otimes\cdots\otimes\pi_r\otimes\sigma)
\]
denote the normalized parabolic induction of $\pi_1\otimes\cdots\otimes\pi_r\otimes\sigma$ from $P$ to $\GSpin(V_{2n})$. Throughout, we implicitly assume that the ordering of the general linear factors of $\GL_{k_1}(F)\times\cdots\times\GL_{k_r}(F)\times \GSpin(V_{2n_0})$ are determined by $P$ based on the roots of the Levi subgroup.

We remark that, even modulo the outer conjugation, the standard Levi subgroups do not correspond uniquely to the above isomorphism classes. Indeed, if $\GSpin(V_{2})$ is split, then $\GSpin(V_{2})=\GL_1(F)\times\GL_1(F)$ and so
\begin{align*}
    &\GL_{k_1}(F)\times\cdots\times\GL_{k_s}(F)\times \GSpin(V_{2})\\
    =&\GL_{k_1}(F)\times\cdots\times\GL_{k_s}(F)\times\GL_1(F)\times \GSpin(V_{0}).
\end{align*}
Consequently, we exclude $n_0=1$ when $\GSpin(V_{2n})$ is split in the factors of our Levi subgroups.
We classify the unramified quasi-characters of $M$.

\begin{lemma}\label{lemma GSpin even unram chars}
    Consider a Levi subgroup $M\cong \GL_{k_1}(F)\times\cdots\times\GL_{k_r}(F)\times\GSpin(V_{2n_0})$ of $\GSpin(V_{2n})$. Let $\lambda$ be an unramified quasi-character of $M$. Then there exist  $a_1,\dots,a_r,x\in\mathbb{C}$ such that, for $(m_1,m_2,\dots,m_r,m_0)\in \GL_{k_1}(F)\times\cdots\times\GL_{k_r}(F)\times \GSpin(V_{2n_0})\cong M$ (with $n_0\neq 1$ if $\GSpin(V_{2n})$ is split) we have
    \[
    \lambda(m_1,m_2,\dots,m_r,m_0)=|m_1|^{a_1}\cdots|m_r|^{a_r}|N(m_0)|^x.
    \]
\end{lemma}
\begin{proof}
    The proof is similar to that of Lemma \ref{lemma GSpin odd unram chars} for $n\geq 2$. 
    For $n=1$, we note that $\Spin_2$ is a torus. Nevertheless, if $\GSpin(V_{2})$ is split, then $\GSpin(V_{2})=\GL_1\times\GL_1=\GL_1\times\GSpin_0$ and, when viewed in this manner, the claim holds. 
    On the other hand, if $\GSpin(V_{2})$ is not split (but is quasi-split), then $\GSpin(V_{2})\cong\mathrm{Res}_{E/F}(\mathbb{G}_m)$ where $E$ denotes the quadratic extension of $F$ over which $\GSpin(V_{2})$ splits. In this case, the Clifford norm is the norm map $\GSpin(V_{2})\cong E^\times\rightarrow F^\times$ (\cite[\S2.2]{Em20}). In general, the norm map is not surjective.  However, $E^\times/\ker(|N|)\cong\mathbb{Z}$ from which the claim follows.
\end{proof}

 Recall from \cite[Proposition 2.4]{Asg02} that the root datum for $\GSpin(V_{2n})$ is given by $X=\mathrm{span}_\mathbb{Z}\{e_0,e_1,\dots,e_n\}$ and $X^\vee=\mathrm{span}_\mathbb{Z}\{e_0^\vee,e_1^\vee,\dots,e_n^\vee\}$ with respect to the standard choice of simple roots $\Delta=\{\alpha_i \ | \ i=1,\dots,n\}$, where $\alpha_i=e_i-e_{i+1}$ and $\alpha_n=e_{n-1}+e_n$ and dual roots $\Delta^\vee=\{\alpha_1^\vee,\dots,\alpha_n^\vee\}$, where $\alpha_i^\vee=e_{i}^\vee-e_{i+1}^\vee$ for $i=1,\dots,n-1$ and $\alpha_n^\vee=e_{n-1}^\vee+e_n^\vee-e_0^\vee$. We describe the norm map $N$ in terms of this character lattice next.

 \begin{lemma}\label{lemma description of N for GSpin even}
     On a maximal torus $T$ of $\GSpin(V_{2n})$, we have $|N|=2e_0+e_1+\cdots+e_n.$
 \end{lemma}

 \begin{proof}
    The proof is the same as that of Lemma \ref{lemma description of N for GSpin odd} except we use the coroot $\alpha_n^\vee=e_{n-1}^\vee+e_n^\vee-e_0^\vee$. We omit the details.
 \end{proof}

The Langlands classification for $\GSpin(V_{2n})$ takes the following form.

\begin{thm}[The Langlands classification for $\GSpin(V_{2n})$]\label{thm Langlands Classification for GSpin(2n)}
    Every irreducible smooth representation $\pi$ of $\GSpin(V_{2n})$ is equivalent to a unique irreducible subrepresentation of a normalized parabolic induction of the form, called a standard module,
\[i_{P}^{\GSpin(V_{2n})}(\Delta_{\rho_1}[x_1,y_1]\otimes\cdots\otimes\Delta_{\rho_r}[x_r,y_r]\otimes|N|^x\pi_{temp}),\]
where $P$ is a standard parabolic subgroup with Levi subgroup isomorphic to $\GL_{k_1}(F)\times\cdots\times\GL_{k_r}(F)\times \GSpin(V_{2n_0})$ (with $n_0\neq 1$ if $\GSpin(V_{2n})$ is split),
$\rho_i$ is an irreducible unitary supercuspidal representation of $\GL_{n_i}(F),$ $x_1,\dots,x_{r},x\in\mathbb{R}$ with $x_1+y_1\leq\cdots \leq  x_{r}+y_{r}$ and  
\begin{itemize}
    \item if $k_r\neq 1$ or $n_0\neq0$, then $x_{r}+y_{r}<2x$; and
    \item if $k_r= 1$ and $n_0=0$, then $x_{r-1}+y_{r-1}\leq\min\{2x_{r},4x-2x_{r}\}$ and $x_{r-1}+y_{r-1}<2x$;
\end{itemize}
and  $\pi_{temp}$ is an irreducible tempered representation of $\GSpin(V_{2n_0})$ with $|N|^x\pi_{temp}(g):=|N(g)|^x\pi_{temp}(g)$ for $g\in \GSpin(V_{2n_0})$. We note that $r=0$ is allowed.

In this situation, we write 
\[
\pi=L(\Delta_{\rho_1}[x_1,y_1],\dots,\Delta_{\rho_r}[x_r,y_r];|N|^x\pi_{temp};P)
\]
and call $(\Delta_{\rho_1}[x_1,y_1],\dots,\Delta_{\rho_r}[x_r,y_r];|N|^x\pi_{temp};P)$ the \emph{Langlands data}, or $L$-data, of $\pi.$
\end{thm}

\begin{proof}
    The proof is largely similar to that of Theorem \ref{thm Langlands Classification for GSpin(2n+1)} except that the root datum is more complicated.
    Recall from \cite[Proposition 2.4]{Asg02} that the root datum for $\GSpin(V_{2n})$ is given by $X=\mathrm{span}_\mathbb{Z}\{e_0,e_1,\dots,e_n\}$ and $X^\vee=\mathrm{span}_\mathbb{Z}\{e_0^\vee,e_1^\vee,\dots,e_n^\vee\}$ with respect to the standard choice of simple roots $\Delta=\{\alpha_i \ | \ i=1,\dots,n\}$, where $\alpha_i=e_i-e_{i+1}$ and $\alpha_n=e_{n-1}+e_n$ and dual roots $\Delta^\vee=\{\alpha_1^\vee,\dots,\alpha_n^\vee\}$, where $\alpha_i^\vee=e_{i}^\vee-e_{i+1}^\vee$ for $i=1,\dots,n-1$ and $\alpha_n^\vee=e_{n-1}^\vee+e_n^\vee-e_0^\vee$.

    Let $\pi$ be an irreducible smooth representation of $\GSpin(V_{2n})$. By the usual Langlands classification for $\GSpin(V_{2n})$, there exists a Levi subgroup $M\cong\GL_{k_1}(F)\times\cdots\times\GL_{k_s}(F)\times \GSpin(V_{2n_0})$  (with $n_0\neq 1$ if $\GSpin(V_{2n})$ is split), tempered representations $\tau_i$ of $\GL_{k_i}(F)$ for $i=1,\dots,s$ and $\tau_0$ of $\GSpin(V_{2n_0})$ along with an unramified quasi-character $\lambda$ of $M$ satisfying $\alpha^\vee(\lambda)<0$ for any $\alpha\in\Delta_M$ where $\Delta_M$ denotes the subset $\Delta$ which do not lie in the set of simple roots of $M$ such that $\pi$ is the unique irreducible subrepresentation of 
    \[
    i_{P}^{\GSpin(V_{2n})}((\tau_1\otimes\cdots\otimes\tau_s\otimes\tau_0)\otimes\lambda).
    \]
    Explicitly, there exist $a_1,\dots,a_s\in\mathbb{R}$ and $x\in\mathbb{R}$ such that \[\lambda(m_1,m_2,\dots,m_s,m_0)=|m_1|^{a_1}\cdots|m_s|^{a_s}|N(m_0)|^x\] for $(m_1,m_2,\dots,m_s,m_0)\in \GL_{k_1}(F)\times\cdots\times\GL_{k_s}(F)\times \GSpin(V_{2n_0})$. Here, we used Lemma \ref{lemma GSpin even unram chars} and note that the imaginary parts of the exponents are absorbed into the $\tau_i$'s in our notation.
    The condition $\alpha^\vee(\lambda)<0$ for any $\alpha\in\Delta_M$ requires more finesse than in the case of Theorem \ref{thm Langlands Classification for GSpin(2n+1)}.

    Indeed, if $k_s\neq 1$ or $n_0\neq0$, then $a_1<\cdots<a_{s}<x$. This follows directly from  Lemma \ref{lemma description of N for GSpin even}. However, if $k_s= 1$ and $n_0=0$, then $\alpha_{n-1}^\vee(\lambda)=a_{s-1}-a_{s}<0$ and $\alpha_{n}^\vee(\lambda)=a_{s-1}+a_{s}-2x<0$. When combined with the conditions for the other coroots, we obtain that $a_1<\cdots<a_{s-1}<\min\{a_s,2x-a_s\}.$

    Now, by Harish-Chandra's classification of tempered representations (\cite[Proposition III.4.1]{Wal03}), any tempered representation of $\GL_n(F)$ can be expressed as an irreducible parabolic induction of discrete series representations and essentially discrete series representations of $\GL_n(F)$ are of the form $\Delta_\rho[x,y]=\Delta_\rho[\frac{x-y}{2}, -\frac{x-y}{2}]|\cdot|^{\frac{x+y}{2}}$, where $\Delta_\rho[\frac{x-y}{2},-\frac{x-y}{2}]$ is a unitary discrete series representation (\cite[Theorems 9.3 and 9.7]{Zel80}). Also, note that if $k_s= 1$ and $n_0=0$, then $y_r=x_r$ and so $a_{s-1}=\frac{x_{s-1}+y_{s-1}}{2}$ and $a_s=\frac{x_r+y_r}{2}=x_r$. The theorem then follows directly from the description of the Langlands classification and decomposing each $\tau_i.$
\end{proof}

We note that this description of the Langlands classification is quite complicated. The situation simplifies significantly when working modulo the outer conjugation or equivalently when considering $\GPin(V_{2n}).$ The first step in making this simplification explicit is given by the next lemma.

\begin{lemma}\label{lemma theta action on Langlands classification}
    Let $\theta$ denote an outer conjugation of $\GSpin(V_{2n})$ and $\pi$ be an irreducible smooth representation of  $\GSpin(V_{2n})$ with Langlands classification \[\pi=L(\Delta_{\rho_1}[x_1,y_1],\dots,\Delta_{\rho_r}[x_r,y_r];|N|^x\pi_{temp};P),\] where $P$ has Levi subgroup isomorphic to  $\GL_{k_1}(F)\times\cdots\times\GL_{k_r}(F)\times \GSpin(V_{2n_0})$ (with $n_0\neq 1$ if $\GSpin(V_{2n})$ is split).
    If $k_r\neq 1$ or $n_0\neq0$, then \[{}^\theta\pi=L(\Delta_{\rho_1}[x_1,y_1],\dots,\Delta_{\rho_r}[x_r,y_r];|N|^x ({}^\theta\pi_{temp});{}^\theta P).\] 
    If $k_r= 1$ and $n_0=0$, then \[{}^\theta\pi=L(\Delta_{\rho_1}[x_1,y_1],\dots,\Delta_{\pi_{temp}\rho_r^{-1}}[2x-x_r,2x-x_r];|N|^{x} \pi_{temp};P).\] 
\end{lemma}

\begin{proof}
    As the usual outer automorphism of the Dynkin diagram, we have that $\theta(\alpha_i)=\alpha_i$ for $i=1,\dots,n-2$, $\theta(\alpha_{n-1})=\alpha_n$, and $\theta(\alpha_n)=\alpha_{n-1}$. Consequently, we have that $\theta(e_i)=e_i$  $i=1,\dots,n-2$, $\theta(e_{n-1})=e_{n-1}$ and $\theta(e_n)=-e_n.$ Furthermore, since $\theta(N)=N,$ we obtain that $\theta(e_0)=e_0+e_n.$ Also, note that $\pi_{temp}$ is tempered if and only if ${}^\theta\pi_{temp}$ is tempered.

    Now, if $k_r\neq 1$ or $n_0\neq0$, then $\theta$ acts trivially on the unramified character in the Langlands classification of $\pi$ (when passing from $M$ to ${}^\theta M$). Consequently, we obtain that ${}^\theta\pi$ is a subrepresentation of 
    \[i_{{}^\theta P}^{\GSpin(V_{2n})}(\Delta_{\rho_1}[x_1,y_1]\otimes\cdots\otimes\Delta_{\rho_r}[x_r,y_r]\otimes|N|^x({}^\theta\pi_{temp})).\]
    But this has a unique irreducible subrepresentation from which the claim follows. 

    On the other hand, if $k_r= 1$ and $n_0=0$, then $\theta$ may act nontrivially on the unramified character. Indeed, let
    $a_1,\dots,a_r\in\mathbb{R}$ and $x\in\mathbb{R}$ such that \[\lambda(m_1,m_2,\dots,m_r,m_0)=|m_1|^{a_1}\cdots|m_r|^{a_r}|N(m_0)|^x\] for $(m_1,m_2,\dots,m_r,m_0)\in \GL_{k_1}(F)\times\cdots\times\GL_{k_{r-1}}(F)\times\GL_1(F)\times \GSpin(V_{0})$. 
    Applying Lemma \ref{lemma description of N for GSpin even}, we obtain (here, $N$ denotes the norm on $\GSpin(V_{0})$)
    \begin{align*}
    \lambda&=a_1(e_1+\cdots+e_{k_1})+\cdots+a_re_n+xN    \\
    &=a_1(e_1+\cdots+e_{k_1})+\cdots+a_re_n+2xe_0.
    \end{align*}
    Therefore, we have
    \begin{align*}
    {}^\theta\lambda&=a_1(e_1+\cdots+e_{k_1})+\cdots+-a_re_n+x(2e_0+2e_n)\\
    &=a_1(e_1+\cdots+e_{k_1})+\cdots+(2x-a_r)e_n+2xe_0 \\
    &=a_1(e_1+\cdots+e_{k_1})+\cdots+(2x-a_r)e_n+xN.
    \end{align*}
    That is, 
    \[{}^\theta\lambda(m_1,m_2,\dots,m_r,m_0)=|m_1|^{a_1}\cdots|m_r|^{2x-a_r}|N(m_0)|^{x}.\]
    Noting that ${}^\theta P=P$ and the restriction of $\theta$ to $\GL_1(F)\times\GSpin(V_0)$ is given by $\theta(m_r,m_0)=(m_r^{-1},m_rm_0)$, the claim then follows.
\end{proof}

We fix an $F$-pinning $(B,T,\{X_\alpha\}_{\alpha\in\Delta})$ of $\GSpin(V_{2n})$, where $\Delta$ denotes the set of simple roots corresponding to the Borel subgroup $B$ and maximal torus $T$ over $F$. The set of standard parabolic subgroups of $\GSpin(V_{2n})$ are in bijection with the $\Gamma_F$-stable subsets of $\Delta.$ To $S\subseteq\Delta$, we let $P_S$ denote the corresponding standard parabolic subgroup of $\GSpin(V_{2n})$ and let $M_S$ denote its Levi subgroup. Let $\epsilon\in\GPin(V_{2n})\setminus\GSpin(V_{2n})$ be as in Remark~\ref{rem:theta-pinning} which preserves the fixed $F$-pinning. Then $\epsilon$ also acts on $\Delta$ via $\theta=\mathrm{Int}(\epsilon)|_{\GSpin(V_{2n})}$. We have that ${}^\theta P_S=P_{\theta(S)}.$ We have that $\theta(S)\neq S$ if and only if $|S\cap\{\alpha_{n-1},\alpha_n\}|=1$ where $\alpha_{n-1},\alpha_n\in\Delta$ are the two simple roots which are swapped by $\theta$ (the rest are fixed). 
Thus, $P_S$ and ${}^\theta P_S$ are not conjugate in $\GSpin(V_{2n})$ if and only if $M_S\cong\GL_{k_1}(F)\times\cdots\times\GL_{k_r}(F)\times\GSpin(V_{0})$ with $k_r>1$. However, $P_S$ and ${}^\theta P_S$ are always conjugate in $\GPin(V_{2n})$ and so we need to choose a representative for the standard Levi subgroup. We do this following \cite{BJ01}. 

Fix a total order $>$ on $\Delta$. This induces a lexicographical ordering on the subsets of $\Delta.$ That is, letting $S_1,S_2\subseteq\Delta$, we say that $S_1 > S_2$ if, writing $S_1=\{\beta_1>\beta_2>\dots>\beta_r\}$ and $S_2=\{\gamma_1>\gamma_2>\dots>\gamma_s\}$, we have that there exists $1\leq i\leq\min(r,s)$ such that $\beta_j=\gamma_j$ for any $j\in\{1,\dots, i-1\}$ and $\beta_i>\gamma_i.$ By convention, we set $\emptyset$ to be minimal. We choose representatives for standard parabolic subgroups by considering maximal elements with respect to the lexicographical ordering. That is, we set
\[
X_\theta:=\{ \Gamma_F-\text{stable} \ S\subseteq \Delta \ | \ S \text{\ is maximal in \ } \{S,\theta(S)\}\}.
\]
Note that $S\in X_\theta$ or $\theta(S)\in X_\theta$. 

\begin{defn}
    We say that $M$ is a \emph{standard Levi subgroup} of $\GPin(V_{2n})$ if $M\cong \GL_{k_1}(F)\times\cdots\times\GL_{k_r}(F)\times\GPin(V_{2n_0})$ (here, we allow both $n_0=0$ and $n_0=1$) and $M^0$ is a standard Levi subgroup of $\GSpin(V_{2n})$ with $M^0=M_S$ for some $S\in X_\theta$.
    A parabolic subgroup $P=MU$ of $\GPin(V_{2n})$ is called a \emph{standard parabolic subgroup} if $M$ is a standard Levi subgroup of $\GPin(V_{2n})$ with $M^0=M_S$ for some $S\in X_\theta$ and $P^0=P_S$ where $P_S=M_SU$.
\end{defn}

The above observations show that any standard Levi subgroup $M$ of $\GPin(V_{2n})$ is uniquely isomorphic to $\GL_{k_1}(F)\times\cdots\times\GL_{k_r}(F)\times\GPin(V_{2n_0})$. Indeed, any standard Levi subgroup $M^0$ of $\GSpin(V_{2n})$ must satisfy $M^0=M_S$ for some $S$. Recall that $P_S$ and ${}^\theta P_S$ are not conjugate in $\GSpin(V_{2n})$ if and only if $M_S\cong\GL_{k_1}(F)\times\cdots\times\GL_{k_r}(F)\times\GSpin(V_{0})$ with $k_r>1$ (here, we use our implicit ordering of the general linear factors based on the roots of $M_S$). In this situation, we must choose a representative $M_S$ or $M_{\theta(S)}$ but this is handled by requiring that $S\in X_\theta$. We note that $M=M^0$ if and only if $n_0=0$.

For irreducible smooth $\pi_i$ of $\GL_{k_i}(F)$ and $\sigma$ of $\GPin(V_{2n_0})$, we let 
\[
\pi_1\times\cdots\times\pi_r\rtimes\sigma
\]
denote the normalized parabolic induction of $\pi_1\otimes\cdots\otimes\pi_r\otimes\sigma$, an irreducible representation of $M\cong \GL_{k_1}(F)\times\cdots\times\GL_{k_r}(F)\times\GPin(V_{2n_0})$ from the corresponding standard parabolic subgroup $P$ to $\GPin(V_{2n})$. The Langlands classification for $\GPin(V_{2n})$ takes the following form.

\begin{thm}[The Langlands classification for $\GPin(V_{2n})$]\label{thm Langlands Classification for GPin(2n)}
    Every irreducible smooth representation $\pi$ of $\GPin(V_{2n})$ is equivalent to a unique irreducible subrepresentation of a normalized parabolic induction of the form, called a standard module,
\[\Delta_{\rho_1}[x_1,y_1]\times\cdots\times\Delta_{\rho_r}[x_r,y_r]\rtimes|N|^x\pi_{temp},\]
where $\rho_i$ is an irreducible unitary supercuspidal representation of $\GL_{n_i}(F),$ $x_1+y_1\leq\cdots \leq  x_{r}+y_{r}<2x,$ $x\in\mathbb{R},$ $\pi_{temp}$ is an irreducible tempered representation of $\GPin(V_{2n_0})$ with $|N|^x\pi_{temp}(g):=|N(g)|^x\pi_{temp}(g)$ for $g\in \GPin(V_{2n_0})$, and  $P$ is a standard parabolic subgroup with Levi subgroup isomorphic to $\GL_{k_1}(F)\times\cdots\times\GL_{k_r}(F)\times \GPin(V_{2n_0})$. We note that $r=0$ is allowed.

In this situation, we write 
\[
\pi=L(\Delta_{\rho_1}[x_1,y_1],\dots,\Delta_{\rho_r}[x_r,y_r];|N|^x\pi_{temp})
\]
and call $(\Delta_{\rho_1}[x_1,y_1],\dots,\Delta_{\rho_r}[x_r,y_r];|N|^x\pi_{temp})$ the \emph{Langlands data}, or $L$-data, of $\pi.$
\end{thm}

\begin{proof}
Let $\pi\in\Irr(\GPin(V_{2n}))$. We restrict $\pi$ to its identity component $\GSpin(V_{2n})$ and distinguish two cases by Mackey theory.
\begin{enumerate}
    \item Assume that $\pi=\pi\otimes\mathrm{sign}$. Then $\pi|_{\GSpin(V_{2n})}=\pi'\oplus{}^\theta\pi'$ where $\pi'$ is an irreducible smooth representation, ${}^\theta\pi'(g):=\pi'(\theta(g))$ for any $g\in \GSpin(V_{2n})$, and $\pi'\neq {}^\theta\pi'$. Note that $\mathrm{Ind}_{\GSpin(V_{2n})}^{\GPin(V_{2n})}(\pi')=\mathrm{Ind}_{\GSpin(V_{2n})}^{\GPin(V_{2n})}({}^\theta\pi')=\pi.$ By Theorem \ref{thm Langlands Classification for GSpin(2n)}, write
    \[
    \pi'=L(\Delta_{\rho_1}[x_1,y_1],\dots,\Delta_{\rho_r}[x_r,y_r];|N|^x\pi_{temp}';P').
    \]
    
    First, we assume that ${}^\theta P'=P'.$ This implies that either $n_0>0$ or $k_r=1$ and $n_0=0$. Suppose first that $n_0>0.$ Then, $\pi'$ is the unique irreducible subrepresentation of 
    \[
    i_{P'}^{\GSpin(V_{2n})}\Delta_{\rho_1}[x_1,y_1]\otimes\cdots\otimes\Delta_{\rho_r}[x_r,y_r]\otimes|N|^x\pi_{temp}'
    \]
    where $x_1+y_1\leq\cdots \leq  x_{r}+y_{r}<2x.$ Since ${}^\theta P'=P'$, from Lemma \ref{lemma theta action on Langlands classification} we have that 
     \begin{align*}
    {}^\theta(&i_{P'}^{\GSpin(V_{2n})}\Delta_{\rho_1}[x_1,y_1]\otimes\cdots\otimes\Delta_{\rho_r}[x_r,y_r]\otimes|N|^x\pi_{temp}')\\
    &=i_{P'}^{\GSpin(V_{2n})}\Delta_{\rho_1}[x_1,y_1]\otimes\cdots\otimes\Delta_{\rho_r}[x_r,y_r]\otimes|N|^x({}^\theta\pi_{temp}'),
    \end{align*}
    which has ${}^\theta\pi'$ as its unique irreducible subrepresentation. Hence, we obtain that $\pi_{temp}'\neq {}^\theta\pi_{temp}'$. By Mackey theory, we obtain that $\pi_{temp}:=\mathrm{Ind}_{\GSpin(V_{2n_0})}^{\GPin(V_{2n_0})}\pi_{temp}'=\mathrm{Ind}_{\GSpin(V_{2n_0})}^{\GPin(V_{2n_0})}{}^\theta\pi_{temp}'$ is irreducible and tempered. Therefore, we obtain that $\pi$ is the unique irreducible subrepresentation of 
    \[
    i_{P}^{\GPin_{2n}(F)}\Delta_{\rho_1}[x_1,y_1]\otimes\cdots\otimes\Delta_{\rho_r}[x_r,y_r]\otimes|N|^x\pi_{temp},
    \]
    where $P$ is the standard parabolic subgroup of $\GPin(V_{2n})$ with $P^0=P'.$
    This proves the theorem in this subcase.
    
    The remaining subcase (for ${}^\theta P'=P'$) is the case that $k_r=1$ and $n_0=0.$ We have that $\pi'$ is the unique irreducible subrepresentation of 
    \[
    i_{P'}^{\GSpin(V_{2n})}\Delta_{\rho_1}[x_1,y_1]\otimes\cdots\otimes\Delta_{\rho_r}[x_r,x_r]\otimes|N|^x\pi_{temp}'
    \]
    where $x_1+y_1\leq\cdots \leq  x_{r-1}+y_{r-1}\leq\min\{2x_{r},4x-2x_{r}\}$ and $x_{r-1}+y_{r-1}<2x.$ From Lemma \ref{lemma theta action on Langlands classification}, we obtain
    \begin{align*}
    {}^\theta(&i_{P'}^{\GSpin(V_{2n})}\Delta_{\rho_1}[x_1,y_1]\otimes\cdots\otimes\Delta_{\rho_r}[x_r,x_r]\otimes|N|^x\pi_{temp}')\\
    &=i_{P'}^{\GSpin(V_{2n})}\Delta_{\rho_1}[x_1,y_1]\otimes\cdots\otimes\Delta_{\pi_{temp}'\rho_r^{-1}}[2x-x_r,2x-x_r]\otimes|N|^{x}\pi_{temp}'
    \end{align*}
    which has ${}^\theta\pi'$ as its unique irreducible subrepresentation. We proceed in two subcases based on whether $x_r\neq 2x-x_r$ or $x_r= 2x-x_r$.

    Suppose first that $x_r\neq 2x-x_r$. Let $b:=\min\{x_{r},2x-x_{r}\}=x-|x_r-x|<x$ and set $\rho':=\rho_r$ if $x_r<x$ and $\rho'=\pi_{temp}'\rho_r^{-1}$ otherwise.
    By Mackey theory and transitivity of parabolic induction (and that ${}^\theta\pi'\neq\pi'$), we obtain that $\pi$ is the unique irreducible subrepresentation of 
    \begin{align*}
    &i_{P'}^{\GPin(V_{2n})}\Delta_{\rho_1}[x_1,y_1]\otimes\cdots\otimes\Delta_{\rho'}[b,b]\otimes|N|^x\pi_{temp}'.
    \end{align*}
    Since $b<x$, we have completed the proof of the theorem in this subsubcase.

    Suppose next that $x_r= 2x-x_r$. Since ${}^\theta\pi'\neq\pi',$ we must have that $\pi_{temp}'\rho_r^{-1}\neq\rho_r$. In this case, we have that ${}^\theta(\rho_r\otimes\pi_{temp}')\neq\rho_r\otimes\pi_{temp}'$ and so
    \[
    \pi_{temp}:=\mathrm{Ind}_{\GSpin(V_{2})}^{\GPin(V_{2})}\rho_r\otimes\pi_{temp}'
    \]
    is an irreducible tempered representation. Therefore, we obtain that $\pi$ is the unique irreducible subrepresentation of 
    \[
    i_{P}^{\GPin(V_{2n})}\Delta_{\rho_1}[x_1,y_1]\otimes\cdots\otimes\Delta_{\rho_{r-1}}[x_{r-1},y_{r-1}]\otimes|N|^x\pi_{temp},
    \]
    where $P$ is the standard parabolic subgroup of $\GPin(V_{2n})$ with Levi subgroup isomorphic to $\GL_{k_1}(F)\times\cdots\times\GL_{k_{r-1}}(F)\times\GPin(V_2)$.
    This completes the proof of the theorem in this subsubcase and hence the proof of the theorem in the case that ${}^\theta P'=P'$.

    Suppose next that ${}^\theta P'\neq P'.$ Then we must have that $k_r>1$ and $n_0=0.$ 
    In this situation, we  have that $\pi'$ is the unique irreducible subrepresentation of 
    \[
    i_{P'}^{\GSpin(V_{2n})}\Delta_{\rho_1}[x_1,y_1]\otimes\cdots\otimes\Delta_{\rho_r}[x_r,y_r]\otimes|N|^x\pi_{temp}'
    \]
    where $x_1+y_1\leq\cdots \leq  x_r+y_r<2x.$ However, ${}^\theta P'$ is not conjugate to $P'$ in $\GSpin(V_{2n}).$
    From Lemma \ref{lemma theta action on Langlands classification}, we obtain
    \begin{align*}
    {}^\theta(&i_{P'}^{\GSpin(V_{2n})}\Delta_{\rho_1}[x_1,y_1]\otimes\cdots\otimes\Delta_{\rho_r}[x_r,y_r]\otimes|N|^x\pi_{temp}')\\
    &=i_{{}^\theta P'}^{\GSpin(V_{2n})}\Delta_{\rho_1}[x_1,y_1]\otimes\cdots\otimes\Delta_{\rho_r}[x_r,y_r]\otimes|N|^x\pi_{temp}'
    \end{align*}
    which has ${}^\theta\pi'$ as its unique irreducible subrepresentation. By Mackey theory and transitivity of parabolic induction, we obtain that $\pi$ is the unique irreducible subrepresentation of 
    \begin{align*}
    &i_{P'}^{\GPin(V_{2n})}\Delta_{\rho_1}[x_1,y_1]\otimes\cdots\otimes\Delta_{\rho_r}[x_r,y_r]\otimes|N|^x\pi_{temp}'\\
    &=i_{{}^\theta P'}^{\GPin(V_{2n})}\Delta_{\rho_1}[x_1,y_1]\otimes\cdots\otimes\Delta_{\rho_r}[x_r,y_r]\otimes|N|^x\pi_{temp}'.
    \end{align*}
    However, exactly one of $P'$ and ${}^\theta P'$ corresponds to a standard parabolic subgroup $P$ of $\GPin(V_{2n})$ as only one corresponds to an element of $X_\theta.$ Let $P$ denote the standard parabolic subgroup $\GPin(V_{2n})$ corresponding to either $P'$ or ${}^\theta P'$ (and note that $P=P^0\in \{P',{}^\theta P'\}$ since $n_0=0$). Then $\pi$ is the unique irreducible subrepresentation of 
    \begin{align*}
    &i_{P}^{\GPin(V_{2n})}\Delta_{\rho_1}[x_1,y_1]\otimes\cdots\otimes\Delta_{\rho_r}[x_r,y_r]\otimes|N|^x\pi_{temp}'
    \end{align*}
    which proves the claim in this subcase.
    
    \item Assume that $\pi\neq\pi\otimes\mathrm{sign}$. Then $\pi|_{\GSpin(V_{2n})}=\pi'$ is an irreducible smooth representation and $\pi'= {}^\theta\pi'$. By Theorem \ref{thm Langlands Classification for GSpin(2n)}, write
    \[
    \pi'=L(\Delta_{\rho_1}[x_1,y_1],\dots,\Delta_{\rho_r}[x_r,y_r];|N|^x\pi_{temp}';P').
    \]
    
Suppose first that $k_r\neq1$ or $n_0\neq 0$. Since $\pi'\cong{}^\theta\pi'$, Lemma \ref{lemma theta action on Langlands classification} and uniqueness of the Langlands classification imply that $n_0>0$ and $\pi_{temp}'={}^\theta\pi_{temp}'$.
    By Mackey theory, we obtain  
    \[
    \mathrm{Ind}_{\GSpin(V_{2n_0})}^{\GPin(V_{2n_0})}\pi_{temp}'=\sigma_{temp}\oplus\sigma_{temp}\otimes\mathrm{sign}
    \]
    for some irreducible smooth representation $\sigma_{temp}$. Let $P$ be the unique standard parabolic subgroup of $\GPin(V_{2n})$ with $P^0=P'.$ It follows that either $\pi$ is an irreducible subrepresentation of
    \[
    i_{P}^{\GPin(V_{2n})}\Delta_{\rho_1}[x_1,y_1]\otimes\cdots\otimes\Delta_{\rho_r}[x_r,y_r]\otimes|N|^x\sigma_{temp}
    \]
    or
    \[
    i_{P}^{\GPin(V_{2n})}\Delta_{\rho_1}[x_1,y_1]\otimes\cdots\otimes\Delta_{\rho_r}[x_r,y_r]\otimes|N|^x(\sigma_{temp}\otimes\mathrm{sign}),
    \]
     where $x_1+y_1\leq\cdots \leq  x_r+y_r<2x.$
    Letting $\pi_{temp}\in\{\sigma_{temp}, \sigma_{temp}\otimes\mathrm{sign}\}$ be such that $\pi$ is the unique irreducible subrepresentation of
    \[
    i_{P}^{\GPin(V_{2n})}\Delta_{\rho_1}[x_1,y_1]\otimes\cdots\otimes\Delta_{\rho_r}[x_r,y_r]\otimes|N|^x\pi_{temp},
    \]
    we have proven the theorem in this subcase.

    Finally, we suppose that $k_r=1$ and $n_0=0$. Since $\pi'={}^\theta\pi'$, we must have that $x_r=2x-x_r$, i.e., $x=x_r$ and $\pi_{temp}'\rho_r^{-1}=\rho_r$ by Lemma \ref{lemma theta action on Langlands classification} and uniqueness of the Langlands classification. 
    Since $k_r=1$ and $n_0=0$, we have that $\Delta_{\rho_r}[x_r,y_r]\otimes|N|^x\pi_{temp}'=|N|^x(\rho_r\otimes\pi_{temp}')$ where $\rho_r\otimes\pi_{temp}'$ is a tempered representation of $\GL_1(F)\times\GSpin_0(F)$. We obtain that 
    \[
    \mathrm{Ind}_{\GL_1(F)\times\GSpin(V_{0})}^{\GPin(V_{2})}\rho_r\otimes\pi_{temp}'=\sigma_{temp}\oplus\sigma_{temp}\otimes\mathrm{sign}.
    \]
    It follows that $\pi$ is the unique irreducible subrepresentation of either
    \[
    i_{P}^{\GPin(V_{2n})}\Delta_{\rho_1}[x_1,y_1]\otimes\cdots\otimes\Delta_{\rho_{r-1}}[x_{r-1},y_{r-1}]\otimes|N|^x\sigma_{temp}
    \]
    or
    \[
    i_{P}^{\GPin(V_{2n})}\Delta_{\rho_1}[x_1,y_1]\otimes\cdots\otimes\Delta_{\rho_{r-1}}[x_{r-1},y_{r-1}]\otimes|N|^x(\sigma_{temp}\otimes\mathrm{sign}),
    \]
    where $P$ is the standard parabolic subgroup of $\GPin(V_{2n})$ with Levi subgroup isomorphic to $\GL_{k_1}(F)\times\cdots\times\GL_{k_{r-1}}(F)\times \GPin(V_{2})$. This proves the theorem in this case and hence completes the proof in full generality. \qedhere
\end{enumerate}
\end{proof}

\begin{remark}\label{rmk compare Langlands classification BJ01}
    A Langlands classification for $\GPin(V_{2n})$ is also proved by Ban and Jantzen in \cite[Theorem 4.2]{BJ01}.  However, the Langlands classification of Ban and Jantzen is in terms of essentially tempered representations. In contrast, Theorem \ref{thm Langlands Classification for GPin(2n)} allows for essentially discrete representations on the $\GL_{k_i}(F)$ factors. These differences can be remedied by using that any tempered representation of $\GL_{k_i}(F)$ is an irreducible (normalized) parabolic induction of discrete representations. This also accounts for the differences in presentations regarding the twists.

    The Langlands classification of Ban and Jantzen also has a further condition on the twists in the setting of Theorem \ref{thm Langlands Classification for GPin(2n)} when $k_r=1$ and $n_0=0$. Specifically, Ban and Jantzen would assign a particular twist in this case to correspond to the standard module. This is also reflected in Theorem \ref{thm Langlands Classification for GPin(2n)} in the requirement that $x_r+y_r<2x$.

    In summary, Theorem \ref{thm Langlands Classification for GPin(2n)} and \cite[Theorem 4.2]{BJ01} are equivalent up to decomposing tempered representations of $\GL_{k_i}(F)$ in terms of discrete representations.
\end{remark}

\section{Compatibility of the Langlands classification and correspondence}\label{sec compatibility of LLC and Langlands classification}

In this section, we study the compatibility of the Langlands classification and correspondence for $\GSpin$. 

\subsection{Local Langlands correspondence for general linear groups}\label{subsec LLC for GL}
We begin by recalling the local Langlands correspondence for $\GL_k(F)$ which was proved by Harris and Taylor, Henniart, and Scholze (\cite{HT01, Hen00, Sch13}). For our purposes, it suffices to state it in a less precise form than we have for $\GSpin(V)$ and $\GPin(V)$.

\begin{thm}\label{thm LLC GL}
    There is a bijection
    \[
    LLC:\Irr(\GL_k(F))\rightarrow\Phi(\GL_k(F))
    \]
    which satisfies many properties (e.g., those of \cite[\S10]{Bor79}), some of which we record below. Given $\phi\in[\phi]\in\Phi(\GL_k(F))$, we fix $\pi_\phi\in[\pi_\phi]$ where $LLC([\pi_\phi])=[\phi].$
\end{thm}

Let $\phi\in[\phi]\in\Phi(\GL_k(F)).$ We consider its irreducible decomposition
\begin{equation}
    \phi=\bigoplus_{i=1}^r\phi_i,
\end{equation}
where $\phi_i=\varphi_i\otimes S_{a_i}.$ Here, $\varphi_i$ denotes an irreducible representation of $W_F,$ i.e., $\varphi_i:W_F\rightarrow\GL_{m_i}(\BC)$ where $m_i=\dim \varphi_i$, and $S_{a_i}$ denotes the unique $a_i$-dimensional irreducible representation of $\SL_2(\BC).$ The dimensions satisfy $k=\sum_{i=1}^r a_i m_i$.  
We further decompose $\varphi_i=|\cdot|^{x_i}\varphi_i^t$, where $\varphi_i^t$ is bounded and $x_i\in\R$.

The irreducible decomposition of $\phi$ provides a compatibility between the local Langlands correspondence (Theorem \ref{thm LLC GL}) and the Langlands classification (Theorem \ref{thm Langlands classification GLn}).

\begin{thm}[Compatibility of the Langlands classification and Langlands correspondence]\label{thm LLC and Langlands classification GL}
    Let $\phi\in[\phi]\in\Phi(\GL_k(F))$ with irreducible decomposition
    \[
    \phi=\bigoplus_{i=1}^r\phi_i=\bigoplus_{i=1}^r |\cdot|^{x_i}\varphi_i^t\otimes S_{a_i}.
    \]
    Suppose that $x_1\leq\cdots\leq x_r.$
    Then \[\pi_\phi=L\left(\Delta_{\rho_1}[\frac{a_1-1}{2}+x_1,\frac{1-a_1}{2}+x_1],\dots,\Delta_{\rho_r}[\frac{a_r-1}{2}+x_r,\frac{1-a_r}{2}+x_r]\right),\]
    where $\rho_i$ denotes the unitary supercuspidal representation of $\GL_{\dim \varphi_i^t}(F)$ corresponding to $\varphi_i^t\otimes S_1$ via the local Langlands correspondence.
\end{thm}

The above theorem is well-known and follows from \cite{HT01, Hen00, MW86,  Sch13, Zel80} (see also \cite[pp.70-71]{Art13}).
As an immediate consequence, twisting by quasicharacters of $\GL_k(F)$ sends L-packets to L-packets in the following manner. 

\begin{thm}[Compatibility of the Langlands correspondence and twists by quasi-characters]\label{thm GL LLC twists}
    Let $\pi\in[\pi]\in\Irr(\GL_k(F))$ and consider a smooth quasi-character $\chi:F^\times\rightarrow\mathbb{C}^\times.$ Then
    \[
    \{[\pi\otimes(\chi\circ\det)]\}=\Pi_{\phi_\pi\otimes\chi},
    \]
    where we identify $\chi$ with a character of $W_F$ via local class field theory.
\end{thm}

The above result will be used implicitly.

\subsection{Conjectural compatibility with the Langlands classification}\label{subsec embed Levi L groups}
We give a precise formulation of the compatibility of the (weak) local Langlands correspondence (Desiderata \ref{des:GSpin} or \ref{des:GSpin-odd}) with the Langlands classification given in Theorems \ref{thm Langlands Classification for GSpin(2n+1)} and \ref{thm Langlands Classification for GSpin(2n)}.

\begin{conj}\label{conj compatibility of LLC and Langlands classification}
    Let $\pi=L(\Delta_{\rho_1}[x_1,y_1],\dots,\Delta_{\rho_r}[x_r,y_r];|N|^x\pi_{temp}; P)$ be an irreducible representation of $\GSpin(V_n)$. See Theorems \ref{thm Langlands Classification for GSpin(2n+1)} and \ref{thm Langlands Classification for GSpin(2n)} for notation. Let \[M=\GL_{(x_1-y_1+1) n_1}\times\cdots\times \GL_{(x_r-y_r+1) n_r} \times \GSpin(V_{n_0})\] denote the Levi subgroup of $P$, where $n_i\in\mathbb{Z}_{\geq 1}$ is such that $\rho_i$ is an irreducible unitary supercuspidal representation of $\GL_{n_i}(F)$ and $\pi_{temp}$ is an irreducible tempered representation of $\GSpin(V_{n_0}).$ Let $\iota: {}^LM\hookrightarrow {}^L\GSpin(V_{n})$ denote the inclusion of $L$-groups.

    Suppose that we have a weak local Langlands correspondence (Desideratum \ref{des:GSpin}(1) or \ref{des:GSpin-odd}(1)) for $\GSpin(V_{n})(F)$ and its Levi subgroups.
    Then 
    \[
    [\iota\circ \phi_{\Delta_{\rho_1}[x_1,y_1]\otimes\cdots\otimes\Delta_{\rho_r}[x_r,y_r]\otimes|N|^x\pi_{temp}}]^\GL=\phi_\pi^\GL.
    \]
\end{conj}

The above discussion can also be rephrased for $\GPin(V_n).$ When $m$ is odd, this is immediate. When $m$ is even, the presentation becomes simpler as the outer conjugation issues disappear. 

\begin{conj}\label{conj compatibility of LLC and Langlands classification for GPin}
    Let $\pi=L(\Delta_{\rho_1}[x_1,y_1],\dots,\Delta_{\rho_r}[x_r,y_r];|N|^x\pi_{temp}; P)$ be an irreducible representation of $\GPin(V_{n})$. See Theorems \ref{thm Langlands Classification for GPin(2n+1)} or \ref{thm Langlands Classification for GPin(2n)} for notation. Let \[M=\GL_{(x_1-y_1+1) n_1}\times\cdots\times \GL_{(x_r-y_r+1) n_r} \times \GPin(V_{n_0})\] denote the Levi subgroup of $P$, where $n_i\in\mathbb{Z}_{\geq 1}$ is such that $\rho_i$ is an irreducible unitary supercuspidal representation of $\GL_{n_i}(F)$ and $\pi_{temp}$ is an irreducible tempered representation of $\GPin(V_{n_0}).$ Let $\iota: {}^LM^\circ\hookrightarrow {}^L\GSpin(V_{n})$ denote the inclusion of $L$-groups.

    Suppose that we have a local Langlands correspondence (i.e., assume the map in Theorems \ref{thm:LLCGPin}(a) or \ref{prop:odd-GPin-packets} is given) for $\GPin(V_{n})$ and its Levi subgroups.
    Then 
    \[
    [\iota\circ \phi_{\Delta_{\rho_1}[x_1,y_1]\otimes\cdots\otimes\Delta_{\rho_r}[x_r,y_r]\otimes|N|^x\pi_{temp}}]^\GL=\phi_\pi^\GL.
    \]
\end{conj}

The compatibility of the local Langlands correspondence and the Langlands classification for $\GPin$ is equivalent to the compatibility of the (weak) local Langlands correspondence and the Langlands classification for $\GSpin$.

\begin{lemma}\label{lemma equiv LLC and classification for GSpin and GPin}
    Conjectures \ref{conj compatibility of LLC and Langlands classification} and \ref{conj compatibility of LLC and Langlands classification for GPin} are equivalent.
\end{lemma}

\begin{proof}
     Let $V$ be a quadratic space of dimension $n$. If $n$ is odd, then the claim is immediate from Theorems \ref{thm Langlands Classification for GSpin(2n+1)} and \ref{thm Langlands Classification for GPin(2n+1)}. Suppose then that $n$ is even.
    In this case, the result is a straightforward consequence of Theorem \ref{thm:LLCGPin}(d), Lemma \ref{lemma theta action on Langlands classification}, and how the Langlands classification for a representation of $\GPin(V_n)$ relates with the representations occurring in the restriction to $\GSpin(V_n)$ (see the proof of Theorem \ref{thm Langlands Classification for GPin(2n)}).
\end{proof}

We explicate the inclusion $\iota: {}^LM\hookrightarrow {}^L\GSpin_{n}$ in the connected case next. The disconnected case is similar, except that there is no issue with outer conjugations. Recall that any Levi subgroup $M$ of $\GSpin(V_n)$ is isomorphic to $\GL_{k_1}(F)\times\cdots\times \GL_{k_r}(F) \times \GSpin(V_{n_0})$, where $n_0$ is a nonnegative integer of the same parity as $n$ and $n=n_0+2\sum_{i=1}^r k_i$. Thus we obtain that ${}^LM\cong \GL_{k_1}(\BC)\times\cdots\times \GL_{k_r}(\BC) \times {}^L\GSpin(V_{n_0})$. 

If $m$ is odd, then ${}^L\GSpin(V_{n})=\GSp_{n-1}(\BC)\times W_F$ and $\iota$ is the inflation of the inclusion of the standard Levi subgroup $\GL_{k_1}(\BC)\times\cdots\times \GL_{k_r}(\BC)\times \GSp_{n_0-1}(\BC)\cong M^\vee(\BC)\subseteq \GSp_{n-1}(\BC).$

If $n$ is even and $\GSpin(V_n)$ is split, then ${}^L\GSpin_{n}=\GSO_{n}(\BC)\times W_F$ and $\iota$ is the inflation of the inclusion of the standard Levi subgroup $\GL_{k_1}(\BC)\times\cdots\times \GL_{k_r}(\BC)\times \GSO_{n_0}(\BC)\cong M^\vee(\BC)\subseteq \GSO_{n}(\BC).$ Recall that if $n_0=0$ and $k_r>1$, then there exists another standard Levi subgroup $M'$ of $\GSpin(V_{n})(F)$ such that $M'\cong M.$ In this case, we have that $(M')^\vee(\BC)$ is another standard Levi subgroup of $\GSO_{n}(\BC)$ such that $(M')^\vee(\BC)\cong M^\vee(\BC)$.

If $n$ is even and $\GSpin(V_n)$ splits over a quadratic extension $E$ of $F$, then the action of $W_F$ on $\GSpin(V_n)^\vee(\BC)=\GSO_{n}(\BC)$ factors through $\mathrm{Gal}(E/F)$. Identifying the nontrivial element $\sigma\in \mathrm{Gal}(E/F)$ with $h\in\GO_n(\BC)$ (see \S\ref{ss:parameter-notation}), we may replace
${}^L\GSpin(V_{n})$ with $\GO_{n}(\BC)$. We obtain $\iota$ via the inclusion of the standard Levi subgroup ${}^LM\cong \GL_{k_1}(\BC)\times\cdots\times \GL_{k_r}(\BC)\times \GO_{n_0}(\BC)\subseteq \GO_{n}(\BC).$

We make the above description even more explicit. Assume that $n$ is even and $\GSpin(V_n)$ is split (over $F$). Then we consider the isomorphism $l:\GL_{k_1}(\BC)\times\cdots\times \GL_{k_r}(\BC)\times \GSO_{n_0}(\BC)\rightarrow M^\vee(\BC)$ which is defined as follows. Let $(g_1,\dots, g_r,h)\in \GL_{k_1}(\BC)\times\cdots\times \GL_{k_r}(\BC)\times \GSO_{n_0}(\BC)$. If $n_0\neq 0,$ We set
\[
l(g_1,\dots, g_r,h):=\mathrm{diag}(g_1,\dots,g_r,h, \lambda(h)g_r^*,\dots, \lambda(h)g_1^*)\in M^\vee(\BC),
\]
where $\lambda(h)$ denotes the similitude of $h$ and $g_i^*=J_{k_i}\,{}^t g_i^{-1}J_{k_i}$; thus $g_i^*$ is a $k_i\times k_i$ matrix. 
Here $J_{k_i}$ is the $k_i\times k_i$ antidiagonal matrix with all antidiagonal entries equal to $1$. We also consider $\GSO_{2n}(\BC)$ as defined via this form. If $n_0=0,$ then $\GSO_{n_0}(\BC)=\GL_1(\BC)$ and we set \[l(g_1,\dots, g_r,h):=\mathrm{diag}(g_1,\dots,g_r, hg_r^*,\dots, hg_1^*)\in M^\vee(\BC).\] In either situation, since we assumed that $\GSpin(V_n)$ is split we have that $l$ induces the inclusion $\iota$.

\subsection{Verification in low ranks}
In this section, we verify Conjecture \ref{conj compatibility of LLC and Langlands classification} for the split groups $\GSpin_{2n}(F)$ with $n\leq 3$, where local Langlands correspondence has been established. These low rank local Langlands correspondences are established by using accidental isomorphisms. In order to also make use of these isomorphisms, we give the following lemma which is probably somewhere in the literature. For $\GL_k$ and $\SL_k$, its analogue can be found in \cite[Lemma 1.1]{Tad92}.

\begin{lemma}\label{lemma res and ind commute}
    Let $G'\leq G$ be connected reductive groups defined over $F$ such that $G_{der}=G_{der}',$ $G$ is split with a maximal torus $T$ such that $T\cap G'$ is connected. Let $P=MN$ be a parabolic subgroup of $G$ and $P'=P\cap G'$ and $M'=M\cap G'.$ Then the following diagram commutes.
    \begin{center}
    \begin{tikzcd}
    \mathrm{Rep}(M) \ar[r,"i_P^G"] \ar[d, "\mathrm{res}_{M'}^M"] & \mathrm{Rep}(G) \ar[d, "\mathrm{res}_{G'}^G"] \\
    \mathrm{Rep}(M') \ar[r,"i_{P'}^{G'}"] & \mathrm{Rep}(G')
    \end{tikzcd}
    \end{center}
\end{lemma}

\begin{proof}

    Let $\delta_P$ and $\delta_{P'}$ denote the modulus characters of $P$ and $P'$, respectively. Since $N\subseteq P_{der}\subseteq G_{der}=G'_{der}\subseteq G'$, we have that the unipotent radical of $P'$ is $N'=N\cap G'=N.$ Let $\mathfrak{n}$ denote the Lie algebra of $N=N'.$ Then $\delta_P(mn)=|\det(\mathrm{Ad}(m))|$ for any $m\in M, n\in N$ and similarly for $\delta_{P'}$. Regarding $\delta_P$ and $\delta_{P'}$ as representations of $M$ and $M'$ respectively, we obtain that \[\mathrm{res}^{M}_{M'}\delta_P=\delta_{P'}\]  since $N=N'$.

    Fix $\pi\in\mathrm{Rep}(M)$. We will show that $\mathrm{res}_{G'}^G(i_P^G\pi) \cong i_{P'}^{G'}(\mathrm{res}_{M'}^M(\pi))$. Without loss of generality, assume that $T\subseteq M$ is a split maximal torus and set $T'=T\cap G'.$ Since $G_{der}\subseteq G'$, $G/G'$ is a split torus and we have a short exact sequence
    \[
    1\rightarrow T'\rightarrow T\rightarrow G/G'\rightarrow1.
    \]
    Since $T'$ is connected by assumption, and so $T'$ is a split connected torus, we have $H^1(F,T')=1$. Thus we obtain that
    \[
    G=TG'=PG'.
    \]
    In particular, there is exactly one double coset in $P\backslash G/G'.$ From Mackey theory, we obtain
    \[
    \mathrm{res}_{G'}^G(i_P^G\pi) \cong i_{P'}^{G'}(\mathrm{res}_{M'}^M(\pi))
    \]
    which completes the proof of the lemma. \qedhere
\end{proof}

Next we recall the local Langlands correspondence established for these groups by Asgari and Choiy (\cite{AC17}). We begin by recalling several isomorphisms (\cite[Equations (2.19) and (2.20)]{AC17})
\begin{align*}
    \GSpin_0(F)&\cong\GL_1(F), \\
    \GSpin_2(F)&\cong\GL_1(F)\times\GL_1(F), \\
    \GSpin_4(F)&\cong\{(g_1,g_2)\in\GL_2(F)\times\GL_2(F) \ | \ \det(g_1)=\det(g_2)\}, \\
    \GSpin_6(F)&\cong\{(g_1,g_2)\in\GL_1(F)\times\GL_4(F) \ | \ g_1^2=\det(g_2)\}.
\end{align*}

The local Langlands correspondence for $\GSpin_0(F)$ and $\GSpin_2(F)$ follows from the local Langlands correspondence of $\GL_1(F)$, i.e., local class field theory. This also proves Conjecture \ref{conj compatibility of LLC and Langlands classification} in these cases. We recall the local Langlands correspondence for $\GSpin_4(F)$ now.

\begin{thm}[The local Langlands correspondence for $\GSpin_4(F)$; Asgari-Choiy {\cite[Theorem 5.1]{AC17}}]\label{thm LLC GSpin(4)}
    Let $\pi\in\Irr(\GSpin_4(F))$. Then there exists $\tilde{\pi}\in\Irr(\GL_2(F)\times\GL_2(F))$, called a lift, such that 
    \[
    \pi\hookrightarrow\mathrm{Res}_{\GSpin_4(F)}^{\GL_2(F)\times\GL_2(F)}\tilde{\pi}.
    \]
    Moreover, for any other such lift $\tilde{\pi}'$, we have $\tilde{\pi}'=\tilde{\pi}\otimes\chi$ for some quasi-character $\chi$ on 
    \[
    (\GL_2(F)\times\GL_2(F))/\GSpin_4(F)\cong \GL_1(F).
    \]

    Let $\phi_{\tilde{\pi}}$ denote the $L$-parameter of $\tilde{\pi}$ and set $\phi_\pi:=P_4\circ\phi_{\tilde{\pi}}$ where \[P_4:\GL_2(\mathbb{C})\times\GL_2(\mathbb{C})\rightarrow\mathrm{GSO}_4(\mathbb{C})\cong(\GL_2(\mathbb{C})\times\GL_2(\mathbb{C}))/\{(zI_2,z^{-1}I_2) \ | \ z\in\GL_1(\mathbb{C})\}.\]
    Then the map $LLC:\Irr(\GSpin_4(F))\rightarrow\Phi(\GSpin_4(F))$ given by $\pi\mapsto\phi_\pi$ is well-defined, i.e., independent of choice of lift. Moreover, there is a bijection between $\Pi_\phi:=LLC^{-1}(\phi)$ and $\mathrm{Irr}( \mathcal A_\phi^+)$.
\end{thm}

The composition of $P_4$ with the inclusion $\GSO_4(\mathbb{C})\rightarrow\GL_4(\BC)\times\GL_1(\BC)$ is given in the following lemma.

\begin{lemma}[{\cite[Lemma 5.0.3]{HL23}}]\label{lemma GL(2)xGL(2) to GL(4)xGL(1)}
    Let $(A,B)\in\GL_2(\BC)\times\GL_2(\BC)$ and write
    \[
     B= \begin{pmatrix}
        a & b \\ c & d
    \end{pmatrix}.
    \]
    The image of $(A,B)$ under the composition of $P_4$ and the inclusion $\GSO_4(\mathbb{C})\rightarrow\GL_4(\BC)\times\GL_1(\BC)$ is 
    \[
    \left(\begin{pmatrix}
        A & \\
        & \det(A)A^*
    \end{pmatrix}\cdot\begin{pmatrix}
        a & & -b & \\
        & a & & b \\
        -c & & d & \\
        & c & & d
    \end{pmatrix}, \det(A)\det(B) \right).
    \]
\end{lemma}

Next we recall the case of $\GSpin_6(F).$

\begin{thm}[The local Langlands correspondence for $\GSpin_6(F)$; Asgari-Choiy {\cite[Theorem 6.1]{AC17}}]\label{thm LLC GSpin(6)}
    Let $\pi\in\Irr(\GSpin_6(F))$. Then there exists $\tilde{\pi}\in\Irr(\GL_4(F)\times\GL_1(F))$, called a lift, such that 
    \[
    \pi\hookrightarrow\mathrm{Res}_{\GSpin_6(F)}^{\GL_4(F)\times\GL_1(F)}\tilde{\pi}.
    \]
    Moreover, for any other such lift $\tilde{\pi}'$, we have $\tilde{\pi}'=\tilde{\pi}\otimes\chi$ for some quasi-character $\chi$ on 
    \[
    (\GL_4(F)\times\GL_1(F))/\GSpin_6(F)\cong \GL_1(F).
    \]

    Let $\phi_{\tilde{\pi}}$ denote the $L$-parameter of $\tilde{\pi}$ and set $\phi_\pi:=P_6\circ\phi_{\tilde{\pi}}$ where \[P_6:\GL_4(\mathbb{C})\times\GL_1(\mathbb{C})\rightarrow\mathrm{GSO}_6(\mathbb{C})\cong(\GL_4(\mathbb{C})\times\GL_1(\mathbb{C}))/\{(zI_4,z^{-2}) \ | \ z\in\GL_1(\mathbb{C})\}.\]
    Then the map $LLC:\Irr(\GSpin_6(F))\rightarrow\Phi(\GSpin_6(F))$ given by $\pi\mapsto\phi_\pi$ is well-defined, i.e., independent of choice of lift. Moreover, there is a bijection between $\Pi_\phi:=LLC^{-1}(\phi)$ and $\mathrm{Irr}(\mathcal A_\phi^+)$.
\end{thm}

We establish an analogue of Lemma \ref{lemma GL(2)xGL(2) to GL(4)xGL(1)}.

\begin{lemma}\label{lemma GSO(6) to GL(6)}
    Let $(A,z)\in\GL_4(\BC)\times\GL_1(\BC)$.
    The image of $(A,z)$ under the composition of  $P_6$ with the inclusion $\GSO_6(\mathbb{C})\rightarrow\GL_6(\BC)\times\GL_1(\BC)$ is 
    \[
    \left(z\bigwedge\nolimits^2(A), z^2\det(A) \right),
    \]
    where $\bigwedge^2$ denotes the exterior square.
\end{lemma}

\begin{proof}
    Consider the basis of $\bigwedge^2\mathbb{C}^4$ given by 
    \[\{f_1=e_1\wedge e_2, f_2=e_1 \wedge e_3, f_3=e_1\wedge e_4, f_4=e_2\wedge e_3, f_5=-e_2 \wedge e_4, f_6=e_3 \wedge e_4\},\] 
    where $e_i$ denotes the standard basis of $\mathbb{C}^4$. Then \[f_1\wedge f_6= f_2 \wedge f_5 = f_3\wedge f_4=f_4\wedge f_3= f_5 \wedge f_2 = f_6\wedge f_1=e_1\wedge e_2\wedge e_3 \wedge e_4\] and all of the other wedge products are 0. That is, the Gram matrix in this basis for the wedge product $B:\bigwedge^2\mathbb{C}^4\times \bigwedge^2\mathbb{C}^4\rightarrow\bigwedge^4\mathbb{C}^4\cong\mathbb{C}$ is $J_6$. 
    
    Let $(A,z)\in \GL_4(\BC)\times\GL_1(\BC)$ and let $f(A,z)= z\bigwedge^2(A)$. We show that $f(A,z)\in\mathrm{GSO_6}(\BC)$. Indeed, for $A\in\GL_4(\BC)$ and $x,y\in\bigwedge^2\mathbb{C}^4$, we have
    \[
    B(\bigwedge\nolimits^2(A)x,\bigwedge\nolimits^2(A)y)=(\bigwedge\nolimits^2(A)x)\wedge(\bigwedge\nolimits^2(A)y)=\bigwedge\nolimits^4(A) (x\wedge y)=\det(A)B(x,y).
    \]
    Thus $\bigwedge\nolimits^2(A)\in \GSO_6(\BC)$ with similitude $\det(A)$. It follows that $f(A,z)\in \GSO_6(\BC)$ with similitude $z^2\det(A)$ from which the lemma follows directly.
\end{proof}

We remark the some of Desideratum \ref{des:GSpin} is known for the local Langlands correspondences of $\GSpin_4(F)$ and $\GSpin_6(F)$ defined by Asgari and Choiy.

\begin{prop}\label{prop:low- rank LLC GSpin} For $\GSpin_4(F)$ and $\GSpin_6(F)$, the local Langlands correspondence of Asgari and Choiy has finite $L$-packets, respects central characters, temperedness, square-integrability modulo center, and genericity. 
\end{prop}
\begin{proof} 
The $L$-packets are finite by Theorems \ref{thm LLC GSpin(4)} and \ref{thm LLC GSpin(6)} (as they are in bijection with the finite sets $\Irr(\mathcal{A}_\phi^+)$). 
In dimension four the scalar inclusion is $t\mapsto(tI_2,tI_2)$, so the
scalar central character is $\omega_{\tau_1}\omega_{\tau_2}$ for a lift
$\tau_1\boxtimes\tau_2$. In dimension six the scalar inclusion is
$t\mapsto(tI_4,t^2)$, so the character is $\chi^2\omega_\tau$ for a lift
$\tau\boxtimes\chi$. We note that these agree with the similitude characters of the
parameters computed in
Lemmas~\ref{lemma GL(2)xGL(2) to GL(4)xGL(1)}
and~\ref{lemma GSO(6) to GL(6)}, since $\det\phi_\tau$ corresponds to
$\omega_\tau$ under the local Langlands correspondence for general linear
groups \cite{HT01,Hen00}.
  For temperedness and essential square-integrability see \cite[Propositions~5.12 and 6.8]{AC17}. The genericity criterion is \cite[Corollary~3.4]{AC24}.
\end{proof}

We show that the local Langlands correspondence for $\GSpin_4(F)$ is compatible with the Langlands classification (Theorem \ref{thm Langlands Classification for GSpin(2n)}).

\begin{thm}\label{thm LLC and Langlands classification GSpin(4)}
    Suppose that $\pi\in\Irr(\GSpin_4(F))$ is the unique irreducible subrepresentation of 
    \[
    i_P^{\GSpin_{4}(F)}(\Delta_{\rho_1}[x_1,y_1]\otimes\cdots\otimes\Delta_{\rho_r}[x_r,y_r]\otimes|N|^x\pi_{temp}),\]
where $P$ is a standard parabolic subgroup with Levi subgroup $M$ isomorphic to $\GL_{k_1}(F)\times\cdots\times\GL_{k_r}(F)\times \GSpin_{2n_0}(F)$, where $k_i=(x_i-y_i+1)n_i$ and $n_0+\sum_{i=1}^r k_i=2$,
$\rho_i$ is an irreducible unitary supercuspidal representation of $\GL_{n_i}(F),$ $x_i,x\in\mathbb{R}$ with $x_1+y_1\leq\cdots \leq  x_{r}+y_{r}$ and if $k_r\neq 1$ or $n_0\neq 0$ then $x_r+y_r< 2x$ while if $k_r=1$ and $n_0=0$ then $x_{r-1}+y_{r-1}\leq\min\{2x_{r},4x-2x_{r}\}$ and $x_{r-1}+y_{r-1}<2x$,
and  $\pi_{temp}$ is an irreducible tempered representation of $\GSpin_{2n_0}(F)$ with $|N|^x\pi_{temp}(g):=|N(g)|^x\pi_{temp}(g)$ for $g\in \GSpin_{2n_0}(F)$. Then
\[[\iota\circ \phi_{\Delta_{\rho_1}[x_1,y_1]\otimes\cdots\otimes\Delta_{\rho_r}[x_r,y_r]\otimes|N|^x\pi_{temp}}]^\GL=\phi_\pi^\GL,\]
where $\iota:{}^LM\hookrightarrow{}^L\GSpin_4$ is as described in \S\ref{subsec embed Levi L groups}.
\end{thm}

\begin{proof}
For brevity, we let $G=\{(g_1,g_2)\in\GL_2(F)\times\GL_2(F) \ | \ \det(g_1)=\det(g_2)\}\cong \GSpin_4(F).$
    We proceed in cases based on the form of the Levi subgroup $M$ involved in the induction. First suppose that $M=\GSpin_4(F).$ Then $\pi$ is essentially tempered and the result follows immediately from Theorem \ref{thm LLC GSpin(4)}. Consequently, we shall assume hereinafter that $n_0=0.$

    Consider $\GL_2(F)\times\GSpin_0(F)\cong\GL_2(F)\times\GL_1(F).$ 
    We fix an embedding given by
    \[
    (g,z)\mapsto(zg,\mathrm{diag}(z\det g, z))\in G,
    \]
    where $(g,z)\in \GL_2(F)\times\GL_1(F)$. Restricting to the torus, we have
    \[
    (t_1,t_2,z)\mapsto (\mathrm{diag}(zt_1, zt_2),\mathrm{diag}(zt_1t_2, z))
    \]
    and so the simple roots correspond to $e_1-e_2$ and $e_1+e_2$ (recall the root datum stated before Lemma \ref{lemma description of N for GSpin even}). We have that $N(g,z)=z^2\det g$ for $(g,z)\in \GL_2(F)\times\GL_1(F)$.

    Recall that $n_0=0$. For brevity we let $\mu=|N|^x\pi_{temp}$ (note that $\pi_{temp}$ is a unitary character of $\GL_1(F)$) and $\omega=\prod_{i=1}^{r}\det(\phi_{\Delta_{\rho_i}[x_i,y_i]}).$
    We must show that \[\phi_\pi^\GL=(\oplus_{i=1}^r\phi_{\Delta_{\rho_i}[x_i,y_i]})\oplus\mu(\oplus_{i=1}^r\phi_{\Delta_{\rho_i}[x_i,y_i]})^\vee,\]
    where, by abuse of notation, $\mu$ denotes the corresponding character of $W_F$ (extended trivially to $\SL_2(\mathbb{C})$) via local class field theory.

    Now, by assumption
    we have that $\pi$ is the unique irreducible subrepresentation of
    \[
    I:=i_P^{\GSpin_4(F)}(\Delta_{\rho_1}[x_1,y_1]\otimes \Delta_{\rho_r}[x_r,y_r]\otimes \mu),
    \]
    where if $r=1$ it is implicitly understood that there is only one segment representation. Recalling that our convention for general linear groups is to write $\times$ for normalized parabolic induction, 
    consider the representation of $\GL_2(F)\times\GL_2(F)$ given by
    \[
    I':=(\Delta_{\rho_1}[x_1,y_1]\times \Delta_{\rho_r}[x_r,y_r])\boxtimes(1\times\mu\omega^{-1}).
    \]
    We claim that the restriction of $I'$ to $G$ is $I$.

    Indeed, this follows from the following two observations. First, it is straightforward to check that the restriction of the inducing representation $(\Delta_{\rho_1}[x_1,y_1]\otimes \Delta_{\rho_r}[x_r,y_r])\boxtimes(1\otimes\mu\omega^{-1})$ to $M$ is $\Delta_{\rho_1}[x_1,y_1]\otimes \Delta_{\rho_r}[x_r,y_r]\otimes \mu.$ Second, we have that
    \[
    P'G=\GL_2(F)\times\GL_2(F),
    \]
    where $P'$ denotes the inducing standard parabolic subgroup of $(\Delta_{\rho_1}[x_1,y_1]\times \Delta_{\rho_r}[x_r,y_r])\boxtimes(1\times\mu\omega^{-1}).$ This follows from the observation that given $(g_1,g_2)\in \GL_2(F)\times\GL_2(F)$, we have
    \[
    (g_1,g_2)=(\mathrm{diag}(\frac{\det g_1}{\det g_2}, 1), I_2)[(\mathrm{diag}(\frac{\det g_1}{\det g_2}, 1), I_2)^{-1}(g_1,g_2)]
    \]
    and $(\mathrm{diag}(\frac{\det g_1}{\det g_2}, 1), I_2)\in P'$ and 
    \[
    (\mathrm{diag}(\frac{\det g_1}{\det g_2}, 1), I_2)^{-1}(g_1,g_2)\in G.
    \]
    From these two observations
    and Lemma \ref{lemma res and ind commute}, we have that the restriction of $I'$ to $G$ is $I.$

    Next we show that $I'$ is a standard module. By assumption we have that $x_1+y_1\leq x_r+y_r.$ We must verify that on the second $\GL_2(F)$-factor the exponents are in a nondecreasing order, i.e., $ 0 \leq 4x-\sum_{i=1}^rk_i(x_i+y_i)$. If $r=1$, then $k_1=2$ and $x_1+y_1<2x$ and so  $0\leq 4x-2(x_1+y_1)$.
    If $r=2,$ then $x_1+y_1+x_2+y_2\leq 4x$ and so $0\leq 4x-\sum_{i=1}^2k_i(x_i+y_i)$. In both cases, we have verified that $I'$ is a standard module.

    Therefore, by Theorem \ref{thm Langlands classification GLn}, there exists a unique irreducible subrepresentation $\pi'$ of $I'$. Since the restriction of $I'$ to $G$ is $I$, we have that the restriction of $\pi'$ to $G$ is a subrepresentation of $I.$ Since $\pi$ is the unique irreducible subrepresentation of $I$, we have that $\pi$ is an irreducible subrepresentation of the restriction of $\pi'$ to $G.$

    Consequently, by Theorem \ref{thm LLC GSpin(4)}, we have that $\phi_\pi=P_4\circ\phi_{\pi'}$. We have that 
    \[
    \phi_{\pi'}=(\oplus_{i=1}^r\phi_{\Delta_{\rho_i}[x_i,y_i]})\boxtimes(1\oplus\mu\omega^{-1}).
    \]
    From Lemma \ref{lemma GL(2)xGL(2) to GL(4)xGL(1)}, we obtain 
    \[
    \phi_\pi^\GL=(\oplus_{i=1}^r\phi_{\Delta_{\rho_i}[x_i,y_i]})\oplus\mu\omega^{-1}(\oplus_{i=1}^r\phi_{\Delta_{\rho_i}[x_i,y_i]}).
    \]
    However, since $\dim(\oplus_{i=1}^r\phi_{\Delta_{\rho_i}[x_i,y_i]})=2$, we have $\omega^{-1}(\oplus_{i=1}^r\phi_{\Delta_{\rho_i}[x_i,y_i]})=(\oplus_{i=1}^r\phi_{\Delta_{\rho_i}[x_i,y_i]})^\vee$ and so
    \[
    \phi_\pi^\GL=(\oplus_{i=1}^r\phi_{\Delta_{\rho_i}[x_i,y_i]})\oplus\mu(\oplus_{i=1}^r\phi_{\Delta_{\rho_i}[x_i,y_i]})^\vee. 
    \]

    Finally, we note that we fixed an embedding of $M\cong\GL_2(F)\times\GSpin_0(F)\cong\GL_2(F)\times\GL_1(F)$ into $G=\{(g_1,g_2)\in\GL_2(F)\times\GL_2(F) \ | \ \det(g_1)=\det(g_2)\}\cong \GSpin_4(F).$ There is another standard parabolic subgroup with Levi subgroup isomorphic to $M$. It is obtained by exchanging the $\GL_2(F)$ factors. That is, we consider the embedding given by
    \[
    (g,z)\mapsto(\mathrm{diag}(z\det g, z),zg)\in G,
    \]
    where $(g,z)\in \GL_2(F)\times\GL_1(F)$. It is straightforward to verify that the above argument still holds for this embedding with the appropriate modifications. Consequently, we still obtain that $\phi_\pi^\GL=(\oplus_{i=1}^r\phi_{\Delta_{\rho_i}[x_i,y_i]})\oplus\mu(\oplus_{i=1}^r\phi_{\Delta_{\rho_i}[x_i,y_i]})^\vee$ which completes the proof of the theorem. \qedhere
\end{proof}

Next we show the compatibility of the Langlands classification with the local Langlands correspondence for $\GSpin_6(F)$.

\begin{thm}\label{thm LLC and Langlands classification GSpin(6)}
  Suppose that $\pi\in\Irr(\GSpin_6(F))$ is the unique irreducible subrepresentation of 
    \[
    i_P^{\GSpin_{6}(F)}(\Delta_{\rho_1}[x_1,y_1]\otimes\cdots\otimes\Delta_{\rho_r}[x_r,y_r]\otimes|N|^x\pi_{temp}),\]
where $P$ is a standard parabolic subgroup with Levi subgroup $M$ isomorphic to $\GL_{k_1}(F)\times\cdots\times\GL_{k_r}(F)\times \GSpin_{2n_0}(F)$, where $k_i=(x_i-y_i+1)n_i$ and $n_0+\sum_{i=1}^r k_i=3$,
$\rho_i$ is an irreducible unitary supercuspidal representation of $\GL_{n_i}(F),$ $x_i,x\in\mathbb{R}$ with $x_1+y_1\leq\cdots \leq  x_{r}+y_{r}$ and if $k_r\neq 1$ or $n_0\neq 0$ then $x_r+y_r< 2x$ while if $k_r=1$ and $n_0=0$ then $x_{r-1}+y_{r-1}\leq\min\{2x_{r},4x-2x_{r}\}$ and $x_{r-1}+y_{r-1}<2x$,
and  $\pi_{temp}$ is an irreducible tempered representation of $\GSpin_{2n_0}(F)$ with $|N|^x\pi_{temp}(g):=|N(g)|^x\pi_{temp}(g)$ for $g\in \GSpin_{2n_0}(F)$. Then
\[[\iota\circ \phi_{\Delta_{\rho_1}[x_1,y_1]\otimes\cdots\otimes\Delta_{\rho_r}[x_r,y_r]\otimes|N|^x\pi_{temp}}]^\GL=\phi_\pi^\GL,\]
where $\iota:{}^LM\hookrightarrow{}^L\GSpin_6$ is as described in \S\ref{subsec embed Levi L groups}.
\end{thm}

\begin{proof}
For brevity, we write $G:=\{(g_1,g_2)\in\GL_1(F)\times\GL_4(F) \ | \ g_1^2=\det(g_2)\}\cong \GSpin_6(F).$ Under this identification, the norm map is $N(g_1,g_2)=g_1$ for $(g_1,g_2)\in\GL_1(F)\times\GL_4(F).$ An element in the maximal split torus of $\GSpin_6(F)$, say $(t_1,t_2,t_3,z)\in\GL_1(F)^4$ gets identified with
\[
(z^2t_1t_2t_3,\mathrm{diag}(zt_1t_2t_3,zt_1,zt_2,zt_3))\in G
\]
and the simple roots $\alpha_1=e_1-e_2$, $\alpha_2=e_2-e_3,$ and $\alpha_3=e_2+e_3$ become the second, third, and first of the usual simple roots of $\GL_4(F)$, respectively.

We begin with the case that $n_0=0$ and so $\sum_{i=1}^rk_i=3.$ We realize the Levi subgroup via
\[
(h_1,\dots,h_r,z)\mapsto(z^2\det(h),\mathrm{diag}(z\det(h),zh_1,\dots,zh_r)),
\]
where $(h,z)=((h_1,\dots,h_r),z)\in(\GL_{k_1}(F)\times\cdots\times\GL_{k_r}(F))\times\GL_1(F).$ By assumption, we have that $\pi$ is the unique irreducible subrepresentation of
    \[
    I:=i_P^{\GSpin_{6}(F)}(\Delta_{\rho_1}[x_1,y_1]\otimes\cdots\otimes\Delta_{\rho_r}[x_r,y_r]\otimes|N|^x\pi_{temp}).\]
    For brevity we let $\mu=|N|^x\pi_{temp}$ (note that $\pi_{temp}$ is a unitary character of $\GL_1(F)$) and $\omega=\prod_{i=1}^{r}\det(\phi_{\Delta_{\rho_i}[x_i,y_i]}).$ Recalling that our convention for general linear groups is to write $\times$ for normalized parabolic induction, 
    consider the representation of $\GL_1(F)\times\GL_4(F)$ given by
    \[
    I':=\mu\omega^{-1}\boxtimes(\omega\mu^{-1}\times \Delta_{\rho_1}[x_1,y_1]\times\cdots\times\Delta_{\rho_r}[x_r,y_r]).
    \]
Let $M$ denote the Levi subgroup of $P$.
Similar to the proof of Theorem \ref{thm LLC and Langlands classification GSpin(4)}, 
from Lemma \ref{lemma res and ind commute}, we obtain that the restriction of $I'$ to $G$ is $I$.

Next we show that $I'$ is a standard module for $\GL_1(F)\times\GL_4(F)$. Since $x_i+y_i\leq x_{i+1}+y_{i+1}$ by assumption, it suffices to check that $x_0:=\sum_{}k_i\frac{x_i+y_i}{2}-2x\leq\frac{x_1+y_1}{2}$. Indeed, $x_0$ is the exponent of $\omega\mu^{-1}$. We verify this in cases based on the Levi subgroup $M$. In the first case, $k_1=k_r=3$ and so $x_0=3\frac{x_1+y_1}{2}-2x.$ In this case, we have $x_1+y_1<2x$ and so $x_0<\frac{x_1+y_1}{2}$. 
If $k_1=1$ and $k_2=k_r=2$, then $x_0=\frac{x_1+y_1}{2}+x_2+y_2-2x.$ In this case, $\frac{x_1+y_1}{2}\leq \frac{x_2+y_2}{2}<x$ by assumption and so $x_0<\frac{x_1+y_1}{2}.$ 
The next case is that $k_1=2$ and $k_2=k_r=1.$ We have $x_0=x_1+y_1+\frac{x_2+y_2}{2}-2x$. Since $k_r=1,$ the assumption is that  $\frac{x_1+y_1}{2}\leq \frac{x_2+y_2}{2}$ and $\frac{x_1+y_1}{2}\leq\min\{\frac{x_2+y_2}{2},2x-\frac{x_2+y_2}{2}\}.$ In particular, since $\frac{x_1+y_1}{2}\leq 2x-\frac{x_2+y_2}{2}$, we have $\frac{x_1+y_1}{2}-2x+\frac{x_2+y_2}{2}=x_0-\frac{x_1+y_1}{2}\leq 0.$ That is, $x_0\leq \frac{x_1+y_1}{2}$. The final case is that $k_1=k_2=k_3=1.$ In this case, $x_0=\frac{x_1+y_1}{2}+\frac{x_2+y_2}{2}+\frac{x_3+y_3}{2}-2x$ and the assumption gives $\frac{x_2+y_2}{2}\leq\min\{\frac{x_3+y_3}{2},2x-\frac{x_3+y_3}{2}\}$. In particular, we obtain $\frac{x_2+y_2}{2}+\frac{x_3+y_3}{2}\leq 2x$ which gives $x_0-\frac{x_1+y_1}{2}\leq 0$ and so $x_0\leq \frac{x_1+y_1}{2}$. Thus, in every case, we see that $I'$ is a standard module.

By Theorem \ref{thm Langlands classification GLn}, there exists a unique irreducible subrepresentation $\pi'$ of $I'.$ Similar to the analogous argument in the proof of Theorem \ref{thm LLC and Langlands classification GSpin(4)}, we obtain that $\pi$ is a subrepresentation of the restriction of $\pi'$ to $G.$

Let $\phi_\Delta$ denote the $L$-parameter of $\Delta_{\rho_1}[x_1,y_1]\otimes\cdots\otimes\Delta_{\rho_r}[x_r,y_r]$.
The $L$-parameter of $\pi'$ is
\[
\phi_{\pi'}=\mu\omega^{-1}\boxtimes(\omega\mu^{-1}\oplus \phi_\Delta),
\]
where we identify the characters with their $L$-parameters. By Lemma \ref{lemma GSO(6) to GL(6)} and Theorem \ref{thm LLC GSpin(6)}, we have
\[
\phi_\pi^\GL=\mu\omega^{-1}\bigwedge\nolimits^2(\omega\mu^{-1}\oplus \phi_\Delta )=\phi_\Delta\oplus \mu\omega^{-1}\bigwedge\nolimits^2(\phi_\Delta).
\]
Since $\bigwedge\nolimits^2(\phi_\Delta)=\det(\phi_\Delta)\phi_\Delta^\vee$, we obtain
\[
\phi_\pi^\GL=\phi_\Delta\oplus \mu\phi_\Delta^\vee.
\]

This shows the claim for the Levi subgroups $M$ with $n_0=0$ and our particular choice of embedding. We note that when $k_1=k_r=3$ or $k_1=1, k_2=k_r=2$, there is another standard Levi subgroup given by composing with the outer conjugation. Its effect sends the pair $(z,g)\in G$ to $(z,zJ_4{}^tg^{-1}J_4^{-1}).$ This sends $\phi_{\pi'}=\mu\omega^{-1}\boxtimes(\omega\mu^{-1}\oplus \phi_\Delta)$ to
\[
\mu\omega^{-1}\det(\omega\mu^{-1}\oplus \phi_\Delta)\boxtimes(\omega\mu^{-1}\oplus \phi_\Delta)^\vee.
\]
However, $\det(\omega\mu^{-1}\oplus \phi_\Delta)\bigwedge\nolimits^2(\omega\mu^{-1}\oplus \phi_\Delta)^\vee=\bigwedge\nolimits^2(\omega\mu^{-1}\oplus \phi_\Delta)$. From this observation, the claim for any standard parabolic subgroup with Levi subgroup isomorphic to $\GL_{k_1}(F)\times\cdots\times\GL_{k_r}(F)\times\GSpin_0(F)$ follows.

It remains to treat the case that $M\cong\GL_1(F)\times\GSpin_4(F).$ By assumption, we have that $\pi$ is the unique irreducible subrepresentation of
    \[
    I:=i_P^{\GSpin_{6}(F)}(\rho_1|\cdot|^{x_1}\otimes|N|^x\pi_{temp}),
    \]
where $2x_1<2x$. By Theorem \ref{thm LLC GSpin(4)} (see also \cite[Remark 5.13]{AC17}), there exist tempered representations $\tau_1,\tau_2\in\Irr(\GL_2(F))$ such that $\pi_{temp}$ is a subrepresentation of the restriction of $\tau_1\boxtimes\tau_2$ to $\GSpin_4(F)$ (which is identified with $\{(g_1,g_2)\in\GL_2(F)\times\GL_2(F) \ | \ \det(g_1)=\det(g_2)\}$).

Now we have that $|N|^{x}\pi_{temp}$ is a subrepresentation of the restriction of $\tau_1\boxtimes\tau_2|\cdot|^x$ to $\GSpin_4(F)$. Let $\omega_2$ be the central character of $\tau_2|\cdot|^x$ and consider the representation of $\GL_1(F)\times\GL_4(F)$
\[
I':=\omega_2\rho_1^{-1}|\cdot|^{-x_1}\boxtimes(\tau_2|\cdot|^x\omega_2^{-1}\rho_1|\cdot|^{x_1}\times\tau_1).
\]
Here, the characters on $\GL_2(F)$ are implicitly understood to be precomposed with the determinant.
We note that $I'$ is a standard module since the exponent of $\tau_2|\cdot|^x\omega_2^{-1}\rho_1|\cdot|^{x_1}$ is $x_1-x$ and $x_1-x<0$.
Thus, from Theorem \ref{thm Langlands classification GLn}, there exists a unique irreducible subrepresentation $\pi'$ of $I'$.

Let $H$ denote the set of $(g_1,g_2)\in \GL_2(F)\times\GL_2(F)$ with $d:=\det(g_1)=\det(g_2)$. Using the exceptional isomorphism, we regard $(g_1,g_2)\in H$ as an element of $\GSpin_4(F)$. Note that $N(g_1,g_2)=\det(g_1)=\det(g_2).$ We embed the Levi subgroup $M\cong\GL_1(F)\times\GSpin_4(F)$ into $G$ via
\[
(z,(g_1,g_2))\mapsto(zd,\mathrm{diag}(zg_2,g_1)).
\]
We have
\begin{align*}
(&\omega_2\rho_1^{-1}|\cdot|^{-x_1}\boxtimes(\tau_2|\cdot|^x\omega_2^{-1}\rho_1|\cdot|^{x_1}\otimes\tau_1))(zd,\mathrm{diag}(zg_2,g_1)) \\
=&\rho_1(z)|z|^{x_1}\tau_2(g_2)|\det(g_2)|^x\tau_1(g_1)
\end{align*}
and so $\rho_1|\cdot|^{x_1}\otimes|N|^x\pi_{temp}$ occurs in the restriction of $\omega_2\rho_1^{-1}|\cdot|^{-x_1}\boxtimes(\tau_2|\cdot|^x\omega_2^{-1}\rho_1|\cdot|^{x_1}\otimes\tau_1)$ to $M$.

Next we show that $\pi$ occurs in the restriction of $\pi'$ to $G\cong\GSpin_6(F).$ We decompose the restriction of $\tau_1\boxtimes\tau_2|\cdot|^x$ to $H$ as
\[
\mathrm{res}_H^{\GL_2(F)\times\GL_2(F)}(\tau_1\boxtimes\tau_2|\cdot|^x)=\bigoplus_{j}m_j\sigma_j
\]
where $\sigma_j$ is irreducible. Note that $\sigma_i=|N|^x\pi_{temp}$ for some $i.$ By Lemma \ref{lemma res and ind commute}, we have
\[
\mathrm{res}_{G}^{\GL_1(F)\times\GL_4(F)}(I')=\bigoplus_j m_ji_P^G(\rho_1|\cdot|^{x_1}\otimes\sigma_j).
\]
By Theorem \ref{thm Langlands Classification for GSpin(2n)}, each induction in the above direct sum has a unique irreducible subrepresentation, say $\pi_j.$ Consequently, $\mathrm{res}_{G}^{\GL_1(F)\times\GL_4(F)}(\pi')$ must contain some $\pi_j.$ 

Now, the $\sigma_j$'s form a single orbit under the action of conjugation by $\GL_2(F)\times\GL_2(F)$ (by Clifford theory and the fact that $H$ is a normal subgroup of $\GL_2(F)\times\GL_2(F)$). We have that $g=(g_1,g_2)\in \GL_2(F)\times\GL_2(F)$ is sent $g'=(1,\mathrm{diag}(g_2,g_1))\in\GL_1(F)\times\GL_4(F)$ and conjugation by $g'$ normalizes $G,$ $P$, and $M$. Consequently, we have
\[
{}^{g'}i_P^G(\rho_1|\cdot|^{x_1}\otimes\sigma_j)\cong i_P^G(\rho_1|\cdot|^{x_1}\otimes{}^g\sigma_j).
\]
By uniqueness of the Langlands classification, if ${}^g\sigma_j\cong\sigma_i$, then ${}^{g'}\pi_j\cong\pi_i$. Since $\sigma_j$'s form a single orbit under the action of conjugation by $\GL_2(F)\times\GL_2(F)$, the same is true for the $\pi_j$'s. However, some $\pi_j$ is contained in $\mathrm{res}_{G}^{\GL_1(F)\times\GL_4(F)}(\pi')$ which is invariant under conjugation by $\GL_2(F)\times\GL_2(F)$ (as irreducible representations of general linear groups are invariant under conjugation), and so all of the $\pi_j$'s must be contained in $\mathrm{res}_{G}^{\GL_1(F)\times\GL_4(F)}(\pi')$. In particular, it contains $\pi_i=\pi$ as claimed.

Next we compute $\phi_\pi^\GL.$ For brevity, let $\sigma=|N|^x\pi_{temp}$. We have
\[
\phi_\sigma^\GL=\phi_{|\cdot|^x\tau_2}\otimes\phi_{\tau_1}
\]
by Theorem \ref{thm LLC GSpin(4)} and Lemma \ref{lemma GL(2)xGL(2) to GL(4)xGL(1)}. We note that the similitude is $\mu_\sigma=\det(\phi_{|\cdot|^x\tau_2})\det(\phi_{\tau_1}).$

We have
\[
\phi_{\pi'}=\omega_2\rho_1^{-1}|\cdot|^{-x_1}\boxtimes((\omega_2\rho_1^{-1}|\cdot|^{-x_1})^{-1}\phi_{|\cdot|^x\tau_2}\oplus\phi_{\tau_1}).
\]
From Lemma \ref{lemma GSO(6) to GL(6)}, we obtain
\begin{align*}
    \phi_\pi^\GL&=\omega_2\rho_1^{-1}|\cdot|^{-x_1}\bigwedge\nolimits^2((\omega_2\rho_1^{-1}|\cdot|^{-x_1})^{-1}\phi_{|\cdot|^x\tau_2}\oplus\phi_{\tau_1}) \\
    &=(\omega_2\rho_1^{-1}|\cdot|^{-x_1})^{-1}\det(\phi_{|\cdot|^x\tau_2})\oplus(\phi_{|\cdot|^x\tau_2}\otimes\phi_{\tau_1})\oplus\omega_2\rho_1^{-1}|\cdot|^{-x_1}\det(\phi_{\tau_1})\\
    &=\rho_1|\cdot|^{x_1}\oplus\phi_\sigma^\GL\oplus\mu_\sigma(\rho_1|\cdot|^{x_1})^\vee.
\end{align*}
This proves the claim in this case.

Finally, we note that the remaining case, $M=\GSpin_6(F)$ is immediate from Theorem \ref{thm LLC GSpin(6)} which completes the proof of the theorem.
\end{proof}

Recall that a local Langlands correspondence for $\GSpin(V)$ is equivalent to a local Langlands correspondence for $\GPin(V)$ (Theorem \ref{thm:LLCGPin}(4)) and that compatibility of the local Langlands correspondence with the Langlands classification for $\GSpin(V)$ is equivalent to the analogous statement for $\GPin(V)$ (Lemma \ref{lemma equiv LLC and classification for GSpin and GPin}). Since we have verified that compatibility for split $\GSpin(V)$ with $\dim V\in\{4,6\}$ (Theorems \ref{thm LLC and Langlands classification GSpin(4)} and \ref{thm LLC and Langlands classification GSpin(6)}), we obtain the compatibility for $\GPin(V).$

\begin{cor}\label{cor compatibility of LLC and Langlands classification for GPin}
    Let $V$ denote a split quadratic space of dimension $4$ or $6$. Suppose that $\pi\in\Irr(\GPin(V))$ is the unique irreducible subrepresentation of 
    \[
    i_P^{\GSpin(V)}(\Delta_{\rho_1}[x_1,y_1]\otimes\cdots\otimes\Delta_{\rho_r}[x_r,y_r]\otimes|N|^x\pi_{temp}),\]
where $P$ is a standard parabolic subgroup with Levi subgroup $M$ isomorphic to $\GL_{k_1}(F)\times\cdots\times\GL_{k_r}(F)\times \GPin(V_{2n_0})$, where $k_i=(x_i-y_i+1)n_i$ and $n_0+\sum_{i=1}^r k_i=\frac{\dim V}{2}$,
$\rho_i$ is an irreducible unitary supercuspidal representation of $\GL_{n_i}(F),$ $x_i,x\in\mathbb{R}$ with $x_1+y_1\leq\cdots \leq  x_{r}+y_{r}<2x$,
and  $\pi_{temp}$ is an irreducible tempered representation of $\GPin(V_{2n_0})$ with $|N|^x\pi_{temp}(g):=|N(g)|^x\pi_{temp}(g)$ for $g\in \GPin(V_{2n_0})$. Then
\[[\iota\circ \phi_{\Delta_{\rho_1}[x_1,y_1]\otimes\cdots\otimes\Delta_{\rho_r}[x_r,y_r]\otimes|N|^x\pi_{temp}}]^\GL=\phi_\pi^\GL,\]
where $\iota:{}^LM\hookrightarrow{}^L\GSpin(V)$ is as described in \S\ref{subsec embed Levi L groups}.
\end{cor}

\section{\texorpdfstring{Low rank $L$-packets}{}}\label{sec low rank cases}
In this section, we describe the $L$-packets explicitly for $\GPin(V_m)$ in
small rank, $m=4,5,6$, where $\GSpin(V_m)$ is split.
When $m$ is $4$ or $6$, we use the local Langlands correspondence for $\GSpin$
of Asgari and Choiy \cite{AC17} (Theorems~\ref{thm LLC GSpin(4)} and~\ref{thm LLC GSpin(6)}, respectively), along with the restriction and induction
construction of Lemma~\ref{lem:clifford}(A)--(D), as in the proof of
Theorem~\ref{thm:LLCGPin}. In dimension $5$, the
isomorphism $\GSpin(V_5)\cong\GSp_4(F)$ allows us to use the
correspondence of Gan and Takeda \cite{GT11}, together with the central product relation of
Proposition~\ref{prop:odd-GPin-packets}.

Throughout this section, $F$ is a nonarchimedean local field of
characteristic zero. We use $\GSpin(V_m)$ and $\GPin(V_m)$ for the
groups of $F$-points, where $m=4,5,6$. If $\eta$ is a character of
$F^\times$ and $\tau$ is a representation of $\GL_r(F)$, we write
$\tau\otimes\eta$ for $\tau\otimes(\eta\circ\det)$. For a
finite-length representation $R$, let $\operatorname{JH}(R)$ denote
the set of isomorphism classes of its irreducible constituents,
without multiplicities.

\subsection{Construction of the packets}\label{ss:small-rank-construction}

We begin with the even-dimensional cases $m=4,6$. We briefly recall the local Langlands correspondence for $\GSpin(V_m)$
of Asgari and Choiy \cite{AC17} (Theorems~\ref{thm LLC GSpin(4)} and~\ref{thm LLC GSpin(6)}). Recall the exceptional isomorphisms
\begin{equation}\label{eq:small-rank-models}
\begin{aligned}
\GSpin(V_4)
&\cong
\{(g_1,g_2)\in\GL_2(F)\times\GL_2(F):
                         \det g_1=\det g_2\},\\
\GSpin(V_6)
&\cong
\{(a,g)\in F^\times\times\GL_4(F):a^2=\det g\}.
\end{aligned}
\end{equation}
Given an $L$-parameter $\phi$ for $\GSpin(V_m)$, choose a lift to an $L$-parameter of the corresponding product of general
linear groups. The local Langlands correspondence for general linear
groups associates to this lift a representation
$\tau_1\boxtimes\tau_2$ when $m=4$, or
$\chi\boxtimes\tau$ when $m=6$. We denote the restrictions by
\begin{equation}\label{eq:small-rank-restrictions}
R_4=(\tau_1\boxtimes\tau_2)|_{\GSpin(V_4)},
\qquad
R_6=(\chi\boxtimes\tau)|_{\GSpin(V_6)}.
\end{equation}
By the description of the fibers in
Theorems~\ref{thm LLC GSpin(4)} and~\ref{thm LLC GSpin(6)}, we have
\[
\Pi_\phi(\GSpin(V_m))=\operatorname{JH}(R_m)
\]
and these sets are independent of the chosen lifts. The restrictions are
semisimple and multiplicity free in cases considered here (see \cite[\S4]{AC17}). 
We also write $[\phi]$ for the $\GO_m(\BC)$-conjugacy class of $\phi$. That is, $\phi$ denotes an $L$-parameter of $\GSpin(V_m)$ while $[\phi]$ denotes an $L$-parameter of $\GPin(V_m).$

Under the exceptional isomorphism for $\GSpin(V_4)$ given in \eqref{eq:small-rank-models}, we may
represent the outer action by
\[
\theta(g_1,g_2)=(g_2,g_1).
\]
Note that this exchanges the two simple factors of the derived group
 $\Spin(V_4)\cong\SL_2\times\SL_2$ of $\GSpin(V_4)$ and 
fixes the scalar center. In particular,
\begin{equation}\label{eq:small-rank-four-outer}
R_4^\theta
\cong(\tau_2\boxtimes\tau_1)|_{\GSpin(V_4)}.
\end{equation}

Next we consider exceptional isomorphism for $\GSpin(V_6)$ given in
\eqref{eq:small-rank-models}. Let $J$ be the antidiagonal matrix
whose antidiagonal entries, from top to bottom, are $1,-1,1,-1$.
We may take the outer action to be
\begin{equation}\label{eq:small-rank-six-outer}
\theta(a,g)=(a,aJ\,{}^tg^{-1}J^{-1}).
\end{equation}
Let $\chi\boxtimes\tau\in\Irr(\GL_1(F)\times\GL_4(F))$ and $\omega_\tau$ denote the central character of $\tau$. Since $\tau^\vee(g)\cong\tau({}^tg^{-1})$, we obtain
\begin{equation}\label{eq:small-rank-six-outer-lift}
R_6^\theta
\cong
\bigl((\chi\omega_\tau)\boxtimes\tau^\vee\bigr)
\big|_{\GSpin(V_6)}.
\end{equation}
Thus the outer action is determined by the contragredient and
central character of the general linear lift.

\begin{prop}\label{prop:small-rank-packet-construction}
The local Langlands correspondence for $\GPin(V_m)$ of \S\ref{ss:mainthm} 
gives
\begin{equation}\label{eq:small-rank-packet}
\Pi_{[\phi]}(\GPin(V_m))
=
\operatorname{JH}\left(
\Ind_{\GSpin(V_m)}^{\GPin(V_m)}R_m
\right),
\qquad m=4,6.
\end{equation}
In particular, the right-hand side is independent of both the chosen
general linear lift and of the representative of $[\phi]$.
\end{prop}

\begin{proof}
By Theorems \ref{thm LLC GSpin(4)} and \ref{thm LLC GSpin(6)}, we have $\Pi_\phi(\GSpin(V_m))=\operatorname{JH}\left(R_m
\right).$ From Equations \eqref{eq:small-rank-four-outer} and
\eqref{eq:small-rank-six-outer-lift}, along with compatibility of the
general linear correspondence with twists (Theorem \ref{thm GL LLC twists}) and contragredients (a well-known result; see Theorem \ref{thm LLC and Langlands classification GL} and \cite[Theorem 7.10]{Zel80}), we also have that $\Pi_{\phi^\theta}(\GSpin(V_m))=\operatorname{JH}\left(R_m
^\theta\right).$ Since
\[
\Ind_{\GSpin(V_m)}^{\GPin(V_m)}R_m\cong \Ind_{\GSpin(V_m)}^{\GPin(V_m)}R_m^\theta,
\]
the proposition follows from Theorem \ref{thm:LLCGPin}(d) and Lemma \ref{lem:clifford}. \qedhere
\end{proof}

Let us make the decomposition in
\eqref{eq:small-rank-packet} explicit. Choose an anisotropic vector
$\epsilon\in V_m$, and let
$\theta=\operatorname{Int}(\epsilon)|_{\GSpin(V_m)}$. If
$\epsilon$ is replaced by another representative of the nonidentity
component, the action on isomorphism classes is unchanged; see
\S\ref{ss:outer-action}. If
$\sigma^\theta\not\cong\sigma$, then by Lemma~\ref{lem:clifford}(B),
\[
\pi_\sigma=\Ind_{\GSpin(V_m)}^{\GPin(V_m)}\sigma
\]
is irreducible, and $\pi_{\sigma^\theta}\cong\pi_\sigma$, since both
are the unique irreducible representation of $\GPin(V_m)$ whose
restriction is $\sigma\oplus\sigma^\theta$. If
$\sigma^\theta\cong\sigma$, then, as in Lemma~\ref{lem:clifford}(C),
choose an intertwiner $A_\sigma$ such
that
\begin{equation}\label{eq:small-rank-intertwiner}
\begin{aligned}
A_\sigma\sigma(h)A_\sigma^{-1}
  &=\sigma(\epsilon h\epsilon^{-1})
                 &&(h\in\GSpin(V_m)),\\
A_\sigma^2&=\omega_\sigma(q(\epsilon)).
\end{aligned}
\end{equation}
Here $\omega_\sigma$ denotes the character on the scalar center.
By Lemma~\ref{lem:clifford}(A) and~(C), the two extensions of
$\sigma$ to $\GPin(V_m)$ are given by
\begin{equation}\label{eq:small-rank-extensions}
\pi_\sigma^\pm(h)=\sigma(h),
\qquad
\pi_\sigma^\pm(\epsilon)=\pm A_\sigma.
\end{equation}
These extensions differ by $\sign$ and, by Lemma~\ref{lem:clifford}(C), are the two irreducible summands of $\Ind_{\GSpin(V_m)}^{\GPin(V_m)}\sigma$.
Consequently, \eqref{eq:small-rank-packet} determines the $L$-packet as
a set of irreducible representations (without using a parameterization $\iota_{c'}$).

In order to express the following arguments succinctly, we let
\begin{align*}
    \tilde{G}_4&:=\GL_2(F)\times\GL_2(F), \\
    \tilde{G}_6&:=\GL_1(F)\times\GL_4(F), \\
    H_4&:=\GSpin(V_4), \\
    H_6&:=\GSpin(V_6),
\end{align*}
where $H_m$ is identified as a subgroup of $\tilde{G}_m$ via the exceptional isomorphisms \eqref{eq:small-rank-models}. That is $H_m$ is the kernel of the quotient map $d_m:\tilde{G}_m\rightarrow\GL_1(F)$ given by
\[
d_4(g_1,g_2)=\frac{\det g_1}{\det g_2}, \qquad d_6(a,g)=\frac{\det g}{a^2}
\]
Note that $d_m\circ \theta=d_m^{-1}.$ We let $\tilde{\tau}_m$ denote the general linear lift which defines $R_m$ above. 
\begin{lemma}\label{lemma different theta GL}
    Let $m\in\{4,6\}$. We have $R_m\cong R_m^\theta$ if and only if
    \[
    \operatorname{JH}(R_m^\theta
)\cap\operatorname{JH}(R_m
)\neq\emptyset
    \]
    if and only if
    \begin{equation}\label{eq:different theta GL}
        \tilde{\tau}_m^\theta\cong\tilde{\tau}_m\otimes(\eta\otimes d_m)
    \end{equation}
    for some character $\eta$ of $\GL_1(F)$.
\end{lemma}
\begin{proof}
    This is an immediate consequence of Theorems \ref{thm LLC GSpin(4)} and \ref{thm LLC GSpin(6)}.
\end{proof}

We note that when $m=4$, Equation \eqref{eq:different theta GL} is equivalent to
\[
\tau_2\cong\tau_1\otimes\eta.
\]
If $m=6$, then Equation \eqref{eq:different theta GL} is equivalent to
\[
\tau^\vee\cong\tau\otimes\eta, \quad\eta^2=\omega_\tau^{-1}.
\]
Next, we give a lemma for the case that $R_m$ and $R_m^\theta$ are the same.

\begin{lemma}\label{lemma R theta are equal}
    Let $m\in\{4,6\}$ and suppose that $R_m^\theta\cong R_m$. Then every irreducible constituent of $R_m$ is fixed by $\theta$.
\end{lemma}

\begin{proof}
    For succinctness, we suppress the subscript $m$ throughout this proof. By Theorem \ref{thm Langlands classification GLn}, write
    \[
    \tilde{\tau}\hookrightarrow i_{\tilde{P}}^{\tilde{G}}(\tilde{\sigma})
    \]
    as the unique irreducible subrepresentation in its Langlands classification, where that $\tilde{\sigma}$ is essentially tempered and the exponents are strictly increasing. From Lemma \ref{lemma different theta GL} and the uniqueness of the Langlands classification, we must have
    \[
    \theta(\tilde{P})=\tilde{P}, \qquad \tilde{\sigma}^\theta\cong\tilde{\sigma}\otimes(\eta\circ d)|_{\tilde{M}},
    \]
    where $\tilde{M}$ denotes the Levi subgroup of $\tilde{P}$.

    Set
    \[
    P=\tilde{P}\cap H \qquad M=\tilde{M}\cap H
    \]
    and write
    \[
    \tilde{\sigma}|_M\cong\bigoplus_j\sigma_j'
    \]
    for its irreducible decomposition. We have that the set $\{\sigma_j'\}$ is preserved by $\theta$. Indeed, we have
    \begin{align*}
        \left(\mathrm{Res}_M^{\tilde{M}}\tilde{\sigma}\right)^\theta\cong \mathrm{Res}_M^{\tilde{M}}\tilde{\sigma}^\theta\cong \mathrm{Res}_M^{\tilde{M}}\tilde{\sigma}\otimes(\eta\circ d)\cong
        \mathrm{Res}_M^{\tilde{M}}\tilde{\sigma},
    \end{align*}
    since $\eta\circ d$ is trivial on $M$.

    Since $\tilde{\sigma}$ is an essentially tempered representation of $\tilde{M}$ (which is a product of general linear groups), $\tilde{\sigma}$ is generic. We fix the standard $\theta$-invariant Whittaker datum of the Levi subgroup $M$ (see \cite[Definition 3.4.1]{Kal26}). In our situation, this is simple to state. When $m=4$, we note that the standard generic character of $\tilde{G}_4$ is $\theta$-invariant and so we simply restrict it to $M\cap U$. The analogous result is also true for $\tilde{G}_6$.

    Now, by uniqueness of Whittaker models (\cite{Sha74}), there is a unique constituent, say $\sigma_0'$, for the standard $\theta$-invariant Whittaker datum of the Levi subgroup $M$. 
    In particular, we obtain that 
    \[
    (\sigma_0')^\theta\cong\sigma_0'.
    \]
    From \cite[\S3]{AC17}, the set $\{\sigma_j'\}$ forms a transitive $\tilde{M}$-set. Let $x\in\tilde{M}$. Since
    \[
    d(\theta(x))=d(x)^{-1}, \qquad (F^\times)^2\subseteq d(Z(\tilde{M})),
    \]
    both $x$ and $\theta(x)$ induce the same permutation of $\{\sigma_j'\}$. Consequently, we obtain
    \[
    (\sigma_j')^\theta\cong\sigma_j'
    \]
    for any $j$. From Lemma \ref{lemma res and ind commute}, we obtain
    \begin{align*}
        R\hookrightarrow \mathrm{Res}_H^{\tilde{G}}(i_{\tilde{P}}^{\tilde{G}}(\tilde{\sigma}))\cong i_P^H(\mathrm{Res}_M^{\tilde{M}}(\tilde{\sigma}))\cong\bigoplus_j i_P^H(\sigma_j').
    \end{align*}
Note that every summand is a standard module since restriction preserves both being essentially tempered and the inequalities on simple coroots. By Theorem \ref{thm Langlands Classification for GSpin(2n)}, each $i_P^H(\sigma_j')$ has a unique irreducible subrepresentation $\pi_j$. Since $\theta(P)=P$ and $(\sigma_j')^\theta\cong\sigma_j'$, uniqueness of the Langlands classification implies that $\pi_j^\theta\cong\pi_j.$ Finally, any irreducible constituent of $R$ must be one of the $\pi_j$ which completes the proof of the lemma. 
\end{proof}

\subsection{The case of $\GPin(V_4)$}\label{ss:small-rank-four}

We begin by explicating the $L$-packets of  $\GPin(V_4)$.

\begin{prop}\label{prop:small-rank-four}
Write
\[
R_4\cong\bigoplus_{i=1}^r\sigma_i,
\]
where the $\sigma_i$ are pairwise inequivalent.
\begin{enumerate}
\item If $\tau_2\not\cong\tau_1\otimes\eta$ for every character
$\eta$ of $F^\times$, then
\[
\Pi_{[\phi]}(\GPin(V_4))
=
\left\{
\Ind_{\GSpin(V_4)}^{\GPin(V_4)}\sigma_i:
1\leq i\leq r
\right\}.
\]
The displayed representations are irreducible and pairwise
inequivalent.

\item If $\tau_2\cong\tau_1\otimes\eta$ for some character $\eta$,
then every $\sigma_i$ is fixed by $\theta$, and
\[
\Pi_{[\phi]}(\GPin(V_4))
=
\{\pi_{\sigma_i}^+,\pi_{\sigma_i}^-:1\leq i\leq r\}.
\]
In particular, this packet has $2r$ members.
\end{enumerate}
\end{prop}

\begin{proof}
Suppose first that $\tau_2\not\cong\tau_1\otimes\eta$ for every character
$\eta$ of $F^\times$. By Lemma \ref{lemma different theta GL}, we have
\[
\operatorname{JH}(R_m^\theta
)\cap\operatorname{JH}(R_m
)=\emptyset.
\]
Consequently, we have $\sigma_i\not\cong\sigma_i^\theta$.
Part (1) now follows from Proposition \ref{prop:small-rank-packet-construction} and Lemma \ref{lem:clifford}(B,D).

Next, suppose that $\tau_2\cong\tau_1\otimes\eta$ for some character
$\eta$ of $F^\times$. By Equation \eqref{eq:different theta GL}, we have $R_4^\theta\cong R_4$. From Lemma \ref{lemma R theta are equal}, each $\sigma_i$ is fixed by $\theta.$ Part (2) now follows from Proposition \ref{prop:small-rank-packet-construction} and Lemma \ref{lem:clifford}(A,C). \qedhere
\end{proof}

In the second case, the standard $L$-parameter is given by
\[\phi^\GL=\phi_1\otimes(\phi_1\otimes\eta)=(\mathrm{Sym}^2\phi_1\otimes\eta)\oplus (\det\phi_1\otimes\eta),\] 
where $\mathrm{Sym}^2$ denotes the symmetric square, $\phi_1$ is the $L$-parameter corresponding to $\tau_1$, and $\eta$ denotes the corresponding character of $W_F$ (extended trivially across $\SL_2(\BC)$) associated to $\eta$ by local class field theory (and an abuse of notation). In particular, $\nu_\phi=\det\phi_1\det(\phi_1\otimes\eta)=(\det\phi_1\otimes\eta)^2$. Since $\det\phi_1\otimes\eta$ is $\nu_\phi$-orthogonal, we have that $\phi\in\breve\Phi(\GSpin(V_4))$.

In general, we note that the number of constituents of $R_4$ can
also be read from the number of common self-twists. That is,
\[
r=
\left|
\{\xi:\tau_1\otimes\xi\cong\tau_1,\
       \tau_2\otimes\xi\cong\tau_2\}
\right|.
\]
See \cite[Proposition~5.7]{AC17} and
\cite[\S4.2]{AC24}.

Here are two examples for $L$-packets of $\GPin(V_4)$.

\begin{exmp}\label{ex:small-rank-four-Steinberg}
Let $\tau_1=\tau_2=\St_2$ be the Steinberg representation. Since $\St_2$ has no
nontrivial self-twist, we obtain that
\[
\sigma=(\St_2\boxtimes\St_2)|_{\GSpin(V_4)}
\]
is irreducible. We have $\sigma^\theta\cong\sigma$, and by
Proposition~\ref{prop:small-rank-four}(2), with $\eta=\mathbf1$, the
$L$-packet for $\GPin(V_4)$ consists of its two extensions
(Lemma~\ref{lem:clifford}(A)):
\[
\Pi_{[\phi]}(\GPin(V_4))=\{\pi_\sigma^+,\pi_\sigma^-\}.
\]
\end{exmp}

\begin{exmp}\label{ex:small-rank-four-mixed}
Take $\tau_1=\St_2$ and $\tau_2=\mathbf1_{\GL_2(F)}$ (the trivial representation). Their
common self-twist group is trivial (meaning for any nontrivial character $\chi$ of $F^\times$ $\tau_i\otimes\chi\not\cong\tau_i$ holds for some $i$), so
\[
\sigma=
(\St_2\boxtimes\mathbf1_{\GL_2(F)})|_{\GSpin(V_4)}
\]
is irreducible. The two general linear representations are not
character twists of one another. Hence, by
Proposition~\ref{prop:small-rank-four}(1), the $L$-packet is the
singleton
\[
\Pi_{[\phi]}(\GPin(V_4))
=
\left\{\Ind_{\GSpin(V_4)}^{\GPin(V_4)}\sigma\right\}.
\]
Note that the outer-conjugate of $\sigma$ is
$(\mathbf1_{\GL_2(F)}\boxtimes\St_2)|_{\GSpin(V_4)}$ and it gives
the same induced representation, by Lemma~\ref{lem:clifford}(B).
\end{exmp}

\subsection{The case of $\GPin(V_5)$}\label{ss:small-rank-five}

Assume $\GSpin(V_5)$ is split, equivalently $V_5$ has Witt
index $2$. In this case, we have
\[
\GSpin(V_5)\cong\GSp_4(F).
\]
Fix such an isomorphism, compatible with the scalar centers, and
regard representations of $\GSp_4(F)$ as representations of
$\GSpin(V_5)$. The local Langlands correspondence is therefore the
correspondence of Gan and Takeda (\cite{GT11}). Let
\[
\phi:\WDF\longrightarrow\GSp_4(\BC),
\]
and let $\omega_\phi$ be the character of $F^\times$ corresponding
to $\nu\circ\phi$ under local class field theory. 

We recall the local Langlands correspondence of Gan and Takeda (\cite{GT11}). Fix a nontrivial additive character of $F$, and write
$\theta_{2,2}$, $\theta_{4,0}$, and $\theta_{3,3}$ for the small
theta lifts to $\GSp_4(F)$ from the corresponding orthogonal
similitude groups. More specifically, we consider
\begin{align*}
    \GSO_{2,2}(F)&\cong(\GL_2(F)\times\GL_2(F))/\{(z,z^{-1}) \ | \ z\in\GL_1(F)\}, \\
    \GSO_{4,0}(F)&\cong(D^\times\times D^\times)/\{(z,z^{-1}) \ | \ z\in\GL_1(F)\}, \\
    \GSO_{3,3}(F)&\cong(\GL_4(F)\times\GL_1(F))/\{(zI_4,z^{-2}) \ | \ z\in\GL_1(F)\},
\end{align*}
where $D$ is the quaternion division algebra over $F$. Then, for the appropriate $i,j,$ we have \[\theta_{i,j}:\Irr(\GSO_{i,j}(F))\rightarrow\mathrm{Irr}(\GSpin(V_5))\cup\{0\}.\]
We use
Gan and Takeda's conventions for these theta lifts; see
\cite[Theorem~1.1]{GT11theta}.

A parameter is called endoscopic if
\begin{equation}\label{eq:small-rank-five-endoscopic}
\phi=\phi_1\oplus\phi_2,\qquad
\dim\phi_i=2,\qquad
\det\phi_1=\det\phi_2=\nu\circ\phi,
\end{equation}
where the decomposition is into nondegenerate symplectic
subspaces. Let $\tau_i$ be the representation of $\GL_2(F)$
corresponding to $\phi_i$, and put
\[
\sigma_{\mathrm{spl}}=\theta_{2,2}(\tau_1\boxtimes\tau_2).
\]
Here, the subscript ``$\mathrm{spl}$'' is used to denote that the theta lift is coming from the split group $\GSO_{2,2}(F)$.
If both $\phi_i$ are irreducible as representations of $\WDF$,
let $\tau_i^D$ be the Jacquet--Langlands transfer of $\tau_i$ to
$D^\times$, and put
\[
\sigma_{\mathrm{an}}=\theta_{4,0}(\tau_1^D\boxtimes\tau_2^D).
\]
Here, the subscript ``$\mathrm{an}$'' is used to record that the theta lift is coming from an anisotropic quadratic space.
The description of \cite[\S7]{GT11} gives
\begin{equation}\label{eq:small-rank-five-connected-endoscopic}
\Pi_\phi(\GSpin(V_5))
=
\begin{cases}
\{\sigma_{\mathrm{spl}},\sigma_{\mathrm{an}}\},
   &\text{if both $\phi_i$ are irreducible},\\
\{\sigma_{\mathrm{spl}}\},
   &\text{otherwise}.
\end{cases}
\end{equation}
When both summands are irreducible, $\sigma_{\mathrm{spl}}$ is generic and $\sigma_{\mathrm{an}}$ is nongeneric. This includes the case that $\phi_1\cong\phi_2$. 
We note that the $L$-parameter is not discrete in this case.

If $\phi$ is nonendoscopic, let $\tau_\phi$ be the representation
of $\GL_4(F)$ associated with its underlying four-dimensional
$L$-parameter $\phi^\GL$. Then, the description in \cite[\S7]{GT11} gives
\begin{equation}\label{eq:small-rank-five-connected-nonendoscopic}
\Pi_\phi(\GSpin(V_5))
=
\{\theta_{3,3}(\tau_\phi\boxtimes\omega_\phi)\}.
\end{equation}
We note that this makes sense on $\GSO_{3,3}(F)$ since
$\omega_{\tau_\phi}=\omega_\phi^2$. In summary,
Equations \eqref{eq:small-rank-five-connected-endoscopic} and
\eqref{eq:small-rank-five-connected-nonendoscopic} give $L$-packets of size one or two for every $\phi$.

We now pass to $\GPin(V_5)$. Choose an orthogonal basis
$v_1,\ldots,v_5$ of $V_5$, and set
\[
\zeta=v_1\cdots v_5,\qquad
d_5=\zeta^2=\prod_{i=1}^5q(v_i).
\]
By the odd-dimensional central product construction in the proof of
Proposition~\ref{prop:odd-GPin-packets}, in particular
Equation \eqref{eq:odd-central-product}, we have
\[
\GPin(V_5)=\GSpin(V_5)\sqcup\GSpin(V_5)\zeta,
\qquad
Z(\GPin(V_5))=F^\times\sqcup F^\times\zeta,
\]
and $\zeta$ is central. Choose $a_\phi\in\BC^\times$ with
$a_\phi^2=\omega_\phi(d_5)$. For $\delta\in\{1,-1\}$, define
\begin{equation}\label{eq:small-rank-five-central-character}
\widetilde\omega_\delta(t\zeta^j)
=
\omega_\phi(t)(\delta a_\phi)^j
\qquad(t\in F^\times,\ j=0,1).
\end{equation}
These are the two characters of the full center extending
$\omega_\phi$; compare Proposition~\ref{prop:odd-GPin-packets}.

\begin{prop}\label{prop:small-rank-five} 
Let $(\phi,\tilde{\omega})\in\Phi(\GPin(V_5))$. Then $\tilde{\omega}=\tilde{\omega}_\delta$ for some $\delta\in\{1,-1\}$ and 
 \[
 \Pi_{\phi,\tilde{\omega}_\delta}(\GPin(V_5))=\{\pi_{\sigma,\delta} \ | \ \sigma\in\Pi_\phi(\GSpin(V_5))\},
 \]
 where
 \[
 \pi_{\sigma,\delta}(h\zeta^j):=\sigma(h)(\delta a_\phi)^j.
 \]
 Moreover, $|\Pi_{\phi,\tilde{\omega}_\delta}(\GPin(V_5))|=|\Pi_{\phi}(\GSpin(V_5))|\in\{1,2\}$.
\end{prop}

\begin{proof}
As mentioned above, the two characters of the full center extending
$\omega_\phi$ are exactly $\tilde{\omega}_\delta$ for $\delta\in\{1,-1\}$. Thus, by definition of $\Phi(\GPin(V_5))$, we must have that $\tilde{\omega}=\tilde{\omega}_\delta$ for some $\delta\in\{1,-1\}$.
Every $\sigma\in\Pi_\phi(\GSpin(V_5))$ has scalar central
 character $\omega_\phi$, by \cite[Main Theorem~(iii)]{GT11}. 
 Now, from Proposition \ref{prop:odd-GPin-packets} and \eqref{eq:odd-extension} with $\tilde{\omega}=\tilde{\omega}_\delta$, we have
 \[
 \Pi_{\phi,\tilde{\omega}_\delta}(\GPin(V_5))=\{\pi_{\sigma,\delta} \ | \ \sigma\in\Pi_\phi(\GSpin(V_5))\},
 \]
 where $\pi_{\sigma,\delta}(h\zeta^j):=\sigma(h)(\delta a_\phi)^j.$
 The proposition then follows from Proposition \ref{prop:odd-GPin-packets} and Equations \eqref{eq:small-rank-five-connected-endoscopic} and \eqref{eq:small-rank-five-connected-nonendoscopic}. \qedhere
\end{proof}

For example, when both summands in
\eqref{eq:small-rank-five-endoscopic} are irreducible, the actual
members of the two packets are
\[
\begin{aligned}
\Pi_{\phi,\widetilde\omega_+}(\GPin(V_5))
  &=\{\pi_{\sigma_{\mathrm{spl}},+},
                         \pi_{\sigma_{\mathrm{an}},+}\},\\
\Pi_{\phi,\widetilde\omega_-}(\GPin(V_5))
  &=\{\pi_{\sigma_{\mathrm{spl}},-},
                         \pi_{\sigma_{\mathrm{an}},-}\}.
\end{aligned}
\]

We also obtain the internal parameterization directly from Corollary~\ref{cor:odd-GPin-properties}. With $S_\phi$ and $\mathfrak w$ as in
\S\ref{sec:LLCGPin-odd}, for a fixed full central character $\tilde{\omega}_\delta$, we set
\[
\iota^{\GPin(V_5)}_{\mathfrak w}(\pi_{\sigma,\delta})
=
\iota^{\GSpin(V_5)}_{\mathfrak w}(\sigma),
\]
where the right hand side is obtained from the Gan--Takeda
parametrization (\cite[Main Theorem (ii)]{GT11}). We give some examples.

\begin{exmp}\label{ex:small-rank-five-Steinberg}
Let $\phi$ be trivial on $W_F$ and equal to
the symmetric cube of the standard representation on
$\SL_2(\BC)$. Then $\nu\circ\phi=1$ and
\[
\Pi_\phi(\GSpin(V_5))=\{\St_{\GSp_4}\},
\]
where $\St_{\GSp_4}$ denotes the Steinberg representation.
We may take $a_\phi=1$. The two extensions of $\St_{\GSp_4}$
are given by
\[
\pi_{\St_{\GSp_4},\pm}(h)=\St_{\GSp_4}(h),
\qquad
\pi_{\St_{\GSp_4},\pm}(\zeta)=\pm1.
\]
Each extension forms a singleton $L$-packet, with the full central
character specified by its value on $\zeta$.
\end{exmp}

\begin{exmp}\label{ex:small-rank-five-endoscopic}
Let $\xi$ be a nontrivial quadratic character of $F^\times$,
also regarded as a character of $W_F$, and let $S_2$ be the
standard representation of $\SL_2(\BC)$. Consider the $L$-parameter
\[
\phi=(\mathbf1\boxtimes S_2)\oplus(\xi\boxtimes S_2).
\]
The two summands are distinct and have determinant $1$. By Equation \eqref{eq:small-rank-five-connected-endoscopic}, the $L$-packet $\Pi_\phi(\GSpin(V_5))$ has members
\[
\begin{aligned}
\sigma_{\mathrm{spl}}
  &=\theta_{2,2}\bigl(\St_2\boxtimes(\St_2\otimes\xi)\bigr),\\
\sigma_{\mathrm{an}}
  &=\theta_{4,0}\bigl(\mathbf1_{D^\times}
                        \boxtimes(\xi\circ\operatorname{Nrd})\bigr),
\end{aligned}
\]
where $\operatorname{Nrd}:D^\times\to F^\times$ is the reduced
norm. Here we used
$\operatorname{JL}(\St_2)=\mathbf1_{D^\times}$ (the trivial representation of $D^\times$).
Since $\omega_\phi=1$, we may again take $a_\phi=1$.
The two $L$-packets of $\GPin(V_5)$ consist of the extensions of these
two representations for which $\zeta$ acts by $+1$ and by $-1$,
respectively. Each $L$-packet contains one generic and one nongeneric
member.
\end{exmp}

\subsection{The case of $\GPin(V_6)$}\label{ss:small-rank-six}
We explicate the $L$-packets of $\GPin(V_6)$.

\begin{prop}\label{prop:small-rank-six}
Write
\[
R_6\cong\bigoplus_{i=1}^r\sigma_i,
\]
where the $\sigma_i$ are pairwise inequivalent. The connected
packet $\operatorname{JH}(R_6)$ is preserved by $\theta$ if and
only if there is a character $\eta$ of $F^\times$ such that
\begin{equation}\label{eq:small-rank-six-test}
\tau^\vee\cong\tau\otimes\eta,
\qquad
\eta^2=\omega_\tau^{-1}.
\end{equation}
Moreover, the following hold.
\begin{enumerate}
\item If \eqref{eq:small-rank-six-test} has no solution, then
\[
\Pi_{[\phi]}(\GPin(V_6))
=
\left\{
\Ind_{\GSpin(V_6)}^{\GPin(V_6)}\sigma_i:
1\leq i\leq r
\right\},
\]
and the displayed representations are irreducible and pairwise
inequivalent.

\item Suppose that \eqref{eq:small-rank-six-test} has a solution. Then every $\sigma_i$ is fixed by
$\theta$, and
\[
\Pi_{[\phi]}(\GPin(V_6))
=
\{\pi_{\sigma_i}^+,\pi_{\sigma_i}^-:1\leq i\leq r\}.
\]
\end{enumerate}
\end{prop}

\begin{proof}
By Lemma \ref{lemma different theta GL} (and the discussion following its proof), $\operatorname{JH}(R_6^\theta)$ is preserved by $\theta$ if and only if Equation \eqref{eq:small-rank-six-test} holds.
If \eqref{eq:small-rank-six-test} has no solution, then 
\[
\operatorname{JH}(R_6^\theta)\cap\operatorname{JH}(R_6)=\emptyset.
\]
Part (1) follows from Proposition \ref{prop:small-rank-packet-construction} and Lemma \ref{lem:clifford}(B,D).

If \eqref{eq:small-rank-six-test} has a solution, then $R_6^\theta\cong R_6$ by Equation \eqref{eq:different theta GL}. By Lemma \ref{lemma R theta are equal}, every $\sigma_i$ is fixed by $\theta$. Part (2) then follows from Proposition \ref{prop:small-rank-packet-construction} and Lemma \ref{lem:clifford}(A,C). \qedhere
\end{proof}

The connected constituents in this case are controlled by the
quadratic self-twists
\begin{equation}\label{eq:small-rank-six-self-twists}
X_2(\tau)
:=
\{\xi:F^\times\to\BC^\times:
       \xi^2=1,\ \tau\otimes\xi\cong\tau\}.
\end{equation}
In particular, $r=|X_2(\tau)|$; see
\cite[Lemma~6.5 and Proposition~6.6]{AC17} and
\cite[\S5.1.2]{AC24}. 
Applying Equation \eqref{eq:small-rank-extensions} to a fixed constituent (Lemma~\ref{lem:clifford}(A),(C)), or inducing a nonfixed constituent (Lemma~\ref{lem:clifford}(B)), then gives the corresponding members of the $L$-packet of $\GPin(V_6)$.

We give an example of an $L$-packet for $\GPin(V_6).$

\begin{exmp}\label{ex:small-rank-six-Steinberg}
Take $\chi=\mathbf1$ (the trivial character of $\GL_1(F)$) and $\tau=\St_4$ (the Steinberg representation of $\GL_4(F)$). Since $\St_4$ has no
nontrivial self-twist, we have that
\[
\sigma=(\mathbf1\boxtimes\St_4)|_{\GSpin(V_6)}
\]
is irreducible. Moreover, $\St_4^\vee\cong\St_4$ and
$\omega_{\St_4}=1$, so Equation
\eqref{eq:small-rank-six-test} holds with $\eta=1$.
Proposition~\ref{prop:small-rank-six}(2)
gives
\[
\Pi_{[\phi]}(\GPin(V_6))=\{\pi_\sigma^+,\pi_\sigma^-\}.
\]
\end{exmp}

\begin{remark}\label{rem:small-rank-labels}
In the even-dimensional cases, the constructions above determine the members of the $L$-packets up to
isomorphism, but they do not determine the predicted bijection in Theorem \ref{thm:LLCGPin}(c) canonically. See Remark \ref{rmk canonicity of LLC GPin even}.
\end{remark}


\bibliographystyle{amsplain}
\bibliography{arxiv_LLC_GSpin}

\providecommand{\bysame}{\leavevmode\hbox to3em{\hrulefill}\thinspace}
\providecommand{\MR}{\relax\ifhmode\unskip\space\fi MR }
\providecommand{\MRhref}[2]{%
  \href{http://www.ams.org/mathscinet-getitem?mr=#1}{#2}
}
\providecommand{\href}[2]{#2}
\begin{thebibliography}{10}

\bibitem{Art13}
James Arthur, \emph{The endoscopic classification of representations}, American Mathematical Society Colloquium Publications, vol.~61, American Mathematical Society, Providence, RI, 2013, Orthogonal and symplectic groups.

\bibitem{Asg02}
Mahdi Asgari, \emph{Local {$L$}-functions for split spinor groups}, Canad. J. Math. \textbf{54} (2002), no.~4, 673--693.

\bibitem{AC17}
Mahdi Asgari and Kwangho Choiy, \emph{The local {L}anglands conjecture for {$p$}-adic {$\rm GSpin_4$}, {$\rm GSpin_6$}, and their inner forms}, Forum Math. \textbf{29} (2017), no.~6, 1261--1290.

\bibitem{AC24}
\bysame, \emph{Representations of the {$p$}-adic {$\mathrm{GSpin}_4$} and {$\mathrm{GSpin}_6$} and the adjoint {$L$}-function}, J. Number Theory \textbf{265} (2024), 76--116.

\bibitem{AG17}
Hiraku Atobe and Wee~Teck Gan, \emph{On the local {L}anglands correspondence and {A}rthur conjecture for even orthogonal groups}, Represent. Theory \textbf{21} (2017), 354--415.

\bibitem{AGIKMS24}
Hiraku Atobe, Wee~Teck Gan, Atsushi Ichino, Tasho Kaletha, Alberto Mínguez, and Sug~Woo Shin, \emph{Local intertwining relations and co-tempered $a$-packets of classical groups}, 2024.

\bibitem{AMS22}
Anne-Marie Aubert, Ahmed Moussaoui, and Maarten Solleveld, \emph{Affine {Hecke} algebras for classical {$p$}-adic groups}, 2022, arXiv:2211.08196v2, revised June 2025.

\bibitem{BJ01}
Dubravka Ban and Chris Jantzen, \emph{The {L}anglands classification for non-connected {$p$}-adic groups}, Israel J. Math. \textbf{126} (2001), 239--261.

\bibitem{Bor79}
A.~Borel, \emph{Automorphic {$L$}-functions}, Automorphic forms, representations and {$L$}-functions ({P}roc. {S}ympos. {P}ure {M}ath., {O}regon {S}tate {U}niv., {C}orvallis, {O}re., 1977), {P}art 2, Proc. Sympos. Pure Math., vol. XXXIII, Amer. Math. Soc., Providence, RI, 1979, pp.~27--61.

\bibitem{CG15}
Ping-Shun Chan and Wee~Teck Gan, \emph{The local {Langlands} conjecture for {$\mathrm{GSp}(4)$} {III}: {Stability} and twisted endoscopy}, J. Number Theory \textbf{146} (2015), 69--133.

\bibitem{CHLLRXS26}
Clifton Cunningham, Alexander Hazeltine, Baiying Liu, Chi-Heng Lo, Mishty Ray, Bin Xu, and J{\" o}rg Sch{\" u}rmann, \emph{{G}eometrization of {K}ottwitz-{S}helstad transfer and {V}ogan's conjecture on local {A}rthur packets}, 2026, arXiv:2611.03342.

\bibitem{Em20}
Melissa Emory, \emph{On the global {G}an-{G}ross-{P}rasad conjecture for general spin groups}, Pacific J. Math. \textbf{306} (2020), no.~1, 115--151. \MR{4109910}

\bibitem{ET23}
Melissa Emory and Shuichiro Takeda, \emph{Contragredients and a multiplicity one theorem for general spin groups}, Math. Z. \textbf{303} (2023), no.~3, Paper No. 70, 54. \MR{4550488}

\bibitem{Fuj26}
Amoru Fujii, \emph{The local {L}anglands correspondence of essentially unipotent supercuspidal representations for disconnected reductive groups}, 2026, arXiv:2604.25198.

\bibitem{GGP12}
Wee~Teck Gan, Benedict~H. Gross, and Dipendra Prasad, \emph{Symplectic local root numbers, central critical $l$ values, and restriction problems in the representation theory of classical groups}, Ast\'erisque \textbf{346} (2012), 1--109.

\bibitem{GT11}
Wee~Teck Gan and Shuichiro Takeda, \emph{The local {Langlands} conjecture for {$\mathrm{GSp}(4)$}}, Annals of Mathematics \textbf{173} (2011), no.~3, 1841--1882.

\bibitem{GT11theta}
\bysame, \emph{Theta correspondences for {$\mathrm{GSp}(4)$}}, Representation Theory \textbf{15} (2011), 670--718.

\bibitem{GT19}
Toby Gee and Olivier Ta\"ibi, \emph{Arthur's multiplicity formula for {${\bf GSp}_4$} and restriction to {${\bf Sp}_4$}}, J. \'Ec. polytech. Math. \textbf{6} (2019), 469--535.

\bibitem{GK82}
Stephen~S. Gelbart and Anthony~W. Knapp, \emph{$l$-indistinguishability and $r$ groups for the special linear group}, Adv. in Math. \textbf{43} (1982), no.~2, 101--121.

\bibitem{Hal26}
Cass Halleck-Dub{\'e}, \emph{The weighted fundamental lemma for non-split groups}, 2026, arXiv:2611.26750.

\bibitem{HT01}
Michael Harris and Richard Taylor, \emph{{The geometry and cohomology of some simple Shimura varieties}}, Annals of Math. Studies, vol. 151, Princeton University Press, 2001.

\bibitem{HeiermannKim17}
Volker Heiermann and Yeansu Kim, \emph{On the generic local {Langlands} correspondence for {GSpin} groups}, Trans. Amer. Math. Soc. \textbf{369} (2017), no.~6, 4275--4291.

\bibitem{Hen00}
Guy Henniart, \emph{{Une preuve simple des conjectures de Langlands pour $\mathrm{GL}(n)$ sur un corps p-adique}}, Invent. Math. \textbf{139} (2000), no.~2, 439--455.

\bibitem{HL23}
Joseph Hundley and Baiying Liu, \emph{On automorphic descent from {$GL_7$} to {$G_2$}}, J. Eur. Math. Soc. (JEMS) \textbf{25} (2023), no.~11, 4395--4458.

\bibitem{HS12}
Joseph Hundley and Eitan Sayag, \emph{Descent construction for {GSpin} groups}, 2012, Version 2.

\bibitem{Kal26}
Tasho Kaletha, \emph{On the local langlands conjectures for disconnected groups}, arXiv:2210.02519v2, 2022.

\bibitem{KMSW14}
Tasho Kaletha, Alberto Minguez, Sug~Woo Shin, and Paul-James White, \emph{Endoscopic classification of representations: Inner forms of unitary groups}, 2014, Preprint.

\bibitem{Kim21GSpin}
Yeansu Kim, \emph{{Langlands--Shahidi} {$L$}-functions for {GSpin} groups and the generic {Arthur} packet conjecture}, Trans. Amer. Math. Soc. \textbf{374} (2021), no.~4, 2559--2580.

\bibitem{Kon03}
Takuya Konno, \emph{A note on the {L}anglands classification and irreducibility of induced representations of {$p$}-adic groups}, Kyushu J. Math. \textbf{57} (2003), no.~2, 383--409.

\bibitem{MW86}
C.~M{\oe}glin and J.-L. Waldspurger, \emph{Sur l'involution de {Z}elevinski}, J. Reine Angew. Math. \textbf{372} (1986), 136--177.

\bibitem{Moe11a}
Colette M{\oe}glin, \emph{Multiplicit\'{e} 1 dans les paquets d'{A}rthur aux places {$p$}-adiques}, On certain {$L$}-functions, Clay Math. Proc., vol.~13, Amer. Math. Soc., Providence, RI, 2011, pp.~333--374.

\bibitem{MR18}
Colette Moeglin and David Renard, \emph{Sur les paquets d'{A}rthur des groupes classiques et unitaires non quasi-d\'{e}ploy\'{e}s}, Relative aspects in representation theory, {L}anglands functoriality and automorphic forms, Lecture Notes in Math., vol. 2221, Springer, Cham, 2018, pp.~341--361.

\bibitem{Mok15}
Chung~Pang Mok, \emph{Endoscopic classification of representations of quasi-split unitary groups}, Mem. Amer. Math. Soc. \textbf{235} (2015), no.~1108, vi+248.

\bibitem{Sch85}
Winfried Scharlau, \emph{Quadratic and {H}ermitian forms}, Grundlehren der mathematischen Wissenschaften [Fundamental Principles of Mathematical Sciences], vol. 270, Springer-Verlag, Berlin, 1985. \MR{770063}

\bibitem{Sch13}
Peter Scholze, \emph{The local langlands correspondence for $\mathrm{GL}_n$ over p-adic fields}, Invent. Math. \textbf{192} (2013), no.~3, 663--715.

\bibitem{Sha74}
J.~A. Shalika, \emph{The multiplicity one theorem for {${\rm GL}\sb{n}$}}, Ann. of Math. (2) \textbf{100} (1974), 171--193.

\bibitem{Shimura}
Goro Shimura, \emph{Arithmetic and analytic theories of quadratic forms and {C}lifford groups}, Mathematical Surveys and Monographs, vol. 109, American Mathematical Society, Providence, RI, 2004. \MR{2027702}

\bibitem{SZ18}
Allan~J. Silberger and Ernst-Wilhelm Zink, \emph{Langlands classification for {$L$}-parameters}, J. Algebra \textbf{511} (2018), 299--357.

\bibitem{Tad92}
Marko Tadi\'c, \emph{Notes on representations of non-{A}rchimedean {${\rm SL}(n)$}}, Pacific J. Math. \textbf{152} (1992), no.~2, 375--396.

\bibitem{Wal03}
J.-L. Waldspurger, \emph{La formule de {P}lancherel pour les groupes {$p$}-adiques (d'apr\`es {H}arish-{C}handra)}, J. Inst. Math. Jussieu \textbf{2} (2003), no.~2, 235--333.

\bibitem{Zel80}
A.~V. Zelevinsky, \emph{Induced representations of reductive {$\mathfrak{p}$}-adic groups. {II}. {O}n irreducible representations of {${\rm GL}(n)$}}, Ann. Sci. \'Ecole Norm. Sup. (4) \textbf{13} (1980), no.~2, 165--210.

\end{thebibliography}

\end{document}